\documentclass[a4paper,11pt,reqno]{amsart}

\author{Shota Osada}
\address{Faculty of Education, Kagoshima University, Kagoshima, Japan}
\email{s-osada@edu.kagoshima-u.ac.jp}

\title[Logarithmic Derivatives and ISDEs]
{Logarithmic Derivatives, Conditional Densities, and Fully Labeled ISDEs}

\date{December 3, 2026}
\thanks{Faculty of Education, Kagoshima University,
Kagoshima, Japan.
Corresponding author: Shota Osada
(\texttt{s-osada@edu.kagoshima-u.ac.jp}).}

\makeatletter
\def\paragraph{\@startsection{paragraph}{4}%
  \z@\z@{-\fontdimen2\font}%
  {\normalfont\bfseries}}
\makeatother

\usepackage{longtable}

\input{preamble.sty}
\DN\alpham{\alpha_{\mu}^{[m]}}
\DN\BR{\overline{B}_R} 
\DN\CRm{{\mathcal{C}}_{\mu;R}^{[m]}}
\DN\CXRm{\CX_{R}^{m}}
\DN\CX{\fS }
\DN\Cm{\mathcal{C}_{\mu}^{[m]} }
\DN\DDm{\DD ^{m}}
\DN\DD{\mathbf{D}}
\DN\Dbb{\D _{\bullet \mathrm{b}}}
\DN\Dbmu{\Db ^{\mu}}
\DN\Db{\D _{\bullet }}
\DN\Dmu{\D ^{\mu}}
\DN\Dob{\D _{\circ \mathrm{b} }}
\DN\Domu{\D _{\circ}^{\mu}}
\DN\Do{\D_{\circ} }
\DN\D{\mathscr{D}}
\DN\ERetam{\E _{R, \eta}^{m}}
\DN\ERmu{\E _{R}^{\mu}}
\DN\Emu{\E ^{\mu }}
\DN\E{\mathscr{E}}
\DN\Lnu{L^{2}(\nu )}
\DN\Po{\Lambda}
\DN\RdN{(\Rd )^{\N }}
\DN\SSSsdeone{\SSsde ^{[1]}}
\DN\SSSsde{\mathbf{S}_{\mathrm{sde}}}
\DN\SSsde{\sSS _{\mathrm{sde}}}
\DN\Sm{(\Rd )^m}
\DN\bBB{{B}}
\DN\bbDR{\bbD_{R}}
\DN\bbD{\mathbb{D}}
\DN\capamu{\mathrm{Cap}}
\DN\cmuRm{\check{\mu}_{R}^{m}}
\DN\cmumReta{\check{\mu}^{m}_{R,\eta}}
\DN\cmumRxi{\check{\mu}^{m}_{R,\xi}}
\DN\cphiRetam{\check{\varphi} _{R,\eta}^{m}}
\DN\cphiRxim{\check{\varphi } _{R,\xi}^{m}}
\DN\cpsiRxim{\check{\psi}_{R,\xi}^{m}}
\DN\dd{\mathfrak{d}}
\DN\dmni{\, \dd _{\mu ; n,i}^{[m]}}
\DN\dm{\dd _{\mu} ^{[m]}}
\DN\fFF{F}	\DN\aAA{{A}}
\DN\fSo{\fS _{0}}
\DN\fS{\mathfrak{S}}
\DN\Slab{\mathbf S_{\mathrm{lab}}}
\DN\lRm{\mathfrak{l}_{R}^{m}}
\DN\muRmc{\mu_{R}^{m} \circ (\pi_{R}^{c})^{-1}}
\DN\muRmxi{\mu _{R,\xi}^{m}}
\DN\sS{ S }
\DN\sSS{\fS}
\DN\uRm{\mathfrak{u}_{R}^{m}}
\DN\ulab{\mathfrak{u}}
\DN\x{\bm{x}}

\begin{document}
\begin{abstract}
We establish a general framework for constructing
infinite-particle gradient diffusions and fully labeled
weak solutions of infinite-dimensional stochastic
differential equations (ISDEs) from the logarithmic
derivative of a point process.

We show that the existence of a logarithmic derivative
implies absolute continuity of finite-volume laws conditioned
on the exterior configuration and interior particle count,
with coordinate densities in $W_{\mathrm{loc}}^{1,1}$. 
This yields closability of the associated Dirichlet forms
and a reversible conservative diffusion on configuration space.

Under the additional assumption of one-tag non-explosion,
we establish consistency of finite-labeled diffusions
and construct a continuous fully labeled strong Markov
family of weak solutions to the corresponding ISDEs,
without assuming non-collision or prescribing collision boundary conditions.

The construction requires neither explicit interaction
potentials nor model-specific conditional-density estimates.

For every $\beta>0$, we solve the Sine$_\beta$ and Airy$_\beta$ ISDEs 
by identifying their drifts explicitly and constructing fully labeled weak solutions for quasi-every initial configuration and every enumeration of its particles. 
In particular, our construction covers the collision regime $0<\beta<1$ for Sine$_\beta$. 
We also establish the sharp local integrability criterion for their logarithmic derivatives: 
for $1\leq p<\infty$, $\mathfrak d_\mu^{[1]}\in L^p_{\mathrm{loc}}(\mathcal C_\mu^{[1]})$ if and only if $p<1+\beta$.
\end{abstract}
\maketitle
\tableofcontents

\section{Introduction}\label{s:intro}
The logarithmic derivative of a point process describes the infinitesimal drift of its associated interacting particle system without requiring an explicit density. 
We show that this first-order information is sufficient to recover the local regularity of conditional distributions and to establish closability of the associated Dirichlet forms. 
Moreover, under a one-tag non-explosion condition, it leads to a construction of fully labeled weak solutions of infinite-dimensional stochastic differential equations, even when non-collision cannot be assumed.

We begin with a system of $N$ interacting Brownian
particles on $\Rd$ whose equilibrium law $\mu^N$ has
a smooth positive symmetric Lebesgue density $p_N$.
The corresponding reversible Brownian dynamics
formally solves
\[
dX_t^i
=
dB_t^i+
\frac12\nabla_{x^i}\log p_N(\bm X_t)\,dt,
\qquad i=1,\ldots,N.
\]
If $p_N=Z_N^{-1}e^{-H_N}$, the drift is
$-\frac12\nabla_{x^i}H_N$ and does not depend on
the normalizing constant $Z_N$.

For infinitely many particles, there is no natural
infinite-dimensional Lebesgue measure, and hence no
direct analogue of $p_N$.
One may instead consider finite-volume laws
conditioned on the exterior configuration and
the number of particles inside.
However, these conditional laws need not admit
densities a priori, and their explicit representations
generally involve normalizing constants depending
on the exterior configuration.

We avoid these difficulties by defining the
logarithmic derivative in the distributional sense.
Let $\mu$ be a point process on $\Rd$, and let
$\mathcal C_\mu^{[1]}$ be its first reduced Campbell measure.
A vector field
$\mathfrak d_\mu^{[1]}
\in L_{\mathrm{loc}}^1(\mathcal C_\mu^{[1]})^d$
is called its logarithmic derivative if
\begin{equation}\label{eq:intro-log-derivative}
\int \nabla_x\varphi\,d\mathcal C_\mu^{[1]}
=
-\int \varphi\,\mathfrak d_\mu^{[1]}\,
d\mathcal C_\mu^{[1]}
\end{equation}
for all
$\varphi\in C_0^\infty(\Rd)\otimes\Dob$,
where localization is in the tagged variable and
$\Dob$ denotes the bounded smooth local functions
on configuration space.
For the finite-particle law above, 
the logarithmic derivative, when it exists in this sense,
is given by $\nabla_{x^1}\log p_N$.
The distributional definition requires neither
an explicit density nor the evaluation of
normalizing constants.

Our first main result reverses the usual passage
from a density to its logarithmic derivative.
If $\mathfrak d_\mu^{[1]}$ exists, 
the finite-volume conditional laws admit symmetric coordinate densities in $W_{\mathrm{loc}}^{1,1}$
(Theorem~\ref{Gibbs:l:4}).
The associated symmetric forms are thus closable,
and the closure of the form on local functions yields a reversible
conservative diffusion on configuration space
(Theorem~\ref{Gibbs:l:5}).

The construction of labeled dynamics presents
an additional difficulty.
While unlabeled diffusions describe the evolution
of particle configurations, ISDEs describe the
motions of individual particles.
When collisions occur, unlabeled paths do not
determine how particle labels are continued.

Under the additional assumption of one-tag
non-explosion, we construct fully labeled weak
solutions of
\[
dX_t^i
=
dB_t^i+
\frac12\mathfrak d_\mu^{[1]}
(X_t^i,\mathfrak X_t^{i\diamond})\,dt,
\qquad i\in\mathbb N,
\]
where
$\mathfrak X_t^{i\diamond}
=\sum_{j\ne i}\delta_{X_t^j}$,
without assuming non-collision or prescribing
collision boundary conditions
(Theorem~\ref{l:weak-sol}).

The key step is to lift the delabeling identities
of Campbell measures to consistency of the
associated finite-labeled diffusions.
We first establish consistency for localized diffusions and then
extend it up to the lifetime of the diffusion with more labels,
without relying on the pathwise labeling under non-collision used in
\cite[Theorem~2.4]{osada2010non-explosion}.

Unlike approaches based on model-specific
conditional-density estimates, such as quasi-Gibbs
estimates for logarithmically interacting systems
\cite{h.osada.2013.aop}, our approach reduces
the model-dependent analysis for conditional-density
regularity and closability to the existence
of the logarithmic derivative.
The framework applies to point processes on $\Rd$
in arbitrary dimension, including Coulomb and Riesz
point processes whenever the required assumptions
are satisfied.

The Sine$_\beta$ and Airy$_\beta$ point processes
arise as the bulk and soft-edge scaling limits of
Gaussian $\beta$-ensembles, respectively
\cite{ValkoVirag2009,RRV2011}.
Both fields have the same logarithmic pair potential
$-\log|x-y|$ at inverse temperature $\beta$.
The Sine$_\beta$ field is translation invariant, with
infinitely many particles extending in both directions,
whereas the Airy$_\beta$ field is spatially inhomogeneous,
with a rightmost particle and infinitely many particles
extending to the left.

Their dynamics are described by
the following ISDEs with logarithmic interactions
\cite[(1.10) and (Airy)]{OT.airy}:
\begin{align}
dX_t^i
&=dB_t^i+
\frac{\beta}{2}\lim_{r\to\infty}
\sum_{\substack{j\in\mathbb Z\setminus\{i\}\\
|X_t^i-X_t^j|<r}}
\frac{1}{X_t^i-X_t^j}\,dt,
&& i\in\mathbb Z,
\label{eq:intro-sine}\\
dX_t^i
&=dB_t^i+
\frac{\beta}{2}\lim_{r\to\infty}
\left\{
\sum_{\substack{j\in\mathbb N\setminus\{i\}: \,
|X_t^j|<r}}
\frac{1}{X_t^i-X_t^j}
-\frac{2\sqrt r}{\pi}
\right\}dt,
&& i\in\mathbb N.
\label{eq:intro-airy}
\end{align}
We solve the ISDEs \eqref{eq:intro-sine} and \eqref{eq:intro-airy} for all $\beta>0$ in Theorems~\ref{l:ld:sine} and \ref{l:ld:airy}, respectively.

Osada and Tanemura established strong existence and
pathwise uniqueness for the Sine$_\beta$ and Airy$_\beta$
ISDEs with $\beta=1,2,4$ within the respective
classes of solutions considered in
\cite{osada--tanemura2022ptrf,OT.airy}.
For the Sine$_\beta$ ISDE, Tsai established strong
existence and pathwise uniqueness for all
$\beta\ge1$ \cite{Tsai2016}.
To our knowledge, 
Theorem~\ref{l:ld:sine} gives the first construction of global weak solutions of the Sine$_\beta$ ISDE~\eqref{eq:intro-sine} in the collision regime $0<\beta<1$.

Suzuki constructed an unlabeled diffusion with
invariant measure Sine$_\beta$ for every $\beta>0$
\cite{Suzuki2025}.
Assiotis and Suzuki proved that the collision set
is nonpolar for the Sine$_\beta$ Dirichlet form
they consider when $0<\beta<1$
\cite[Theorem~1.5]{AssiotisSuzuki2026}.
Thus, the existence of an unlabeled diffusion does
not by itself resolve the construction of fully
labeled ISDE solutions in the collision regime.

For every $\beta>0$, 
we obtain explicit formulas for the logarithmic derivatives of the Sine$_\beta$ and Airy$_\beta$ point processes
(Propositions~\ref{prop:sine-beta-logarithmic-derivative}
and~\ref{prop:airy-logarithmic-derivative}).
Since the drift in the general ISDE is one half of the logarithmic derivative, 
these formulas show that the fully labeled diffusions 
we construct are weak solutions of \eqref{eq:intro-sine} and \eqref{eq:intro-airy}, respectively
(Theorems~\ref{l:ld:sine} and~\ref{l:ld:airy}).

For the fully labeled Sine$_\beta$ diffusion with $0<\beta<1$,
a collision occurs almost surely for quasi-every initial configuration
(see the remark following Theorem~\ref{l:ld:sine}).

We also determine the sharp local integrability
range of their logarithmic derivatives
(Proposition~\ref{prop:sine-airy-sharp-integrability}): 
for $1\le p<\infty$,
\[
\mathfrak d_\mu^{[1]}
\in L_{\mathrm{loc}}^p(\mathcal C_\mu^{[1]})
\quad\Longleftrightarrow\quad
p<1+\beta.
\]
Thus, the same general construction applies to the equilibrium
dynamics of both bulk and soft-edge limits of random matrix
ensembles throughout the full range $\beta>0$.

The paper is organized as follows.
Section~\ref{s:main-results} introduces the framework,
states the main results, and compares them with previous work.
Sections~\ref{Gibbs:s:3} and~\ref{Gibbs:s:4}
establish the conditional-density and closability results.
Section~\ref{s:pf:weak-sol} constructs the finite-labeled
and fully labeled diffusions and proves the weak ISDE representation.
Section~\ref{s:non-explosion-criterion}
establishes a non-explosion criterion and shows
the sharpness of its Gaussian growth scale.
Section~\ref{s:sine-and-airy} applies the general results
to Sine$_\beta$ and Airy$_\beta$ point processes
and establishes sharp local integrability.

\section{Main results}\label{s:main-results}

Throughout this paper, $C$ denotes a positive constant that may change from line to line.
Its dependence on parameters will be specified when necessary. 

\paragraph{Configuration spaces.}
For a locally compact subset $S \subset \mathbb R^d$, 
let $\mathfrak S(S)$ denote the configuration space over $S$, that is, the space of locally finite counting measures on $S$:
\[
\mathfrak S(S)
=
\left\{
\xi = \sum_i \delta_{x^i}
\mathrel{}\middle|\mathrel{}
x^i\in S,\ 
\xi(K) < \infty
\text{ for every compact }K \subset S
\right\}.
\]
We equip $\mathfrak S(S) $ with the vague topology and denote by $\mathcal B(\mathfrak S(S))$ the induced Borel $\sigma$-field.
Then $\mathfrak S(S) $ is a Polish space and hence standard Borel.
A Borel probability measure on $(\mathfrak S(S), \mathcal B(\mathfrak S(S)))$ is called a point process on $S$.

Throughout the paper, we write
\[
\CX = \mathfrak S(\mathbb R^d).
\]

For $\xi=\sum_i\delta_{x^i}\in\CX$ and Borel
$A\subset\mathbb R^d$, we write
\[
x\in\xi \iff \xi(\{x\})>0,
\qquad
x\in\xi\cap A \iff x\in\xi \text{ and } x\in A.
\]
Sums and products over these indices are understood
to count particles with multiplicity.
In particular, whenever well defined,
\[
\langle f,\xi\rangle
:=
\int_{\mathbb R^d}f(x)\,\xi(dx)
=
\sum_{x\in\xi}f(x)
=
\sum_i f(x^i).
\]

\paragraph{Projections.}
For a Borel set $A \subset \Rd $ and $m \in \N _{0}$, define 
\begin{equation*}
    \pi_{A}(\xi) = \xi|_{A} = \xi(\,\cdot \,\cap A), \quad (\xi \in \CX ),\qquad 
    \CX _{A}^m = \{\xi \in \CX \mid  \xi(A) = m\}.
\end{equation*}

For $R>0$, let
$B_R=\{x\in\Rd:|x|<R\}$,
$\BR=\{x:|x|\le R\}$, and
$\partial B_R=\{x:|x|=R\}$.

We set
\[
\pi_R = \pi_{B_R},\qquad
\pi_R^c = \pi_{\mathbb R^d \setminus B_R},\qquad
\mathfrak S_R^m
= \{\xi \in \mathfrak S : \xi(B_R) = m\}.
\]
Thus the exterior configuration includes the particles on $\partial B_R$.

\subsection{Local functions and logarithmic derivatives}
\label{ss:local-functions}
\paragraph{Local coordinate representations.}
For a measurable function $\varphi : \CX \to \R $, $R > 0$, $m \in \N $, and $\xi \in \CX $, define
\begin{equation}\label{eq:local-coordinate-representation}
\cphiRxim (\bm x_m)
=
\varphi \left(
\sum_{i = 1}^m \delta_{x^i} + \pi_R^c(\xi)
\right),
\qquad \bm x_m \in B_R^m.
\end{equation}
The representation is jointly measurable in $(\xi, \bm x_m)$, symmetric in $\bm x_m$, and depends on $\xi$ only through $\pi_R^c(\xi)$.

For $R > 0$ and $m \in \N $, choose measurable local coordinates $\lRm : \CXRm \to B_R^m$ satisfying
\begin{equation}\label{eq:coordinate}
\pi_R(\xi) = \sum_{i = 1}^m \delta_{x_R^i(\xi)},
\qquad
\lRm (\xi) = (x_R^1(\xi), \ldots, x_R^m(\xi)).
\end{equation}
Then, for every $\xi \in \mathfrak S_R^m$, 
$\varphi(\xi) = \check\varphi_{R, \xi}^{m} \bigl(\mathfrak l_R^m(\xi)\bigr)$, independently of the choice of local coordinates.

\paragraph{Local and smooth functions.}
Let $\varphi : \CX \to \R $ be measurable.
We call $\varphi$ \emph{local} if it is $\sigma[\pi_K]$-measurable for some compact $K \subset \Rd $.
Equivalently, it is $\sigma[\pi_R]$-measurable for some $R \in \N $.
We call $\varphi$ \emph{smooth} if $\cphiRxim \in C^\infty(B_R^m)$ for every $R, m \in \N $ and $\xi \in \CX $.
Set
\[
\Db = \{\varphi : \CX \to \R : \varphi\text{ is measurable and smooth}\},
\qquad
\Dbb = \{\varphi \in \Db : \varphi\text{ is bounded}\}.
\]
We further define
\begin{equation}\label{def:localsmooth}
\Do = \{\varphi \in \Db : \varphi\text{ is local}\},
\qquad
\Dob = \{\varphi \in \Do : \varphi\text{ is bounded}\}.
\end{equation}
The class $\Dob $ generates $\mathcal B(\CX )$, since it contains $\xi \mapsto e^{-\langle f, \xi\rangle}$ for $f \in C_0^\infty(\mathbb R^d)$, $f \ge 0$.
Hence it is dense in $L^p(\CX , \lambda)$ for every finite Borel measure $\lambda$ and $1 \le p < \infty$.

\paragraph{Factorial moment measures.}
Let $m \in \N$ and $\xi = \sum_n \delta_{x^n} \in \CX$.
The \emph{$m$-th factorial measure} $\xi^{[m]}$ of $\xi$ is the permutation-invariant measure on $\Sm$ defined,
when $\xi(\Rd) \ge m$, by
\begin{equation}\label{Gibbs:3}
\xi^{[m]}(d\x) = \xi(dx^1)(\xi - \delta_{x^1})(dx^2) \cdots(\xi - \sum_{n=1}^{m-1}\delta_{x^n})(dx^m).
\end{equation}
We set $\xi^{[m]} = 0$ if $\xi(\Rd) < m$.

For $n,p\in\mathbb N_0$, write
$n^{[p]}=\prod_{k=0}^{p-1}(n-k)$.

The \emph{$m$-th factorial moment measure} is
$\alpha_\mu^{[m]}=\mathbb E^\mu[\xi^{[m]}]$.
When it is locally finite and absolutely continuous
with respect to Lebesgue measure, its density
$\rho^m$ is called the \emph{$m$-th correlation function}.

\paragraph{Campbell measures.}
Throughout this paper, Campbell measures are understood
to be reduced. 
For $m \in \mathbb N$,  let $\mathfrak{S}^{[m]} = \Sm \times \CX $ and $\mathfrak{S}^{[0]} = \CX $.
The \emph{$m$-th  (reduced) Campbell measure} $\Cm $ of a point process $\mu$ is the Borel measure on $\mathfrak S^{[m]}$ defined by
\begin{equation}\label{Campbell:def} 
\Cm (A \times \mathcal A)
=
\mathbb E^\mu
\left[
\int_{\Sm }
\mathbf 1_{A \times \mathcal A}
\left(
\x ,
\xi - \sum_{n = 1}^m \delta_{x^n}
\right)
\xi^{[m]}(d \x )
\right]
\end{equation}
for $A \in \mathcal B(\Sm )$ and $\mathcal A \in \mathcal B(\CX )$.
Equivalently, for every nonnegative measurable function $F$
on $\mathfrak S^{[m]}$,
\begin{equation}\label{Campbell:formula}
\int_{\mathfrak S^{[m]}}
F(\x, \eta)\,\Cm(d\x d\eta)
=
\mathbb E^\mu\left[
\sum_{\substack{i_1,\ldots,i_m\\
\text{pairwise distinct}}}
F\left(
(x^{i_1},\ldots,x^{i_m}),
\xi - \sum_{k=1}^m \delta_{x^{i_k}}
\right)
\right].
\end{equation}
We set $\mathcal C_\mu^{[0]} = \mu$ by convention.
In general, $\Cm $ is only $\sigma$-finite.
Its first marginal is the factorial moment measure $\alpham $.

\paragraph{Logarithmic derivatives.}
Here and below, ``local'' refers to the tagged spatial variables:
\[
L_{\mathrm{loc}}^1
\left((\mathbb R^d)^m \times \mathfrak S,
\mathcal C_\mu^{[m]}\right)
=
\bigcap_{R \in \mathbb N}
L^1 \left(B_R^m \times \mathfrak S,
\mathcal C_\mu^{[m]}\right). 
\]
We write $C_0^\infty(U)$ for the space of smooth functions with compact support in $U$.
\begin{definition}[Logarithmic derivative]\label{Gibbs:dfn:2}
Let $m \in \N $ and $\mu$ be a point process on $\Rd $.
An $ \R ^{d m} $-valued function $ \dm =  ( \dmni )_{1 \leq i \leq d, 1 \leq n \leq m }$ on $\Sm \times \CX $ is called the \emph{($m$-th) logarithmic derivative} of $ \mu$ if 
\begin{equation} \label{:dfn:2:1}
\dm \in  L_{\mathrm{loc}}^{1}\!\left(\Sm \times \CX , \Cm \right) ^{d m}
,\end{equation} 
and 
\begin{equation} \label{:dfn:2:2}
\int_{\Sm \times \CX }  \nabla \varphi (\x , \xi) \, \Cm (d \x d\xi) = - \int_{\Sm \times \CX } \varphi(\x , \xi) \, \dm (\x , \xi) \Cm (d \x d \xi)
\end{equation}
for each $ \varphi (\x , \xi) \in C_0^{\infty}(\Sm ) \otimes \Dob $.
Here, $ {\nabla} \varphi = ({\partial_{n, i}} \varphi ( \x , \xi))_{1 \leq i \leq d, 1 \leq n \leq m}$ and $\partial_{n, i}  = {\partial } / {\partial x_{i}^{n}}$.
\end{definition}
\begin{rem}
We refer to the $1$-logarithmic derivative simply as the logarithmic derivative.
Its existence implies:
\begin{condition}{LM}\label{condi:LM1}
    $\mathbb E^\mu[\xi(K)] < \infty$ for every compact $K \subset \Rd$.
\end{condition}
Indeed, for a compact $K\subset\Rd$, choose
$\psi\in C_0^\infty(\Rd)$ with $\partial_1\psi=1$
on a neighborhood of $K$.
By \eqref{:dfn:2:1} and \eqref{:dfn:2:2} with
$\varphi(x,\xi)=\psi(x)$, we have
$\partial_1\psi\in L^1(\mathcal C_\mu^{[1]})$.
Hence
\[
\mathbb E^\mu[\xi(K)]
=\mathcal C_\mu^{[1]}(K\times\CX)
\le \int_{\Rd\times\CX}
|\partial_1\psi(x)|\,\mathcal C_\mu^{[1]}(dx\,d\xi)
<\infty.
\]
\end{rem}

\subsection{Local laws conditioned on the exterior configuration}
\label{subsec:exterior-density}

Fix $R > 0$ and $m \in \N _0$ with $\mu(\CXRm ) > 0$.
Set
\[
\mu_R^m(d \xi)
=
\frac{\mathbf 1_{\CXRm }(\xi)}{\mu(\CXRm )}\,\mu(d \xi),
\qquad
\mu_R^{m, c} = \mu_R^m \circ (\pi_R^c)^{-1}.
\]
Let
\begin{equation}\label{Gibbs:2}
\mu_{R, \eta}^m(d \zeta)
=
\mu_R^m \bigl(
\pi_R(\xi) \in d \zeta
\,\big|\,
\pi_R^c(\xi) = \pi_R^c(\eta)
\bigr)
\end{equation}
be the regular conditional law under $\mu_R^m$ of the
configuration of exactly $m$ particles in $B_R$ given the
exterior configuration, 
defined for $\mu_R^{m,c}$-a.e.\ $\eta$ and chosen to depend on $\eta$ only through $\pi_R^c(\eta)$.

Let $\check\mu_{R, \eta}^m$ be the unique symmetric probability measure on $B_R^m$ whose push-forward under $\bm x_m \mapsto \sum_{i = 1}^m \delta_{x^i}$ is $\mu_{R, \eta}^m$.
Let $\Po $ be the homogeneous Poisson point process on $\Rd $ with unit intensity, and set
\[
\Po _R^m(\cdot)
=
\Po \bigl(\pi_R(\xi) \in \cdot\,\big|\,\xi(B_R) = m\bigr).
\]
The symmetric coordinate law of $\Po _R^m$ is the uniform probability measure on $B_R^m$.

Whenever $\mu_{R, \eta}^m \ll \Po _R^m$, define
\begin{equation}\label{eq:density-sigma}
\mathfrak m_{R, \eta}^m
= \frac{d \mu_{R, \eta}^m}{d \Po _R^m},
\qquad
\mathfrak m_{R, \eta}^{[m]}
= \frac{d \check\mu_{R, \eta}^m}{d \bm x_m}.
\end{equation}
Hence
\begin{equation}\label{eq:conditional-density-normalization}
\mathfrak m_{R, \eta}^m \left(\sum_{i = 1}^m \delta_{x^i}\right)
=
|B_R|^m \mathfrak m_{R, \eta}^{[m]}(\bm x_m)
\quad\text{for a.e. }\bm x_m \in B_R^m.
\end{equation}
For $m=0$, the conditional law and its symmetric coordinate law are the Dirac measures at the empty configuration and the empty tuple, respectively.

\subsection{Main result: Existence and regularity of conditional densities}
\begin{asmp}[Existence of a logarithmic derivative]
\label{assumption:logderi}
The point process $\mu$ admits a logarithmic derivative $\mathfrak d_\mu^{[1]}$ in the sense of Definition~\ref{Gibbs:dfn:2}.
\end{asmp}

For an open set $U \subset \mathbb R^k$ with $k\in\N$ and $1 \le p < \infty$, 
we denote by $W_{\mathrm{loc}}^{1, p}(U)$ the space of functions $f \in L_{\mathrm{loc}}^p(U)$ whose distributional derivatives belong to $L_{\mathrm{loc}}^p(U)$.

\begin{thm}\label{Gibbs:l:4}
Assume Assumption~\ref{assumption:logderi}.
For every $R, m \in \mathbb N$ with $\mu(\mathfrak S_R^m) > 0$,
\[
\mu_{R, \xi}^m \ll \Po _R^m,
\qquad
\mathfrak m_{R, \xi}^{[m]}
\in W_{\mathrm{loc}}^{1, 1}(B_R^m)
\quad\text{for $\mu_R^{m,c}$-a.e.\ $\xi$}.
\]
Moreover, the density admits a representative continuous along almost every line parallel to the coordinate axes in $B_R^m$.

Set
$\mathfrak m_R^{[m]}
=\int \mathfrak m_{R,\xi}^{[m]}\,\mu_R^{m,c}(d\xi)$.
Then $\mathfrak m_R^{[m]}\in W_{\mathrm{loc}}^{1,1}(B_R^m)$.

If, in addition, $\mathfrak d_\mu^{[1]}
\in L_{\mathrm{loc}}^p(\mathcal C_\mu^{[1]})^d$
for some $1<p<\infty$, then, for $\mu_R^{m,c}$-a.e.\ $\xi$,
\begin{equation}\label{eq:density-sobolev-p}
(\mathfrak m_{R,\xi}^{[m]})^{1/p},
\quad
(\mathfrak m_R^{[m]})^{1/p}
\in W_{\mathrm{loc}}^{1,p}(B_R^m).
\end{equation}
\end{thm}
\begin{rem}
The averaged density $\mathfrak m_R^{[m]}$ is a normalized $m$-th Janossy density.
The existence of these Janossy densities does not ensure the local finiteness of higher-order factorial moment measures, and hence does not guarantee locally integrable correlation functions.
\end{rem}

\subsection{Dirichlet forms on configuration spaces}

\paragraph{Terminology.}
We use the standard notions of closability, strong locality,
quasi-regularity, capacity, nests, quasi-continuity, and
properly exceptional sets; see \cite{FOT,ChenFukushima,MaR}.
We write ``q.e.'' for quasi-everywhere with respect
to the $1$-capacity of the relevant Dirichlet form.
For the diffusions considered here, 
every set of zero $1$-capacity is contained in a Borel properly exceptional set.
For a function $f$ in the domain of a quasi-regular
Dirichlet form, $\widetilde f$ denotes its
quasi-continuous version, unique q.e.

\paragraph{Construction of the unlabeled forms.}
We follow \cite{h.osada.1996,KOT2020}
in constructing the Dirichlet forms below.

For $m \in \N$, let $f$ and $g$ be smooth functions
of $\x = (x^1,\ldots,x^m)$.
Define
\begin{align}\notag 
\DDm [f, g](\x ) = 
\frac{1}{2} \sum_{n = 1}^{m} 
 \nabla _{n} {f}({\x }) \cdot \nabla _{n} g(\x ) 
,\end{align}
where
$\nabla_n f(\x) = (\partial_{n,i}f(\x))_{i=1}^d$,
$\partial_{n,i}f(\x) =
\frac{\partial f}{\partial x_i^n}(\x)$,
and $\cdot$ denotes the Euclidean inner product.

Throughout this subsection, $\varphi$ and $\psi $ denote smooth functions on $\CX $.
Define
\begin{align}
	\bbDR [\varphi, \psi](\xi) = 
    \begin{cases}
        \DDm [\cphiRxim , \cpsiRxim ](\lRm (\xi)), & \xi(B_R ) = m \in \N  \\[2mm]
	 0, & \xi(B_R ) = 0,
    \end{cases}
\end{align}
where $\cphiRxim $ and $\cpsiRxim $ are the local coordinate representations defined in \eqref{eq:local-coordinate-representation}.
Then $\bbDR [\varphi, \varphi](\xi)$ is non-decreasing in $R $ for every $\varphi $, and hence we may define 
\begin{equation*}
    	\bbD  [\varphi , \varphi ](\xi) = \lim_{R \rightarrow \infty} \bbDR [\varphi , \varphi ](\xi) \le \infty
.\end{equation*}
The carr\'{e} du champ $\bbD [\varphi , \psi ](\xi) $ is defined by polarization for $\xi $ such that $\bbD [\varphi , \varphi ](\xi) < \infty $ and $\bbD [\psi , \psi ](\xi) < \infty $. 

We now set
\begin{align}\label{:ED}
\Emu (\varphi, \psi)
& =
\int_{\CX } \bbD [\varphi, \psi](\xi)\,\mu(d \xi),
\\\notag
\Dbmu
& =
\left\{
\varphi \in \Db \cap L^2(\CX , \mu) :
\Emu (\varphi, \varphi) < \infty
\right\},
\\\notag
\Domu
& = \Dbmu \cap \Do .
\end{align}
Under \ref{condi:LM1}, 
$\Domu$ and $\Dbmu$ are dense in $L^2(\CX,\mu)$ by Lemma~\ref{l:dense}.

When $(\Emu , \Dbmu )$ is closable, we denote its closure by $(\mathscr E^\mu, \mathscr D_{\mathrm{lwr}}^\mu)$ and call it the \emph{lower form}.
When $(\Emu , \Domu )$ is closable, we denote its closure by $(\mathscr E^\mu, \mathscr D_{\mathrm{upr}}^\mu)$ and call it the \emph{upper form}. 
Whenever both forms are closable,
the lower form is an extension of the upper form.

\subsection{Main result: Closability and quasi-regularity of unlabeled forms}
\begin{thm}\label{Gibbs:l:5}
Assume Assumption~\ref{assumption:logderi}.
Then the following hold.
\begin{enumerate}
\item[(1)]
  The symmetric forms $(\Emu , \Domu )$ and $(\Emu , \Dbmu )$ are closable on $L^2(\CX , \mu)$.

\item[(2)]
  The upper form $(\mathscr E^\mu, \mathscr D_{\mathrm{upr}}^\mu)$ is a strongly local, quasi-regular Dirichlet form.
  There exists a $\mu$-reversible conservative diffusion properly associated with this form.
\end{enumerate}
\end{thm}

\begin{rem}
The conditional density regularity in Theorem~\ref{Gibbs:l:4} yields the closability of both symmetric forms.
Condition~\ref{condi:LM1} follows from Assumption~\ref{assumption:logderi} and is used for density of the domains and quasi-regularity of the upper closure. 
\end{rem}

\subsection{Infinite-dimensional SDEs for labeled particles}
Let $\mathfrak M$ be the space of all nonnegative
Borel measures on $\Rd$, not necessarily locally finite.
Define $\widehat{\ulab}:(\Rd)^\N\to\mathfrak M$, $\widehat{\ulab}(\bm x)
=\sum_{i=1}^\infty\delta_{x^i}$. 
Set
\[
\Slab=\widehat{\ulab}^{-1}(\CX),
\qquad
\ulab=\widehat{\ulab}|_{\Slab}:\Slab\to\CX.
\]

For a Borel set $\SSsde \subset \mathfrak S$, set
\[
\SSSsde = \Slab \cap \ulab^{-1}(\SSsde),
\qquad
\SSSsdeone
=
\left\{
(x,\xi) \in \Rd \times \CX :
\delta_x + \xi \in \SSsde
\right\}.
\]

Let $\sigma : \SSSsdeone \to \mathbb R^{d\times d}$
and $\mathfrak b : \SSSsdeone \to \Rd$
be Borel measurable.
For $\bm X=(X^i)_{i \in \N }$, set
$\mathfrak X_t^{i\diamond}
= \sum_{j\ne i}\delta_{X_t^j}$.
We consider the following ISDE for
$\bm X =(X^i)_{i \in \N }$ with state space $\SSSsde$:
\begin{equation}\label{:IFCa}
dX_t^i
=
\sigma(X_t^i,\mathfrak X_t^{i\diamond})\,dB_t^i
+
\mathfrak b(X_t^i,\mathfrak X_t^{i\diamond})\,dt,
\qquad i\in\N.
\end{equation}
Here, $\bm B=(B^i)_{i\in\N}$ is a sequence of independent standard $d$-dimensional Brownian motions starting at the origin.

We use the notion of weak solution in the sense of
Ikeda and Watanabe \cite[Chapter~IV, Definition~1.2]{IW},
with the local integrability conditions of
\cite[Chapter~II, Definition~1.6]{IW}.
\begin{definition}[Weak solution]\label{d:IFC}
A weak solution of ISDE \eqref{:IFCa} is a pair of $(\mathbb R^d)^{\mathbb N}$-valued processes $(\bm X, \bm B)$ on a filtered probability space $(\Omega, \mathscr F,(\mathscr F_t)_{t \ge 0}, P)$ satisfying the usual conditions, with the following properties.
\begin{enumerate}
\item[(i)]
    $\bm X = (X^i)_{i \in \mathbb N}$ is an $(\mathscr F_t)$-adapted, $\SSSsde $-valued continuous process.

\item[(ii)]
    The processes $(B^i)_{i\in\N}$ are independent standard $d$-dimensional $(\mathscr F_t)$-Brownian motions starting at the origin.

\item[(iii)]
    For each $i \in \N$, the coefficient processes
    \[
    \Phi^i(t) = \sigma(X_t^i,\mathfrak X_t^{i\diamond}),
    \qquad
    \Psi^i(t) = \mathfrak b(X_t^i,\mathfrak X_t^{i\diamond})
    \]
    admit predictable versions satisfying
    \[
    \int_0^T \|\Phi^i(t)\|_{\mathrm{HS}}^2\,dt
    +
    \int_0^T |\Psi^i(t)|\,dt
    < \infty
    \quad P\text{-a.s. for every }T<\infty.
    \]

\item[(iv)]
    Almost surely, for all $i\in\N$ and $t\ge0$,
    \begin{equation}\label{generalISDE}
    X_t^i-X_0^i
    =
    \int_0^t \sigma(X_s^i,\mathfrak X_s^{i\diamond})\,dB_s^i
    +
    \int_0^t \mathfrak b(X_s^i,\mathfrak X_s^{i\diamond})\,ds.
    \end{equation}
    \end{enumerate}
    We say that a weak solution starts from $\bm x\in\SSSsde$ if $P(\bm X_0=\bm x)=1$.
\end{definition}

\subsection{Main result: Weak solutions of ISDEs}\label{ss:main:isde}

Under Assumption~\ref{assumption:logderi},
for every $m \in \mathbb N_0$, 
let $\mathfrak X^{[m]}$ be the diffusion associated with the upper $m$-labeled form $(\mathscr E^{[m]}, \mathscr D_{\mathrm{upr}}^{[m]})$ on $L^2(\mathfrak S^{[m]} ,\mathcal C _{\mu}^{[m]})$ (Lemmas~\ref{l:campbell-forms} and~\ref{l:campbell-diffusion}).
We refer to $m$ as the level of $\mathfrak X^{[m]}$. 
Let $\zeta^{[m]}$ and $P_z^{[m]}$ denote its lifetime and law starting from $z \in \mathfrak S^{[m]}$, respectively, 
and let $\operatorname{Cap}^{[m]}$ denote the $1$-capacity of the form.

For $m \ge 1$, write $\mathfrak X^{[m]} = (\bm X^{[m]}, \mathfrak X^{[m],*})$ and set
\begin{equation}\label{eq:tag-exit-times}
\sigma_q^{[m]}
=\inf\{0\le t<\zeta^{[m]}:|\bm X_t^{[m]}|\ge q\},
\qquad
\zeta_{\mathrm{tag}}^{[m]}
=\lim_{q\to\infty}\sigma_q^{[m]},
\end{equation}
where $q \in \mathbb N$ and $\inf \varnothing = \infty$.

\begin{asmp}[One-tag non-explosion]
\label{assumption:non-explosion}
\begin{equation*}\tag{NE}\label{condition:non-explosion}
P_z^{[1]}(\zeta_{\mathrm{tag}}^{[1]}=\infty)=1
\quad\text{for $\operatorname{Cap}^{[1]}$-q.e.\
$z\in\mathfrak S^{[1]}$}.
\end{equation*}
\end{asmp}
For $\bm x \in \Slab $, define
\begin{equation}\label{eq:full-delabeling-map}
\mathfrak u^{[0, \infty]}(\bm x) =
\ulab (\bm x) =
\sum_{i = 1}^\infty \delta_{x^i},
\qquad
\mathfrak u^{[m, \infty]}(\bm x)
= \left(\bm x_m, \sum_{i > m} \delta_{x^i}\right),
\quad m \in \mathbb N.
\end{equation}

\begin{thm}\label{l:weak-sol}
Assume Assumptions~\ref{assumption:logderi} and~\ref{assumption:non-explosion}.
There exists a Borel set $\fSo \subset \mathfrak S$, invariant for $\mathfrak X^{[0]}$, such that
\[
\operatorname{Cap}^{[0]}(\mathfrak S \setminus \fSo ) = 0.
\]
There exists a measurable family $(\mathbb P_{\bm x})$,
indexed by $\bm x\in\Slab\cap\ulab^{-1}(\fSo)$,
such that $\bm X=(X^i)_{i\in\mathbb N}$ is a continuous
strong Markov process starting from $\bm x$ under $\mathbb P_{\bm x}$.
For every such $\bm x$, the following hold.
\begin{enumerate}
\item[(1)]
For every $m \in \mathbb N_0$,
\[
\mathbb P_{\bm x} \circ
(\mathfrak u^{[m, \infty]})^{-1}
= P_{\mathfrak u^{[m, \infty]}(\bm x)}^{[m]}
\]
as an identity of path laws.

\item[(2)]
  There exists an $(\mathbb R^d)^{\mathbb N}$-valued Brownian motion $\bm B = (B^i)_{i \in \mathbb N}$ such that $(\bm X, \bm B)$ is a weak solution of
\begin{equation}\label{eq:ISDE}
d X_t^i = d B_t^i +
\frac12 \mathfrak d_\mu^{[1]}
(X_t^i, \mathfrak X_t^{i \diamond})\,d t,
\qquad i \in \mathbb N,
\end{equation}
in the sense of Definition~\ref{d:IFC} with $\SSsde = \fSo $. 
Here, $\mathfrak X_t^{i \diamond} = \sum_{j \ne i} \delta_{X_t^j}$.

\item[(3)]
\[
\mathbb P_{\bm x} \left(
\bm X_t \in \Slab \cap \ulab ^{-1}(\fSo )
\text{ for all }t \ge 0
\right) = 1.
\]
\end{enumerate}
\end{thm}

\begin{rem}
By Lemma~\ref{lem:non-explosion-criterion},
Assumption~\ref{assumption:non-explosion} follows from
Assumption~\ref{assumption:logderi} if $\mathbb E^\mu[\xi(B_R)]=O(e^{cR^2})$ as $R\to\infty$ for some $c>0$.
\end{rem}

\begin{rem}
Simplicity of $\mu$ follows from Theorem~\ref{Gibbs:l:4}.
Moreover, unlike the constructions in
\cite[Theorem~2.4, (M.3)]{osada2010non-explosion}
and \cite[Theorem~2.6, (A.4)]{h.osada.2012.ptrf},
Theorem~\ref{l:weak-sol} does not require
the set of non-simple configurations to have zero capacity,
and hence does not assume non-collision.
\end{rem}

\subsection{Applications to Sine\texorpdfstring{$_\beta$}{-beta} and Airy\texorpdfstring{$_\beta$}{-beta} point processes}\label{ss:examples}
For $\beta,\rho>0$, 
let $\mu_{\mathrm{sine},\beta,\rho}$ denote the law of the Sine$_\beta$ point process 
with intensity $\rho$.
For $\beta>0$, 
let $\mu_{\mathrm{Airy},\beta}$ denote the law of the Airy$_\beta$ point process.
We construct weak solutions to the associated ISDEs
for all $\beta>0$. 

\begin{thm}[Sine$_\beta$ point processes]
\label{l:ld:sine}
For every $\beta,\rho>0$,
$\mu=\mu_{\mathrm{sine},\beta,\rho}$ satisfies
Assumptions~\ref{assumption:logderi} and \ref{assumption:non-explosion}.
Its logarithmic derivative is given by
\begin{equation}\label{eq:sine-beta-logarithmic-derivative}
\mathfrak d_\mu^{[1]}(x,\xi)
=
\beta\lim_{r\to\infty}
\sum_{\substack{y\in\xi\\ |x-y|<r}}\frac{1}{x-y}
\qquad
\text{for $\mathcal C_\mu^{[1]}$-a.e.\ $(x,\xi)$.}
\end{equation}
Consequently, the conclusions of Theorems~\ref{Gibbs:l:4},
\ref{Gibbs:l:5}, and~\ref{l:weak-sol} hold.
In particular, for quasi-every initial configuration and any labeling of its particles, the fully labeled diffusion constructed in Theorem~\ref{l:weak-sol} is a weak solution of ISDE \eqref{eq:intro-sine}:
\[
\begin{aligned}
dX_t^i
&=dB_t^i+
\frac{\beta}{2}\lim_{r\to\infty}
\sum_{\substack{j\in\mathbb Z\setminus\{i\}\\
|X_t^i-X_t^j|<r}}
\frac{1}{X_t^i-X_t^j}\,dt,
&& i\in\mathbb Z.
\end{aligned}
\]
\end{thm}
\begin{rem}
The Dirichlet form considered in
\cite{AssiotisSuzuki2026,AssiotisSuzukiTail2026}
coincides with our upper form for the unit-intensity
Sine$_\beta$ point process by bounded truncation.
By \cite[Corollary~1.4]{AssiotisSuzukiTail2026},
the fully labeled diffusion in Theorem~\ref{l:ld:sine}
exhibits a collision almost surely for quasi-every
initial configuration when $0<\beta<1$.
The same holds for every intensity by scaling.
\end{rem}

\begin{thm}[Airy$_\beta$ point processes]
\label{l:ld:airy}
For every $\beta>0$, $\mu=\mu_{\mathrm{Airy},\beta}$
satisfies Assumptions~\ref{assumption:logderi}
and~\ref{assumption:non-explosion}.
Its logarithmic derivative is given by
\begin{equation}\label{eq:airy-logarithmic-derivative}
\mathfrak d_\mu^{[1]}(x,\xi)
=
\beta\lim_{r\to\infty}
\left\{
\sum_{\substack{y\in\xi\\ |y|<r}}\frac{1}{x-y}
-\frac{2\sqrt r}{\pi}
\right\}
\qquad
\text{for $\mathcal C_\mu^{[1]}$-a.e.\ $(x,\xi)$.}
\end{equation}
Consequently, the conclusions of Theorems~\ref{Gibbs:l:4},
\ref{Gibbs:l:5}, and~\ref{l:weak-sol} hold.
In particular, for quasi-every initial configuration and any labeling of its particles, the fully labeled diffusion constructed in Theorem~\ref{l:weak-sol} is a weak solution of ISDE \eqref{eq:intro-airy}:
\[
\begin{aligned}
dX_t^i
&=dB_t^i+
\frac{\beta}{2}\lim_{r\to\infty}
\left\{
\sum_{\substack{j\in\mathbb N\setminus\{i\}: \,
|X_t^j|<r}}
\frac{1}{X_t^i-X_t^j}
-\frac{2\sqrt r}{\pi}
\right\}dt,
&& i\in\mathbb N.
\end{aligned}
\]
\end{thm}
For quasi-every initial configuration and every enumeration of its
particles, the fully labeled processes in Theorems~\ref{l:ld:sine}
and~\ref{l:ld:airy} satisfy \eqref{eq:intro-sine} and
\eqref{eq:intro-airy}, respectively.
Apply \eqref{Campbell:formula} with $m=1$ to
\eqref{eq:sine-beta-logarithmic-derivative} and
\eqref{eq:airy-logarithmic-derivative} under the respective laws.
In either case, for $\mu$-a.e.\ $\xi$ the identity holds at
$(x,\xi-\delta_x)$ for every $x\in\xi$.
The occupation time of the exceptional configurations under the
unlabeled diffusion has zero Revuz measure.
By Theorem~\ref{l:weak-sol}(1) with $m=0$, the identity therefore
holds simultaneously for all labels at Lebesgue-a.e.\ time,
almost surely. Substitution in \eqref{eq:ISDE} gives the assertion.
\begin{prop}[Sharp local integrability]\label{prop:sine-airy-sharp-integrability}
Let $\beta,\rho>0$ and let $\mu$ be either
$\mu_{\mathrm{sine},\beta,\rho}$ or $\mu_{\mathrm{Airy},\beta}$.
Then, for $1 \le p < \infty$,
\[
\mathfrak d_\mu^{[1]}
\in L_{\mathrm{loc}}^p(\mathcal C_\mu^{[1]})
\quad\Longleftrightarrow\quad
p < 1 + \beta.
\]
\end{prop}

\subsection{Comparison with previous work}
\paragraph{Positioning.}

Infinite-particle dynamics have been studied through
various approaches, including direct analysis of ISDEs
and Dirichlet form methods.
We adopt the latter approach, taking a point process
as the reference measure and building on
\cite[Theorem~2 and proof of Theorem~4]{h.osada.1996}.

Earlier closability results often relied on model-specific
information on conditional laws, including quasi-Gibbs
estimates for logarithmically interacting systems
\cite{h.osada.2013.aop}.
An earlier Campbell-disintegration argument for
conditional absolute continuity and, for $d=1$, closability
appeared in the author's thesis
\cite[Corollary~4.2.4 and Theorem~4.2.6]{OsadaThesis2020},
assuming correlation functions of all orders.
We remove this assumption by establishing consistency
of conditional logarithmic derivatives and local Sobolev
regularity of conditional densities, yielding closability
of both forms without model-specific density estimates
or explicit interaction potentials.

The construction of fully labeled weak solutions in
\cite[Theorems~2.6 and~2.7]{h.osada.2012.ptrf}
assumed, among other conditions, closability of
finite-level forms, non-collision, and a first-moment
growth condition ensuring tagged-particle non-explosion.
Under the logarithmic-derivative and one-tag
non-explosion assumptions, we establish delabeling
consistency of finite-labeled diffusions up to the lifetime
of the diffusion with more labels (Proposition~\ref{prop:delabeling-lifetime})
and construct a fully labeled process whose particles
exhaust the unlabeled configuration at all times
(Proposition~\ref{prop:fully-labeled-process}).
A key contribution of this work is to lift the diffusion from
configuration space to the infinite product space 
even when collisions are possible, 
without requiring a pathwise labeling of the unlabeled trajectories.

Finite-particle approximation provides a complementary
approach to infinite-particle dynamics.
Kawamoto and Osada established approximation results
for the Airy$_\beta$ ($\beta=1,2,4$), Ginibre,
and Sine$_2$ dynamics
\cite{KawamotoOsada2018,KawamotoOsada2019},
and developed a general framework for dynamical
universality using Dirichlet forms
\cite{KawamotoOsada2022}.
In contrast, our construction starts from the
limiting point process and its logarithmic derivative,
without requiring convergence of finite-particle dynamics.

\paragraph{Related works.}
For canonical Gibbs measures, Albeverio, Kondratiev,
and R\"ockner established an integration-by-parts
characterization under conditions on the pair potential
and constructed the associated diffusions
\cite[Theorems~4.3 and~5.2]{AKR1998Gibbs}.
Their general closability result also applies beyond
the Gibbs setting under an $L^2$ integration-by-parts
hypothesis \cite[Proposition~5.1]{AKR1998Gibbs}. 
Yoo~\cite{yoo.2005} constructed Dirichlet forms and
diffusions for certain determinantal point processes.
Georgii and Yoo~\cite{geo.-yoo.2005} studied
Papangelou intensities and Gibbsian specifications,
and Yoo~\cite[Theorem~3.5]{yoo.2006} established
the Gibbs property for a class of determinantal
point processes.

The quasi-Gibbs property was established for
Sine$_\beta$ ($\beta=1,2,4$) and Ginibre
\cite[Theorems~2.2 and~2.3]{h.osada.2013.aop},
and for Airy$_\beta$ ($\beta=1,2,4$) and Bessel
point processes
\cite{OT.airy,HondaOsada2015}.
For Ginibre, Osada's quasi-Gibbs result implies
equivalence of the conditional laws to Lebesgue
measure on fixed-particle-number sectors.
Ghosh and Peres~\cite{GP.rigidity}
established number rigidity and the same equivalence.
Osada and Shirai~\cite[Theorem~1.1]{OsadaShirai2016}
proved that reduced Palm measures are mutually
absolutely continuous when the numbers of conditioned
points agree, and mutually singular otherwise.
Bufetov~\cite{Bufetov2020Conditional} and
Bufetov and Qiu~\cite{BufetovQiu2017Conditional}
described conditional measures of the Sine$_2$
and Ginibre point processes, respectively,
as orthogonal polynomial ensembles with explicit weights.

For labeled dynamics,
Osada~\cite[Section~3 and Theorem~2.4]{osada2010non-explosion}
developed finite-volume symmetrization under delabeling
and identified finite-labeled diffusions with particles
followed along unlabeled configuration paths
under non-collision and tagged-particle non-explosion.
H. Osada and the author~\cite[Section~9.2, Theorem~9.2]{osada2025}
constructed a fully labeled process from consistent
finite-level laws, using non-collision through
\cite[Lemma~9.2]{osada2025}.

For Sine$_\beta$, Spohn~\cite{Spohn1987} constructed
the $L^2$ Markov semigroup of the unlabeled equilibrium dynamics
at $\beta=2$, and Katori and
Tanemura~\cite{KatoriTanemura2010} constructed
determinantal infinite-particle dynamics at $\beta=2$.
Osada~\cite[Theorems~2.4 and~2.5]{h.osada.2012.ptrf}
constructed labeled weak solutions of the associated
ISDEs for $\beta=1,2,4$.
Tsai~\cite{Tsai2016} proved strong existence and
pathwise uniqueness for $\beta\ge1$, while
Assiotis and Li~\cite[Theorem~B]{AssiotisLi2026}
established finite-particle convergence to strong ISDE
solutions for $\beta\ge1$ under regular initial conditions.
Suzuki~\cite[Corollary~4.19]{Suzuki2025}
constructed a quasi-regular Dirichlet form and its
associated diffusion with symmetrizing measure
Sine$_\beta$ for every $\beta>0$.
For $\beta=1,2,4$, his monotone-limit form coincides
with the upper form
\cite[Remark~4.17]{Suzuki2025}.
Assiotis and Suzuki~\cite[Theorem~1.5]{AssiotisSuzuki2026}
showed that the collision set of the diffusion associated
with the upper form is polar if and only if $\beta\ge1$;
see also \cite[Corollary~1.4]{AssiotisSuzukiTail2026}.

For Airy$_\beta$, 
Pr\"ahofer and Spohn~\cite{PrahoferSpohn2002}
introduced the Airy$_2$ process as a scaling limit
of the PNG model; see also Johansson~\cite{Johansson2003}.
This process describes the motion of the rightmost particle in the extended Airy kernel dynamics.
For infinite-particle dynamics,
Katori and Tanemura~\cite{KatoriTanemura2009Airy}
constructed a determinantal relaxation process toward the Airy$_2$ point process.
Osada and Tanemura~\cite[Theorems~2.2--2.4]{OT.airy}
constructed Airy$_\beta$ diffusions and established
strong existence and pathwise uniqueness for the
associated ISDEs when $\beta=1,2,4$
within the solution classes considered there.
For $\beta=2$, they also identified the dynamics with the process defined by the extended Airy kernel; 
see \cite[Theorem~2.6]{OT.airy}.
Kawamoto~\cite[Section~6.2]{Kawamoto2026}
established the coincidence of the upper and lower Dirichlet forms for $\beta=1,4$.
Landon~\cite[Theorems~1.2 and~1.4]{Landon2020}
constructed stationary edge dynamics for $\beta\ge1$
and established a renormalized time-integrated form of the limiting SDE.

Corwin and Hammond~\cite{CorwinHammond2014}
constructed the Airy line ensemble at $\beta=2$ 
and established the Brownian Gibbs property of its parabolically shifted and rescaled version. 
Gorin, Xu, and Zhang~\cite{GorinXuZhang2024}
constructed the Airy$_\beta$ line ensemble for every $\beta>0$,
while Huang and Zhang~\cite{HuangZhang2026}
characterized it through a stochastic evolution equation
for its Stieltjes transform and derived localized SDEs
for finitely many poles.

These works provide descriptions of Airy$_\beta$
dynamics through line ensembles and pole evolution.
Our approach provides a complementary construction
directly in particle coordinates.
For every $\beta>0$, we construct fully labeled
weak solutions of ISDEs with drifts determined by
the logarithmic derivative of the Airy$_\beta$
point process, without assuming non-collision or
prescribing collision boundary conditions.

Understanding the precise relationship between these
constructions is a natural and important problem.
Our canonical Dirichlet-form-based ISDE realization
allows stochastic calculus to be applied to individual
particle trajectories and provides a framework for
further analysis of infinite-particle dynamics.

\section{Conditional densities from logarithmic derivatives}\label{Gibbs:s:3}

In this section, we prove Theorem~\ref{Gibbs:l:4}.

We first derive an integration-by-parts identity on
fixed particle-number sectors (Lemma~\ref{Gibbs:l:15-local}).
Campbell disintegration then yields conditional
integration-by-parts identities, from which the existence
and Sobolev regularity of conditional densities follow. 

\subsection{Sectorwise consistency of the logarithmic derivatives}

\paragraph{Delabeling maps and particle-number sectors.}

For $0 \le i \le j$, define the delabeling map $\mathfrak u^{[i, j]} : \mathfrak S^{[j]} \to \mathfrak S^{[i]}$ by
\begin{equation}\label{eq:delabeling-0m}
\mathfrak u^{[i, j]}(\bm x_j, \xi)
=
\begin{cases}
\displaystyle
\left(
\bm x_i,
\xi + \sum_{k = i + 1}^j \delta_{x^k}
\right),
& 1 \le i \le j,\\[2mm]
\displaystyle
\xi + \sum_{k = 1}^j \delta_{x^k},
& i = 0.
\end{cases}
\end{equation}
Here and below, we use the conventions $\bm x_0 = \varnothing$, $B_R^0 = \{\varnothing\}$, and $\mathfrak  u ^{[i, i]}
= \operatorname{id}_{\mathfrak S^{[i]}}$.

For $j, p \in \mathbb N_0$ with $p \ge j$ and $R > 0$, put
\begin{equation}\label{eq:particle-number-sector}
G_{R, p}^{[j]}
=
\left\{
z = (\bm x_j, \xi) \in \mathfrak S^{[j]} :
\bm x_j \in B_R^j,\
\mathfrak u^{[0, j]}(z)(\partial B_R) = 0,\
\mathfrak u^{[0, j]}(z)(B_R) = p
\right\}.
\end{equation}

\begin{lem}[Sectorwise consistency of the logarithmic derivative]
\label{Gibbs:l:15-local}
Assume \asmpref{assumption:logderi}.
Fix $j \in \mathbb N$, $R > 0$, and $p \ge j$.
Let $\bm x_j = (x^i)_{i=1}^{j}$. 
For $a = 1, \ldots, j$, set
\begin{equation}\label{eq:sector-log-derivative}
D_a^{[j]}(\bm x_j, \xi)
=
\mathfrak d_\mu^{[1]}
\left(
x^a,\,
\xi +
\sum_{\substack{1 \le b \le j\\ b \ne a}}
\delta_{x^b}
\right).
\end{equation}
Then $D_a^{[j]} \in L_{\mathrm{loc}}^1 (G_{R, p}^{[j]}, \mathcal C_\mu^{[j]})$ and, for every $\varphi \in C_0^\infty(B_R^j) \otimes \Dob $, 
\begin{equation}\label{eq:sector-log-derivative-ibp}
\int_{G_{R, p}^{[j]}}
\nabla_a \varphi\,
d \mathcal C_\mu^{[j]}
=
-
\int_{G_{R, p}^{[j]}}
\varphi D_a^{[j]}\,
d \mathcal C_\mu^{[j]}
.
\end{equation}
\end{lem}

\begin{proof}
We prove the assertion for $a = 1$.

By \eqref{Campbell:formula}, we obtain
\begin{equation}\label{eq:sector-pushforward-1j}
\left(
\mathbf 1_{G_{R, p}^{[j]}} \mathcal C_\mu^{[j]}
\right) \circ (\mathfrak u^{[1, j]})^{-1}
=
(p - 1)^{[j - 1]}
\mathbf 1_{G_{R, p}^{[1]}} \mathcal C_\mu^{[1]} .
\end{equation}
Hence, for every compact $K \subset B_R^j$,
\[
\begin{aligned}
&\int_{G_{R, p}^{[j]} \cap (K \times \CX )}
|D_1^{[j]}|\,d \mathcal C_\mu^{[j]}
\\
&\quad\le
(p - 1)^{[j - 1]}
\int_{B_R \times \CX }
|\mathfrak d_\mu^{[1]}(x, \eta)|
\mathbf 1_{G_{R, p}^{[1]}}(x, \eta)\,
\mathcal C_\mu^{[1]}(d x, d \eta)
< \infty .
\end{aligned}
\]

It suffices to consider
\[
\varphi(\bm x_j, \xi)
=
\prod_{a = 1}^j f_a(x^a)\,g(\xi),
\qquad
f_a \in C_0^\infty(B_R),\quad g \in \Dob .
\]
Set
\[
\begin{aligned}
h(\eta)
= 
\mathbf 1_{\{
\eta(\partial B_R) = 0,\,
\eta(B_R) = p - 1
\}}
\int_{B_R^{j - 1}}
\prod_{a = 2}^j f_a(x^a)\,
g \left(
\eta - \sum_{a = 2}^j \delta_{x^a}
\right)
\eta^{[j - 1]}(d x^2 \cdots d x^j).
\end{aligned}
\]
Since $h$ is bounded and local, \eqref{Campbell:formula} and
\eqref{:dfn:2:2}, extended by a monotone-class argument, yield 
\[
\begin{aligned}
\int_{G_{R, p}^{[j]}}
\nabla_1 \varphi\,d \mathcal C_\mu^{[j]}
& =
\int_{G_{R, p}^{[1]}}
\nabla f_1(x^1) h(\eta)\,
\mathcal C_\mu^{[1]}(d x^1 d \eta)
\\
& =
-
\int_{G_{R, p}^{[1]}}
f_1(x^1) \mathfrak d_\mu^{[1]}(x^1, \eta) h(\eta)\,
\mathcal C_\mu^{[1]}(d x^1 d \eta)
\\
& =
-
\int_{G_{R, p}^{[j]}}
\varphi(\bm x_j, \xi)
D_1^{[j]}(\bm x_j, \xi)\,
d \mathcal C_\mu^{[j]} .
\end{aligned}
\]
The other coordinates follow by permutation invariance,
and the general $\varphi$ follows by tensor-product approximation.
\end{proof}
\begin{rem}\label{rem:global-consistency}
For $m\in\N$, the preceding sectorwise consistency extends globally
if, for every $R>0$,
\begin{equation}\label{eq:global-consistency-conditions}
\mathbb E^\mu[\xi(B_R)^{[m]}]<\infty, \qquad
\int_{B_R\times\mathfrak S}
|\mathfrak d_\mu^{[1]}(x,\xi)|
\xi(B_R)^{[m-1]}\,
\mathcal C_\mu^{[1]}(dx d\xi)<\infty.
\end{equation}
The two conditions in \eqref{eq:global-consistency-conditions} 
ensure local finiteness of $\mathcal C_\mu^{[m]}$
and local integrability of $(D_a^{[m]})_{a=1}^m$
with respect to $\mathcal C_\mu^{[m]}$, respectively.
Summing \eqref{eq:sector-log-derivative-ibp} over the
particle-number sectors then yields the $m$-logarithmic derivative
$\mathfrak d_\mu^{[m]}=(D_a^{[m]})_{a=1}^m$.

In particular, if $\mathbb E^\mu[\xi(B_R)^k]<\infty$
for every $R>0$ and $k\in\N$,
and $\mathfrak d_\mu^{[1]}\in
L_{\mathrm{loc}}^p(\mathcal C_\mu^{[1]})^d$ for some $p>1$,
then \eqref{eq:global-consistency-conditions} holds
for every $m\in\N$ by H\"older's inequality.
\end{rem}

\subsection{Proof of \tref{Gibbs:l:4}}

We recall a criterion for absolute continuity 
and specify the notion of linewise continuity used in Theorem~\ref{Gibbs:l:4}.
\begin{lem}[Lemma 3.2.10 in \cite{malliavin}] \label{Gibbs:l:M}
Let $ \theta $ be a finite Borel measure on $ \Rd  $.
Suppose that there exists a constant $ C $ such that for each $ f \in C_{0}^{\infty}(\Rd  )$
\begin{align}\notag 
\biggl|\int _{\Rd  } \frac{\partial f }{\partial x_i }(x) d \theta (x)\biggr| \leq 
C \sup_{x \in \Rd  }|f(x)| ,\quad i = 1, \ldots, d
.\end{align}
Then $ \theta $ is absolutely continuous with respect to the Lebesgue measure.
\end{lem}

Let $f \in L_{\mathrm{loc}}^1(\Rd )$ be nonnegative and satisfy $\int_{\Rd } f(\x )\,d \x > 0.$
For $\x = (x_1, \ldots, x_d) \in \Rd $ and $i = 1, \ldots, d$, write
\[
\x ^{i \diamond} = (x_j)_{j \ne i} \in \R ^{d - 1}.
\]
For Lebesgue-a.e.\ $\x ^{i \diamond} \in \R ^{d - 1}$, the section
\[
t \longmapsto
f(x_1, \ldots, x_{i - 1}, t, x_{i + 1}, \ldots, x_d)
\]
belongs to $L_{\mathrm{loc}}^1(\R )$; we denote its equivalence class by $f(\,\cdot\,; \x ^{i \diamond})$.

\begin{definition}
Let $A \subset \Rd $.
We say that $f$ is \emph{continuous on almost every line parallel to the coordinate axes in $A$} if, for each $i = 1, \ldots, d$, there exists a set $E_i \subset \R ^{d - 1}$ of full Lebesgue measure such that,
for every $\x ^{i \diamond} \in E_i$, the section $f(\,\cdot\,; \x ^{i \diamond})$ admits a representative whose restriction to
\[
\{t \in \R :
(x_1, \ldots, x_{i - 1}, t, x_{i + 1}, \ldots, x_d) \in A\}
\]
is continuous.
\end{definition}

\begin{proof}[Proof of \tref{Gibbs:l:4}]
Fix $R, m \in \mathbb N$ with $\mu(\mathfrak S_R^m) > 0$.
Applying Lemma~\ref{Gibbs:l:M} locally to $\alpha_\mu^{[1]}$ using \eqref{:dfn:2:2},
we obtain $\alpha_\mu^{[1]}\ll dx$.
Hence $\mu(\xi(\partial B_R)=0)=1$.

Let $\CRm$ be the restriction of $\Cm$ to
$B_R^m \times \{\eta\in\mathfrak S:\eta(B_R)=0\}$.
Then
\[
\CRm
=
\mathbf 1_{G_{R,m}^{[m]}}\mathcal C_\mu^{[m]}.
\]
By \eqref{Campbell:formula} and the disintegration
in Section~\ref{subsec:exterior-density},
\begin{equation}\label{:campbell_conditioning}
\CRm(d\bm x_m\,d\eta)
=
m!\,\mu(\mathfrak S_R^m)\,
\check\mu_{R,\eta}^m(d\bm x_m)\,
\mu_R^{m,c}(d\eta).
\end{equation}

For $n = 1, \ldots, m$, let $D_n^{[m]}(\x , \xi)$  be as in Lemma~\ref{Gibbs:l:15-local} with $j = p = m$.
By this lemma and \eqref{:campbell_conditioning}, 
Fubini's theorem gives, for $\muRmc$-a.e.\ $\xi$,
\begin{align}\label{eq:conditional-D-L1}
 D_{n, i}^{[m]}(\cdot, \xi)
\in
L_{\mathrm{loc}}^1
\left(
B_R^m, \cmumRxi
\right)
\end{align}
for all $n = 1, \ldots, m$ and $i = 1, \ldots, d$.
A monotone-class extension of
\eqref{eq:sector-log-derivative-ibp} in the exterior variable
and the disintegration \eqref{:campbell_conditioning}
give, for each $f\in C_0^\infty(B_R^m)$,
\begin{align}\label{Gibbs:8}
\int_{B_R^m}
\left\{
\partial_{n,i}f(\x)
+
f(\x)D_{n,i}^{[m]}(\x,\xi)
\right\}
\cmumRxi(d\x)
=0
\end{align}
for $\muRmc$-a.e.\ $\xi$.
By separability, for $\muRmc$-a.e.\ $\xi$,
\eqref{eq:conditional-D-L1} holds for all
$n=1,\ldots,m$ and $i=1,\ldots,d$,
and \eqref{Gibbs:8} holds for all such $n,i$
and every $f\in C_0^\infty(B_R^m)$.
By \eqref{Gibbs:8} and \eqref{eq:conditional-D-L1},
Lemma~\ref{Gibbs:l:M}, applied locally, yields
$\cmumRxi\ll d\x$ on $B_R^m$,
and hence $\muRmxi\ll\Po_R^m$.

Combining \eqref{Gibbs:8} and \eqref{eq:conditional-D-L1} gives,
in the sense of distributions,
\begin{align}\label{eq:density-weak-derivative}
\partial_{n,i}\mathfrak m_{R,\xi}^{[m]}
=
D_{n,i}^{[m]}\mathfrak m_{R,\xi}^{[m]}
\in L_{\mathrm{loc}}^1(B_R^m).
\end{align}
Hence $\mathfrak m_{R, \xi}^{[m]}  \in W_{\mathrm{loc}}^{1, 1}(B_R^m)$.
Consequently, $\mathfrak m_{R, \xi}^{[m]}$ admits a representative that is absolutely continuous on every compact segment of almost every line parallel to the coordinate axes in $B_R^m$; see, e.g., \cite[Theorem~4.21(i)]{EvansGariepy}. 

Averaging \eqref{eq:density-weak-derivative},
justified by \eqref{eq:sector-pushforward-1j}
and the local $L^1$-integrability of $\mathfrak d_\mu^{[1]}$,
yields $\mathfrak m_R^{[m]}
\in W_{\mathrm{loc}}^{1,1}(B_R^m)$.

Suppose that $\mathfrak d_\mu^{[1]}
\in L_{\mathrm{loc}}^p(\mathcal C_\mu^{[1]})^d$ for some $1 < p < \infty$.
By \eqref{:campbell_conditioning}
and \eqref{eq:sector-pushforward-1j},
\begin{equation}\label{eq:conditional-density-lp-bound}
\int_{\mathfrak S}\int_{B_R^m}
\sum_{i = 1}^m |D_i^{[m]}(\bm x_m, \xi)|^p
\mathfrak m_{R, \xi}^{[m]}(\bm x_m)\,d \bm x_m\,\mu_R^{m, c}(d \xi)
\le
\frac{1}{\mu(\mathfrak S_R^m)}
\int_{B_R \times \mathfrak S}
|\mathfrak d_\mu^{[1]}|^p\,d \mathcal C_\mu^{[1]}
< \infty.
\end{equation}
For $\mu_R^{m, c}$-a.e.\ $\xi$, \eqref{eq:density-weak-derivative} and the Sobolev chain rule give
\[
\left|
\nabla_i
\bigl(\mathfrak m_{R, \xi}^{[m]} + \varepsilon\bigr)^{1 / p}
\right|^p
=
\frac{
|D_i^{[m]}|^p
\bigl(\mathfrak m_{R, \xi}^{[m]}\bigr)^p
}{
p^p
\bigl(\mathfrak m_{R, \xi}^{[m]} + \varepsilon\bigr)^{p - 1}
}
\le
\frac1{p^p}
|D_i^{[m]}|^p
\mathfrak m_{R, \xi}^{[m]}.
\]
Hence, by dominated convergence,
\[
\nabla_i(\mathfrak m_{R, \xi}^{[m]} + \varepsilon)^{1 / p}
\longrightarrow
\frac1p D_i^{[m]}(\mathfrak m_{R, \xi}^{[m]})^{1 / p}
\quad\text{in }L_{\mathrm{loc}}^p(B_R^m),
\]
and therefore $(\mathfrak m_{R, \xi}^{[m]})^{1 / p}
\in W_{\mathrm{loc}}^{1, p}(B_R^m)$. 

Finally, we apply H\"older's inequality in the exterior variable
to the average of \eqref{eq:density-weak-derivative} and use
\eqref{eq:conditional-density-lp-bound} in the same regularization argument
to obtain $(\mathfrak m_R^{[m]})^{1/p}
\in W_{\mathrm{loc}}^{1,p}(B_R^m)$.
\end{proof}

\section{Closability of unlabeled forms}\label{Gibbs:s:4}

In this section, we prove Theorem~\ref{Gibbs:l:5}.

We first establish a finite-dimensional closability
criterion for densities continuous along almost every
coordinate line (Lemma~\ref{l:onedim:1}).
Applying this criterion to the conditional densities
from Theorem~\ref{Gibbs:l:4}, we prove closability
of the unlabeled forms and obtain a reversible
conservative diffusion associated with the
quasi-regular upper form.

\subsection{Finite-dimensional closability}

We prove the following variant of 
\cite[Lemma~3.2]{h.osada.1996}.
\begin{lem}\label{l:onedim:1}
Let $U \subset \Rd $ be open and let $w \in L_{\mathrm{loc}}^1(U, d \x )$ be nonnegative.

Set
\[
\begin{aligned}
\E _U^w(f, g)
& =
\int_U
\frac12 \sum_{i = 1}^d
\frac{\partial f}{\partial x_i}(\x )
\frac{\partial g}{\partial x_i}(\x )
w(\x )\,d \x , \\
\mathscr D_U^w
& =
\left\{
f \in C_b^\infty(U) \cap L^2(U, w\,d \x ) :
\E _U^w(f, f) < \infty
\right\}
.
\end{aligned}
\]
Assume that $w$ admits a representative which is continuous on almost every line parallel to the coordinate axes in $U$.
Then $(\E _U^w, \mathscr D_U^w)$ is closable on $L^2(U, w(\x ) d \x )$.
\end{lem}

\begin{proof}
\noindent\emph{One-dimensional case.} 
Let $I \subset \R $ be open and let $\lambda$ be a nonnegative continuous function on $I$.
For an open set $O \subset I$, set
\[
\E _O(u, v)
=
\frac12 \int_O u'(t) v'(t)\,d t,
\qquad
\E _O^\lambda(u, v)
=
\frac12 \int_O u'(t) v'(t) \lambda(t)\,d t.
\]
For $n \in \N $, let $
O_n
=
\left\{
t \in I :
\frac1n < \lambda(t) < n
\right\}.
$
By continuity of $\lambda$, $O_n$ is a countable disjoint union of open intervals, 
so $(\E_{O_n},\{f|_{O_n}:f\in\mathscr D_I^\lambda\})$ is closable on $L^2(O_n,dt)$.

For $f \in \mathscr D_I^\lambda$,
\[
\frac1n \E _{O_n}(f, f)
\le
\E _{O_n}^\lambda(f, f)
\le
n \E _{O_n}(f, f).
\]
Hence $(\E _{O_n}^\lambda, \mathscr D_I^\lambda)$ is closable on $L^2(I, \lambda(t)\,d t)$.
Since $\E _{O_n}^\lambda(f, f) \uparrow \E _I^\lambda(f, f)
\ (f \in \mathscr D_I^\lambda),$ \cite[Chapter~I, Proposition~3.7(ii)]{MaR} implies that $(\E _I^\lambda, \mathscr D_I^\lambda)$ is closable on $L^2(I, \lambda(t)\,d t)$.

\medskip
\noindent\emph{General case.}
For $i = 1, \ldots, d$ and $\x ^{i \diamond} \in \R ^{d - 1}$, let
\[
w_{\x ^{i \diamond}}(t) = w(t; \x ^{i \diamond}),\quad
U_{\x ^{i \diamond}} = 
\left\{ 
t \in \R :
(t; \x ^{i \diamond}) \in U
\right\},\quad
\mathscr D_{\x ^{i \diamond}} = \mathscr D_{U_{\x ^{i \diamond}}}^{w_{\x ^{i \diamond}}}.\]
Since $U$ is open, $U_{\x ^{i \diamond}}$ is open.

For almost every $\x ^{i \diamond}$, define
\[
\E _{\x ^{i \diamond}}(u, v)
=
\int_{U_{\x ^{i \diamond}}}
\frac12
\frac{d u}{d t}(t)
\frac{d v}{d t}(t)
w_{\x ^{i \diamond}}(t)\,d t.
\]
For almost every $\x ^{i \diamond}$,
$w_{\x ^{i \diamond}}$ has a continuous representative
on $U_{\x ^{i \diamond}}$.
Hence the one-dimensional result above shows that $(\E _{\x ^{i \diamond}}, \mathscr D_{\x ^{i \diamond}})$ is closable for almost every $\x ^{i \diamond}$.

For $i = 1, \ldots, d$, define
\[
\E _i(f, g)
=
\int_U
\frac12
\frac{\partial f}{\partial x_i}(\x )
\frac{\partial g}{\partial x_i}(\x )
w(\x )\,d \x .
\]
Writing $f_{\x ^{i \diamond}}(t) = f(t; \x ^{i \diamond}),$ Fubini's theorem gives
\[
\E _i(f, g)
=
\int_{\R ^{d - 1}}
\E _{\x ^{i \diamond}}
\bigl(
f_{\x ^{i \diamond}},
g_{\x ^{i \diamond}}
\bigr)
\,d \x ^{i \diamond},
\qquad 
\E _U^w(f, g)
=
\sum_{i = 1}^d \E _i(f, g).
\]
By the subsequence argument in
\cite[proof of Theorem~4]{h.osada.1996},
each $(\E_i,\mathscr D_U^w)$ is closable,
and hence so is $(\E_U^w,\mathscr D_U^w)$. 
\end{proof}

\begin{rem}
A direct application of
\cite[Chapter~V, Proposition~3.1.1]{Bouleau_Hirsch_1991}
would require measurability of the closed sectional forms.
The subsequence argument in
\cite[proof of Theorem~4]{h.osada.1996}
requires only measurability of the sectional $L^2$-norms
and energies, which follows from Fubini's theorem.
\end{rem}

\begin{rem}
If $w$ admits a distributional logarithmic derivative $\mathfrak d = (\mathfrak d_i)_{i = 1}^d$ with 
$\mathfrak d_i \in L_{\mathrm{loc}}^1(U, w(\x )\,d \x )$, 
then $\partial_i w = \mathfrak d_i w \in L_{\mathrm{loc}}^1(U)$.
Hence $w\in W_{\mathrm{loc}}^{1,1}(U)$ and Lemma~\ref{l:onedim:1} applies.
For comparison, \cite[Theorem~3.1.3]{FOT} 
assumes local $W^{1,2}$-regularity of $\sqrt w$
away from a closed Lebesgue-null set in the diagonal case.
\end{rem}

\begin{rem}\label{r:closability-comparison}
The linewise continuity assumption in Lemma~\ref{l:onedim:1}
implies the coordinatewise Hamza condition,
which, by localization of the criterion in \cite[Theorem~5.3]{AR1990jfa}, 
characterizes simultaneous closability of the coordinate-direction forms on $C_0^\infty(U)$.
Our lemma establishes closability of the full gradient form
on the larger domain $\mathscr D_U^w$.
The coordinatewise Hamza condition is sufficient but not necessary for closability of the full gradient form on $C_0^\infty(U)$;
see \cite[Theorem~3]{Pugachev2010}.
\end{rem}

\subsection{Proof of \tref{Gibbs:l:5}}

\begin{lem}[{cf.\ \cite[Lemma~2.4(3)]{h.osada.1996} and \cite[proof of Lemma~2.5]{KOT2020}}]\label{l:dense}
Assume \ref{condi:LM1}.
Then $ \Domu $ is dense in $ L^2(\CX , \mu)$. 
\end{lem}
\begin{proof}
Let $h \in C_0^\infty(\Rd )$ be nonnegative and set $F_h(\xi) = e^{-\langle h, \xi\rangle}.$
Then $F_h \in \Do \cap L^2(\CX , \mu)$, and
\[
\begin{aligned}
\Emu (F_h, F_h)
& =
\frac12 \int_{\CX }
F_h(\xi)^2\langle|\nabla h|^2, \xi\rangle\,\mu(d \xi)\\
& \le
\frac12\|\nabla h\|_\infty^2
\mathbb E^\mu[\xi(\operatorname{supp} h)]
< \infty
\end{aligned}
\]
by \ref{condi:LM1}.
Thus $F_h \in \Domu$.
Since the linear span of the $F_h$ is dense in $L^2(\CX,\mu)$, so is $\Domu$.
\end{proof}

We write $C^\infty(\overline{B_R}^{\,m})$ for the functions on $B_R^m$ that extend smoothly to an open neighborhood of $\overline{B_R}^{\,m}$.

\begin{lem}\label{Gibbs:l:7}
For $R, m \in \N $ with $\mu(\CXRm ) > 0$, let $\cmumReta $ be the conditional coordinate law introduced in Section~\ref{subsec:exterior-density}, and 
set
\[
\ERetam (f, g) = 
\int_{B_R^m} \DDm [f, g](\bm x_m)\,
\cmumReta (d \bm x_m).
\]
Suppose that, for every such $R, m$, $(\ERetam , C^\infty(\overline{B_R}^{\,m}))$ is closable on $L^2(B_R^m, \cmumReta )$ for $\mu_R^{m, c}$-a.e.\ $\eta$.
Then each of $(\Emu , \Domu )$ and $(\Emu , \Dbmu )$ is closable on $L^2(\CX , \mu)$ whenever its domain is dense.
\end{lem}

\begin{proof}
We verify the closability criterion on $\Dbmu $.
For $R \in \N $ and $\varphi, \psi \in \Dbmu $, set
\[
\ERmu (\varphi, \psi)
=
\int_{\CX } \bbDR [\varphi, \psi](\xi)\,\mu(d \xi).
\]
For fixed $R,m,\eta$, the definition of smoothness in Section~\ref{ss:local-functions}, applied on a larger ball, 
gives $\cphiRetam\in C^\infty(\overline{B_R}^{\,m})$.

Disintegration gives
\[
\ERmu (\varphi, \varphi)
=
\sum_{\substack{m \ge 1\\\mu(\CXRm ) > 0}}
\mu(\CXRm )
\int_{\CX }
\ERetam (\cphiRetam , \cphiRetam )\,
\mu_R^{m, c}(d \eta).
\]
Using this identity and the disintegration of $\|\varphi\|_{L^2(\mu)}^2$,
we obtain closability of $(\ERmu,\Dbmu)$ from that of the conditional forms
by the subsequence argument in
\cite[proof of Theorem~4, (4.3)--(4.6)]{h.osada.1996}.

Since
\[
\ERmu (\varphi, \varphi) \uparrow \Emu (\varphi, \varphi)
\qquad (R \to \infty)
\]
on the common domain $\Dbmu $, the increasing-limit argument in \cite[Lemma~2.1(1) and proof of Theorem~2]{h.osada.1996} yields the closability of $(\Emu , \Dbmu )$. 
The assertion for $(\Emu , \Domu )$ follows by restriction. 
\end{proof}

\begin{lem}\label{l:s-local:q-regular}
Assume \ref{condi:LM1}.
If $(\Emu , \Domu )$ is closable on $L^2(\CX , \mu)$, then its closure $(\Emu , \Dmu _{\mathrm{upr}})$ is a strongly local, quasi-regular Dirichlet form on $L^2(\CX , \mu)$.
\end{lem}

\begin{proof}
The closure is a quasi-regular Dirichlet form by \cite[Theorem~13.2]{osada2025}, applied with $m = 0$.
Its strong locality follows from the gradient structure of $\bbD $.
\end{proof}

\begin{proof}[Proof of \tref{Gibbs:l:5}]
Assumption~\ref{assumption:logderi} implies \ref{condi:LM1}.
By Lemma~\ref{l:dense} and $\Domu \subset \Dbmu $, both domains are dense in $L^2(\CX , \mu)$.

For every $R, m \in \N $ with $\mu(\CXRm ) > 0$,
Theorem~\ref{Gibbs:l:4} shows that $\cmumReta $
has a Lebesgue density satisfying the linewise continuity hypothesis of Lemma~\ref{l:onedim:1} 
for $\mu_R^{m, c}$-a.e.\ $\eta$.
By this lemma and restriction to $C^\infty(\overline{B_R}^{\,m})$, 
$(\ERetam , C^\infty(\overline{B_R}^{\,m}))$ is closable on $L^2(B_R^m, \cmumReta )$ for these $\eta$.
Lemma~\ref{Gibbs:l:7} therefore proves \thetag{1}.

By Lemma~\ref{l:s-local:q-regular}, the upper closure $(\Emu , \Dmu _{\mathrm{upr}})$ is a strongly local, quasi-regular Dirichlet form.
Hence there exists a $\mu$-symmetric diffusion properly associated with this form; see \cite[Theorem~1.5.2, Remark~2.4.4, and Theorem~4.3.4]{ChenFukushima}.
Since $1 \in \Domu $ and $\Emu (1, 1) = 0$, 
the associated semigroup preserves $1$, 
so the diffusion is conservative.
This proves \thetag{2}.
\end{proof}

\section{Finite-labeled diffusions and fully labeled dynamics}\label{s:pf:weak-sol}

In this section, we prove Theorem~\ref{l:weak-sol}.

Under Assumption~\ref{assumption:logderi},
we construct the finite-labeled diffusions
and derive their Fukushima decompositions
(Lemmas~\ref{l:campbell-diffusion}
and~\ref{lem:finite-tag-fukushima}).
Under Condition~\ref{cond:QR} alone,
we establish delabeling consistency for localized
semigroups and killed diffusions
(Propositions~\ref{prop:local-delabeling-form}
and~\ref{prop:local-delabeling-process}),
and extend it up to the higher-level lifetime
without non-collision
(Proposition~\ref{prop:delabeling-lifetime}).
Finally, we reduce finite-level conservativeness
to the one-tag case
(Lemma~\ref{lem:one-tag-conservativeness})
and construct a fully labeled continuous
strong Markov family under
Assumptions~\ref{assumption:logderi} and~\ref{assumption:non-explosion}
(Proposition~\ref{prop:fully-labeled-process}),
which yields the weak solutions.

\subsection{The finite-labeled forms and diffusions}\label{s:m-campbell-form}

For $m \in \mathbb N$, recall that $\mathfrak S^{[m]} = (\mathbb R^d)^m \times \mathfrak S$.
For $f,g\in C_0^\infty((\mathbb R^d)^m)\otimes\Db$, define
\begin{align}
\bbD^{[m]}[f,g](\bm x_m,\xi)
&=
\DDm[f,g](\bm x_m,\xi)
+\bbD[f(\bm x_m,\cdot),g(\bm x_m,\cdot)](\xi),
\label{eq:campbell-square-field}\\
\mathscr E^{[m]}(f,g)
&=
\int_{\mathfrak S^{[m]}}
\bbD^{[m]}[f,g]\,d\mathcal C_\mu^{[m]},
\qquad f,g\in\mathscr D_\circ^{\mu,[m]},
\label{eq:campbell-pre-domain}\\
\mathscr D_\circ^{\mu,[m]}
&=
\left\{
f\in C_0^\infty((\mathbb R^d)^m)\otimes\Do
\;\middle|\;
\int_{\mathfrak S^{[m]}}
\bigl(|f|^2+\bbD^{[m]}[f,f]\bigr)
\,d\mathcal C_\mu^{[m]}<\infty
\right\}.
\notag
\end{align}
For $m = 0$, set $\mathfrak S^{[0]} = \mathfrak S$, $\mathcal C_\mu^{[0]} = \mu,$ and $(\mathscr E^{[0]}, \mathscr D_\circ^{\mu,[0]})
= (\mathscr E^\mu, \mathscr D_\circ^\mu),$ where the right-hand side is the unlabeled symmetric form in \eqref{:ED}.

\begin{condition}{QR}\label{cond:QR}
For every $m \in \mathbb N_0$, $(\mathscr E^{[m]}, \mathscr D_\circ^{\mu,[m]})$ is closable on $L^2(\mathfrak S^{[m]}, \mathcal C_\mu^{[m]})$, and its closure $(\mathscr E^{[m]}, \mathscr D_{\mathrm{upr}}^{[m]})$ is quasi-regular.
\end{condition}

\begin{lem}\label{l:campbell-forms}
Assume \asmpref{assumption:logderi}.
Then \ref{cond:QR} holds.
\end{lem}
\begin{proof}
For $m=0$, the assertion follows from Theorem~\ref{Gibbs:l:5}.
Fix $m\ge1$.
For $R\in\N$, set
\[
\mathscr E_R^{[m]}(f,g)
=
\int_{B_R^m\times\mathfrak S}
\left\{
\DDm[f,g](\bm x_m,\xi)
+
\bbD_R[f(\bm x_m,\cdot),g(\bm x_m,\cdot)](\xi)
\right\}
\,\mathcal C_\mu^{[m]}(d\bm x_m,d\xi)
\]
for $f,g\in\mathscr D_\circ^{\mu,[m]}$.

By \eqref{Campbell:formula} and disintegration of $\mu$
on $\mathfrak S_R^p$, $p\ge m$,
$\mathscr E_R^{[m]}(f,f)$ decomposes into conditional
gradient energies on $B_R^p$,
evaluated at the coordinate representations of $f$,
with combinatorial factors $p^{[m]}$.
By Theorem~\ref{Gibbs:l:4} and Lemma~\ref{l:onedim:1},
the conditional gradient forms are closable. 
Since $\mathscr E_R^{[m]}(f,f)\uparrow\mathscr E^{[m]}(f,f)$, 
the superposition and increasing-limit arguments in the proof
of Lemma~\ref{Gibbs:l:7} therefore yield closability of
$(\mathscr E^{[m]},\mathscr D_\circ^{\mu,[m]})$. 

Finally, Assumption~\ref{assumption:logderi}
implies \ref{condi:LM1}.
Hence \cite[Theorem~13.2]{osada2025}
gives quasi-regularity of the closure.
\end{proof}

\begin{lem}[Finite-labeled diffusion]\label{l:campbell-diffusion}
Assume \ref{cond:QR}.
Then, for every $m\in\mathbb N_0$, 
$(\mathscr E^{[m]}, \mathscr D_{\mathrm{upr}}^{[m]})$ is a strongly local, quasi-regular Dirichlet form.
Consequently, there exists a $\mathcal C_\mu^{[m]}$-symmetric diffusion $\mathfrak X^{[m]}$ with lifetime $\zeta^{[m]}$, properly associated with $(\mathscr E^{[m]}, \mathscr D_{\mathrm{upr}}^{[m]})$.
\end{lem}
\begin{proof}
By \ref{cond:QR}, $(\mathscr E^{[m]}, \mathscr D_{\mathrm{upr}}^{[m]})$ is a quasi-regular Dirichlet form.
Its strong locality follows from the gradient structure of $\mathbb D^{[m]}$.
Hence the assertion follows from the general theory of quasi-regular Dirichlet forms; see \cite[Theorem~1.5.2, Remark~2.4.4, and Theorem~4.3.4]{ChenFukushima}.
\end{proof}

We next prove the lifetime identity \eqref{eq:lifetime-decomposition}. 
Recall from Section~\ref{ss:main:isde} the notation
$\mathfrak X^{[m]}$, $\zeta^{[m]}$, $P_z^{[m]}$, and $\zeta_{\mathrm{tag}}^{[m]}$.

For $m \ge 1$, write
\[
\mathfrak X_t^{[m]}
=
\bigl(\bm X_t^{[m]}, \mathfrak X_t^{[m],*}\bigr),
\qquad
\bm X_t^{[m]}
=
(X_t^{[m], 1}, \ldots, X_t^{[m], m}).
\]
We set $\mathfrak X_t^{[m]}=\Delta$ for $t\ge\zeta^{[m]}$, where $\Delta$ is the cemetery state.
All coordinates below are evaluated only before $\zeta^{[m]}$.

For $R, N \in \mathbb N$, define
\begin{equation}\label{eq:finite-tag-exit-times}
\begin{aligned}
\tau_{R, N}^{[m]}
& =
\inf\left\{
0 \le t < \zeta^{[m]} :
\mathfrak X_t^{[m],*}(B_R) > N
\right\},
\end{aligned}
\end{equation}
where $\inf \varnothing = \infty$.
Set
\begin{equation}\label{eq:finite-tag-explosion-times}
\begin{aligned}
\zeta_{\mathrm{conf}}^{[m]}
= \inf_{R \in \mathbb N}
  \lim_{N \to \infty} \tau_{R, N}^{[m]}.
\end{aligned}
\end{equation}

For $R \in \mathbb N$, choose $\chi_R \in C_0^\infty((\mathbb R^d)^m)$ with $0 \le \chi_R \le 1$, equal to one on $B_R^m$ and supported in $B_{R + 1}^m$.
Choose $\psi_R \in C_0^\infty(\mathbb R^d)$ such that
\[
0 \le \psi_R \le 1,\qquad
\psi_R = 1\text{ on }\overline B_{R + 1},\qquad
\operatorname{supp} \psi_R \subset B_{R + 2},\qquad
|\nabla \psi_R|^2 \le C_R \psi_R.
\]
For $N \in \mathbb N$, let $\theta_N \in C^\infty(\mathbb R)$ take values in $[0, 1]$, equal to one on $[0, N]$, and vanish on $[N + 1, \infty)$.
Set
\begin{equation}\label{eq:finite-tag-domain-cutoff}
v_{R, N}(\bm x_m, \xi)
=
\chi_R(\bm x_m) \theta_N(\langle\psi_R, \xi\rangle).
\end{equation}
Then \eqref{Campbell:formula} and $\langle|\nabla \psi_R|^2, \xi\rangle
\le C_R\langle\psi_R, \xi\rangle$ give
\begin{equation}\label{eq:finite-tag-cutoff-energy-bound}
\int_{\mathfrak S^{[m]}}
\left(
v_{R,N}^2+\bbD^{[m]}[v_{R,N},v_{R,N}]
\right)\,d\mathcal C_\mu^{[m]}
\le C_{R,N,m}(N+m+1)^{[m]}<\infty.
\end{equation}
Hence $v_{R,N}$ and $x_\alpha^i v_{R,N}$
belong to $\mathscr D_\circ^{\mu,[m]}$.
Moreover, $\sup_{\mathfrak S^{[m]}} \bbD^{[m]}[v_{R,N},v_{R,N}]<\infty$, and
\[
\operatorname{supp}v_{R,N}
\subset
B_{R+1}^m\times
\{\xi\in\mathfrak S:\xi(B_{R+1})\le N+1\}.
\]
For every compact $K\subset\mathfrak S^{[m]}$,
we can choose $R,N$ such that $v_{R,N}=1$
on a neighborhood of $K$.

By the global Fukushima decomposition and strong locality \cite[Theorem~5.2.2 and Lemma~5.5.1(ii)]{FOT},
  transferred by quasi-homeomorphism \cite[Theorem~1.4.3 and proof of Theorem~1.5.2]{ChenFukushima},
  the process $v_{R, N}(\mathfrak X_t^{[m]})$ is continuous on $[0, \infty)$ when $v_{R, N}$ is extended by zero at the cemetery state.
Consequently, outside a common properly exceptional set,
\[
\lim_{t \uparrow \zeta^{[m]}}
v_{R, N}(\mathfrak X_t^{[m]}) = 0
\quad\text{on }\{\zeta^{[m]} < \infty\},
\qquad R, N \in \mathbb N.
\]

Continuity before the lifetime gives
\[
\zeta^{[m]}
\le
\zeta_{\mathrm{tag}}^{[m]}
\wedge
\zeta_{\mathrm{conf}}^{[m]}.
\]
If the inequality were strict, the tagged positions and the particle numbers in every fixed ball would remain bounded on $[0, \zeta^{[m]})$.
We could then choose $R, N \in \mathbb N$ such that
\[
v_{R, N}(\mathfrak X_t^{[m]}) = 1,
\qquad 0 \le t < \zeta^{[m]},
\]
contradicting the preceding limit.
Therefore, for $\operatorname{Cap}^{[m]}$-q.e.\ $z$, 
\begin{equation}\label{eq:lifetime-decomposition}
    \zeta^{[m]}
=
\zeta_{\mathrm{tag}}^{[m]}
\wedge
\zeta_{\mathrm{conf}}^{[m]},
\qquad P_z^{[m]}\text{-a.s.}
\end{equation}

\subsection{Fukushima decomposition}
Assume Assumption~\ref{assumption:logderi}. 
Fix a Borel version of $\mathfrak d_\mu^{[1]}$. 
For $m\in\mathbb N$ and $1\le i\le m$, set
\begin{equation}\label{eq:finite-tag-drift}
b_i^{[m]}(\bm x_m, \xi)
=
\frac12 \mathfrak d_\mu^{[1]}
\left(x^i, \xi + \sum_{\substack{1 \le j \le m\\j \ne i}}
\delta_{x^j}\right).
\end{equation}

\begin{lem}[Coordinate Fukushima decomposition]
\label{lem:finite-tag-fukushima}
Assume \asmpref{assumption:logderi}.
For each $m \in \mathbb N$, there exists a properly exceptional set $N_m \subset \mathfrak S^{[m]}$ such that, for every $z \notin N_m$, the following hold $P_z^{[m]}$-a.s., simultaneously for $1 \le i, j \le m$, $1 \le \alpha, \beta \le d$, and all $t \in [0, \zeta^{[m]})$:
\begin{equation}\label{eq:finite-tag-drift-integrability}
\int_0^t
\bigl|b_i^{[m]}(\mathfrak X_s^{[m]})\bigr|\,d s < \infty.
\end{equation}
\begin{equation}\label{eq:finite-tag-fukushima}
X_t^{[m], i} - X_0^{[m], i}
=
M_t^{[m], i}
+ \int_0^t b_i^{[m]}(\mathfrak X_s^{[m]})\,d s.
\end{equation}
\begin{equation}\label{eq:finite-tag-martingale-brackets}
\left\langle
M^{[m], i, \alpha}, M^{[m], j, \beta}
\right\rangle_t
=
\delta_{i j} \delta_{\alpha \beta} t.
\end{equation}
Here $M^{[m], i}$ is a continuous local martingale starting at zero with respect to the usual natural filtration of $\mathfrak X^{[m]}$, up to $\zeta^{[m]}$. 
\end{lem}

\begin{proof}
\noindent\emph{Local Fukushima decomposition.}
Fix $m\in\N$, $1\le i\le m$, and $1\le\alpha\le d$.
Write $u_{i,\alpha}(\bm x_m,\xi)=x_\alpha^i$
and choose a compact $\mathscr E^{[m]}$-nest $(K_n)$.
For each $n$, 
choose $R_n\in\N$ such that
$\bm x_m\in B_{R_n}^m$ for all $(\bm x_m,\xi)\in K_n$, 
and then choose $N_n\in\N$ such that
\[
N_n>
2+\sup_{(\bm x_m,\xi)\in K_n}
\langle\psi_{R_n},\xi\rangle.
\]
By \eqref{eq:finite-tag-domain-cutoff} and
\eqref{eq:finite-tag-cutoff-energy-bound},
$u_n:=u_{i,\alpha}v_{R_n,N_n}\in\mathscr D_\circ^{\mu,[m]}$  and $u_n=u_{i,\alpha}$ on a neighborhood of $K_n$.

Using $(u_n)$, we apply the local Fukushima decomposition
\cite[Theorem~5.5.1]{FOT} to $u_{i,\alpha}$
via the quasi-homeomorphism
\cite[Theorem~1.4.3]{ChenFukushima} and obtain 
\begin{equation}\label{eq:finite-tag-local-fukushima}
X_t^{[m], i, \alpha} - X_0^{[m], i, \alpha}
=
M_t^{[m], i, \alpha} + N_t^{[m], i, \alpha},
\qquad t < \zeta^{[m]}.
\end{equation}
\medskip
\noindent\emph{Drift integrability.}
For $R > 0$, set $I_R = \int_{B_R \times \mathfrak S} |\mathfrak d_\mu^{[1]}|\,d \mathcal C_\mu^{[1]} < \infty.$
For $R > 0$ such that $\alpha_\mu^{[1]}(\partial B_R) = 0$ and $N \in \mathbb N$, set
\[
D_{R, N}^{[m]}
=
\left\{
(\bm x_m, \xi) \in \mathfrak S^{[m]} :
\bm x_m \in B_R^m,\ \xi(B_R) \le N
\right\}.
\]
Then \eqref{Campbell:formula} gives
\begin{equation}\label{eq:localized-drift-measure-bound}
\int_{D_{R, N}^{[m]}}|b_i^{[m]}|\,d \mathcal C_\mu^{[m]}
\le \frac{I_R}{2} (N + m - 1)^{[m - 1]} < \infty.
\end{equation}
Indeed, after fixing the $i$th tag, at most $N+m-1$ particles remain in $B_R$ from which to choose the other $m-1$ ordered tags.
Every compact subset of $\mathfrak S^{[m]}$ is contained in some $D_{R, N}^{[m]}$.
Thus $\nu_i^{[m]}:=|b_i^{[m]}|\mathcal C_\mu^{[m]}$ is finite on a compact $\mathscr E^{[m]}$-nest.
Since $\nu_i^{[m]}\ll\mathcal C_\mu^{[m]}$, it charges no exceptional set.
Hence $\nu_i^{[m]}$ is smooth.

Let $A$ be the PCAF with Revuz measure $\nu_i^{[m]}$.
For $k\in\mathbb N$, set
$h_k=(|b_i^{[m]}|\wedge k)/|b_i^{[m]}|$ with $h_k=0$ on $\{b_i^{[m]}=0\}$.
By the Revuz correspondence and its uniqueness,
\[
\int_0^t h_k(\mathfrak X_s^{[m]})\,d A_s
=
\int_0^t (|b_i^{[m]}| \wedge k)(\mathfrak X_s^{[m]})\,d s,
\qquad t < \zeta^{[m]},
\]
for quasi-every starting point; see \cite[Theorems~5.1.3--5.1.4]{FOT}.
The PCAF $\int_0^\cdot \mathbf1_{\{{b_i^{[m]}} = 0\}} (\mathfrak X_s^{[m]})\,d A_s$ has zero Revuz measure and hence vanishes.
By monotone convergence, for quasi-every $z$,
\begin{equation}\label{eq:finite-tag-revuz-time-integral}
A_t = \int_0^t |b_i^{[m]}(\mathfrak X_s^{[m]})|\,ds < \infty,
\qquad \text{for all }0\le t<\zeta^{[m]},
\quad P_z^{[m]}\text{-a.s.}
\end{equation} 

\medskip
\noindent\emph{Sectorwise integration by parts.}
Let $w\in\mathscr D_\circ^{\mu,[m]}$ be bounded with
$\operatorname{supp}w\subset D_{R,N}^{[m]}$. 
Since $D_{R,N}^{[m]}\subset \bigsqcup_{p=m}^{m+N}G_{R,p}^{[m]}$ 
$\mathcal C_\mu^{[m]}$-a.e.,
summing Lemma~\ref{Gibbs:l:15-local}
over these sectors gives 
\begin{equation}\label{eq:coordinate-integration-by-parts}
\int_{\mathfrak S^{[m]}}
\bbD^{[m]}[u_{i,\alpha},w]\,
d\mathcal C_\mu^{[m]}
=
\frac12\int_{\mathfrak S^{[m]}}
\partial_{i,\alpha}w\,
d\mathcal C_\mu^{[m]}
=
-\int_{\mathfrak S^{[m]}}
b_{i,\alpha}^{[m]}w\,
d\mathcal C_\mu^{[m]}.
\end{equation}

\medskip
\noindent\emph{Identification of the zero-energy part.}
Set
\[
\nu=-b_{i,\alpha}^{[m]}\mathcal C_\mu^{[m]}.
\]
Since $|\nu|\le\nu_i^{[m]}$, $\nu$ is a signed smooth measure.
Refine $(K_n)$, if necessary, by passing to a common generalized compact subnest associated with $|\nu|$ and the chosen quasi-homeomorphism, retaining the notation $(K_n)$.

Choose $\chi_n\in C_0^\infty(B_{R_n}^m)$ with $0\le\chi_n\le1$ such that $\chi_n(\bm x_m)=1$ for all $(\bm x_m,\xi)$ in a neighborhood of $K_n$, 
and set
\[
v_n(\bm x_m,\xi)
=
\chi_n(\bm x_m)
\theta_{N_n-2}(\langle\psi_{R_n},\xi\rangle).
\]
The argument for \eqref{eq:finite-tag-cutoff-energy-bound} also gives $v_n\in\mathscr D_\circ^{\mu,[m]}$.
By construction, $v_n=1$ on a neighborhood of $K_n$.
Moreover,
\[
\operatorname{supp}v_n
\subset D_{R_n,N_n-1}^{[m]},
\qquad
\sup_{\mathfrak S^{[m]}}
\bbD^{[m]}[v_n,v_n]<\infty.
\]
By \eqref{eq:finite-tag-domain-cutoff}, $v_{R_n,N_n}=1$ on a neighborhood of $\operatorname{supp}v_n$.
Hence $u_n=u_{i,\alpha}$ there.
Thus \eqref{eq:localized-drift-measure-bound} gives
$|\nu|(\operatorname{supp}v_n)<\infty$.

Let $w\in\mathscr D_{\mathrm{upr}}^{[m]}\cap L^\infty$
satisfy $\widetilde w=0$ q.e.\ on $K_n^c$.
To extend \eqref{eq:coordinate-integration-by-parts} to $w$,
we construct $(w_r)\subset\mathscr D_\circ^{\mu,[m]}$ such that
\[
\sup_r\|w_r\|_\infty<\infty,\qquad
w_r\to w\quad\text{in }\mathscr E_1^{[m]},
\qquad
\widetilde w_r\to\widetilde w\quad\text{q.e.},
\qquad
\operatorname{supp}w_r\subset\operatorname{supp}v_n.
\]

Indeed, choose $F_r\in\mathscr D_\circ^{\mu,[m]}$
such that $F_r\to w$ in $\mathscr E_1^{[m]}$.
For each $r$, choose $S_r\in\mathbb N$ such that
$F_r$ is supported in $B_{S_r}^m$ in the tagged variables
and depends on $\xi$ only through $\xi|_{B_{S_r}}$.
We use a particle-number cutoff (cf.\ \cite[Lemma~2.5]{h.osada.1996}).
Let $\vartheta\in C^\infty(\mathbb R)$ take values in $[0,1]$,
equal to one on $(-\infty,1]$ and zero on $[2,\infty)$, and set
\[
\rho_{r,L}(\xi)
=
\vartheta\left(\frac{\langle\psi_{S_r},\xi\rangle}{L}\right).
\]
Since $\rho_{r,L}\ne0$ implies $\xi(B_{S_r+1})<2L$,
locality and smoothness of $F_r$ imply that
$F_r\rho_{r,L}$ is bounded.
Moreover,
\[
\sup_{\mathfrak S^{[m]}}
\bbD^{[m]}[\rho_{r,L},\rho_{r,L}]
\le \frac{C_{S_r}}{L}.
\]
The product rule and dominated convergence give
$F_r\rho_{r,L}\in\mathscr D_\circ^{\mu,[m]}$
and $F_r\rho_{r,L}\to F_r$ in $\mathscr E_1^{[m]}$
as $L\to\infty$.
Choosing $L_r$ sufficiently large for each $r$, we obtain bounded
$G_r:=F_r\rho_{r,L_r}\in\mathscr D_\circ^{\mu,[m]}$
such that $G_r\to w$ in $\mathscr E_1^{[m]}$.

Choose $T\in C_c^\infty(\mathbb R)$ such that
$T(t)=t$ for $|t|\le\|w\|_\infty$.
Choose polynomials $p_r$ with $p_r(0)=0$
approximating $T$ in $C^1$ on an interval containing
$0$ and the range of $G_r$,
so that $p_r(G_r)\to w$ in $\mathscr E_1^{[m]}$
and $\sup_r\|p_r(G_r)\|_\infty<\infty$.

Set $w_r=v_np_r(G_r)\in\mathscr D_\circ^{\mu,[m]}$.
Since $v_n\widetilde w=\widetilde w$ q.e.,
the product rule and the bounded square field of $v_n$
give $w_r\to w$ in $\mathscr E_1^{[m]}$.
The uniform bound and support condition are immediate,
and $\widetilde w_r\to\widetilde w$ q.e.\
along a subsequence.

Since $u_n=u_{i,\alpha}$ on a neighborhood of $\operatorname{supp}w_r$,
locality and \eqref{eq:coordinate-integration-by-parts} give
\[
\mathscr E^{[m]}(u_n,w_r)
=
\int\bbD^{[m]}[u_{i,\alpha},w_r]\,
d\mathcal C_\mu^{[m]}
=
\int w_r\,d\nu.
\]
Energy convergence on the left and dominated convergence
with respect to $|\nu|$ on $\operatorname{supp}v_n$
on the right give
\begin{equation}\label{eq:finite-tag-zero-energy-pairing}
\mathscr E^{[m]}(u_n,w)
=
\int_{K_n}\widetilde w\,d\nu.
\end{equation}

Set $\nu_n=\mathbf1_{K_n}\nu$, a finite signed smooth measure,
and $\sigma_n=\inf\{t\ge0:\mathfrak X_t^{[m]}\notin K_n\}$.
By \cite[Lemma~5.4.4]{FOT} applied to
\eqref{eq:finite-tag-zero-energy-pairing} via the quasi-homeomorphism
\cite[Theorem~1.4.3 and proof of Theorem~1.5.2]{ChenFukushima},
the zero-energy CAF $N^{[u_n]}$ of $u_n$ agrees on $[0,\sigma_n)$
with the CAF having signed Revuz measure $-\nu_n$.
Thus \eqref{eq:finite-tag-revuz-time-integral} gives
\begin{equation}\label{eq:finite-tag-local-drift}
N_t^{[u_n]}
=
\int_0^t
b_{i,\alpha}^{[m]}(\mathfrak X_s^{[m]})\,ds,
\qquad t<\sigma_n.
\end{equation}

By locality of the Fukushima decomposition,
\eqref{eq:finite-tag-local-drift} holds with $N^{[m],i,\alpha}$ in place of $N^{[u_n]}$.
Since $\sigma_n\uparrow\zeta^{[m]}$ almost surely for quasi-every starting point by \cite[Lemma~5.1.6]{FOT}, 
\eqref{eq:finite-tag-local-fukushima} yields \eqref{eq:finite-tag-fukushima}.

\medskip
\noindent\emph{Martingale brackets.}
Fix also $1\le j\le m$ and $1\le\beta\le d$. 
By \eqref{eq:campbell-square-field},
$2\bbD^{[m]}[u_{i,\alpha},u_{j,\beta}] =\delta_{ij}\delta_{\alpha\beta}$.
Applying \cite[Theorem~5.2.3]{FOT}
to $u_{i,\alpha}v_{R_n,N_n}$ and
$u_{j,\beta}v_{R_n,N_n}$,
and using polarization, locality, and the Revuz correspondence, 
we obtain
\[
\left\langle
M^{[m],i,\alpha},M^{[m],j,\beta}
\right\rangle_t
=
\delta_{ij}\delta_{\alpha\beta}t,
\qquad t<\sigma_n.
\]
Letting $n\to\infty$ yields
\eqref{eq:finite-tag-martingale-brackets}. 
All exceptional sets above may be included in a single properly exceptional set $N_m$.
\end{proof}

\subsection{Local delabeling consistency}
Throughout this subsection, we assume \ref{cond:QR}.
We first establish an intertwining identity for the semigroups of the part forms on bounded particle-number sectors.

Fix $R>0$ and integers $0\le k<\ell\le m<n$, and write $\mathfrak u=\mathfrak u^{[k,\ell]}$ as in \eqref{eq:delabeling-0m}.
For $j\in\{k,\ell\}$, set
\[
G^{[j]}
=G_{R,m,n}^{[j]}
=\bigsqcup_{p=m}^{n}G_{R,p}^{[j]},
\]
where $G_{R,p}^{[j]}$ is defined in \eqref{eq:particle-number-sector}.
These sets are open, and $\mathfrak u(G^{[\ell]})=G^{[k]}$.

For $j\in\{k,\ell\}$, let
$(\mathscr E_G^{[j]},\mathscr D_{\mathrm{upr},G}^{[j]})$
be the part form of
$(\mathscr E^{[j]},\mathscr D_{\mathrm{upr}}^{[j]})$
on $G^{[j]}$.
Identifying functions with their zero extensions,
its domain is
\[
\mathscr D_{\mathrm{upr},G}^{[j]}
=
\left\{
f\in\mathscr D_{\mathrm{upr}}^{[j]}:
\widetilde f=0
\text{ q.e. on }(G^{[j]})^c
\right\}.
\]
Set
\[
\mathscr D_{\circ,G}^{\mu,[j]}
=
\mathscr D_\circ^{\mu,[j]}
\cap\mathscr D_{\mathrm{upr},G}^{[j]}.
\]
The part forms are quasi-regular by \cite[Theorem~3.3.8(ii)]{ChenFukushima}.
We next verify the core property.

For $0 < \delta < R / 4$, put
\[
A_\delta = \{x \in \Rd :\ ||x| - R| < \delta\}.
\]
Choose $a_\delta, b_\delta, c_\delta \in C_0^\infty(\Rd )$ taking values in $[0, 1]$ such that
\[
\begin{gathered}
a_\delta = 1\text{ on }\overline A_\delta,\qquad
\operatorname{supp} a_\delta \subset A_{2 \delta},\qquad
|\nabla a_\delta|^2 \le C_\delta a_\delta,\\
b_\delta = 1\text{ on }B_{R - \delta},\qquad
\operatorname{supp} b_\delta \subset B_{R + \delta},\\
c_\delta = 1\text{ on }B_{R - 3 \delta},\qquad
\operatorname{supp} c_\delta \subset B_{R - 2 \delta}.
\end{gathered}
\]
Let $\theta \in C^\infty(\mathbb R)$ take values in $[0, 1]$, equal to one near zero, and vanish on $[1 / 2, \infty)$.
Choose $\rho_j \in C_0^\infty(\mathbb R)$ taking values in $[0, 1]$, equal to one near $\{m - j, \ldots, n - j\}$ and zero near all other nonnegative integers.
Set
\begin{equation}\label{eq:sector-cutoff}
\chi_\delta^{[j]}(\bm x_j, \xi)
=
\prod_{a = 1}^j c_\delta(x^a)\,
\rho_j(\langle b_\delta, \xi\rangle)
\theta(\langle a_\delta, \xi\rangle).
\end{equation}

Whenever $\theta(\langle a_\delta,\xi\rangle)\ne0$, 
$\xi(\overline A_\delta)=0$ and
$\langle b_\delta,\xi\rangle=\xi(B_R)$. 
Thus $\chi_\delta^{[j]}$ vanishes outside $G^{[j]}$.
Moreover, its square field is bounded, 
since $\nabla b_\delta$ vanishes outside $\overline A_\delta$
and $|\nabla a_\delta|^2\le C_\delta a_\delta$.
Since $\mathcal C_\mu^{[j]}(G^{[j]})\le n^{[j]}$, 
we have $\chi_\delta^{[j]}\in\mathscr D_{\circ,G}^{\mu,[j]}$.
The product rule gives
\[
\|\chi_\delta^{[j]} v\|_{\mathscr E_1^{[j]}}
\le C_{\delta, j}\|v\|_{\mathscr E_1^{[j]}},
\qquad v \in \mathscr D_{\mathrm{upr}}^{[j]}.
\]
Multiplication by $\chi_\delta^{[j]}$ also preserves
$\mathscr D_\circ^{\mu,[j]}$.

For every compact $K\subset G^{[j]}$,
$\chi_\delta^{[j]}=1$ near $K$ for all sufficiently small $\delta$.
Let $(K_a)$ be a compact nest for the part form.
For $f\in\mathscr D_{\mathrm{upr},G}^{[j]}$ vanishing q.e.\ outside $K_a$, 
choose $\delta$ such that $\chi_\delta^{[j]}=1$ near $K_a$, 
and take $f_r\in\mathscr D_\circ^{\mu,[j]}$ converging to $f$ in $\mathscr E_1^{[j]}$.
Then $\chi_\delta^{[j]}f=f$ q.e., and
the multiplier estimate gives 
$\chi_\delta^{[j]}f_r\to f$ in $\mathscr E_1^{[j]}$, 
with $\chi_\delta^{[j]}f_r\in \mathscr D_{\circ,G}^{\mu,[j]}$.

Since such $f$ form a dense subspace by the nest
property, the linear span of $\chi_\delta^{[j]}g$,
with $\delta$ varying and
$g\in\mathscr D_\circ^{\mu,[j]}$,
is dense in the part domain. In particular,
\begin{equation}\label{eq:density:part}
\overline{\mathscr D_{\circ,G}^{\mu,[j]}}^{\,\mathscr E_1^{[j]}}
=
\mathscr D_{\mathrm{upr},G}^{[j]}.
\end{equation}
By path continuity, the relatively clopen sectors $G_{R,p}^{[j]}$ are invariant for the part diffusion,
so the part form decomposes as their direct sum.
Let $T_{t,G}^{[j]}$ denote the semigroup
of the part form, extended by zero outside $G^{[j]}$.

\begin{prop}\label{prop:local-delabeling-form}
Assume \ref{cond:QR}.
For $F \in L^2(\mathcal C_\mu^{[k]})$, set $U F = \mathbf1_{G^{[\ell]}}(F \circ \mathfrak u)$.
Then
\begin{equation}\label{eq:local-semigroup-intertwining}
T_{t, G}^{[\ell]} U F
=
U T_{t, G}^{[k]} F,
\qquad t \ge 0,
\end{equation}
as an identity in $L^2(\mathcal C_\mu^{[\ell]})$.
\end{prop}

\begin{proof}
We derive \eqref{eq:local-mixed-form-identity} first for
coordinate-gradient integrals, establish the domain inclusions
to justify it for the closed forms, and then pass to resolvents.

\noindent\emph{Finite-sector symmetrization.}
Set $w(\bm x_k, \eta) = \eta(B_R)^{[\ell - k]}.$
On $G_{R,p}^{[k]}$, we have $w=(p-k)^{[\ell-k]}$.
Then \eqref{Campbell:formula} gives
\begin{equation}\label{eq:local-campbell-pushforward}
\mathfrak u_*
\bigl(\mathbf1_{G^{[\ell]}} \mathcal C_\mu^{[\ell]}\bigr)
=
w \mathbf1_{G^{[k]}} \mathcal C_\mu^{[k]}.
\end{equation}
Hence $U : L^2(G^{[k]}, w \mathcal C_\mu^{[k]})
\to
L^2(G^{[\ell]}, \mathcal C_\mu^{[\ell]})$ 
is an isometry.
Its adjoint $A$ satisfies $A U = I$ and is given by
\begin{equation}\label{eq:local-fiber-average}
A h(\bm x_k, \eta)
=
\frac1{w(\bm x_k, \eta)}
\int_{B_R^{\ell - k}}
h \left(
\bm x_k, \bm y_{\ell - k},
\eta - \sum_{i = 1}^{\ell - k} \delta_{y^i}
\right)
\eta^{[\ell - k]}(d \bm y_{\ell - k}).
\end{equation}

Set
\[
\mathscr E_{G, w}^{[k]}(f, g)
=
\sum_{p = m}^n
(p - k)^{[\ell - k]}
\mathscr E_{G_{R, p}^{[k]}}^{[k]}(f, g)
\]
on $L^2(G^{[k]}, w \mathcal C_\mu^{[k]})$.
Since $w$ is constant on each sector and $1\le w\le(n-k)^{[\ell-k]}$,
the weighted and unweighted part-form norms are equivalent. 
Hence its domain is $\mathscr D_{\mathrm{upr},G}^{[k]}$.

Fix $F$ and $h$ in the linear spans of $\{\chi_\delta^{[k]} f : f \in \mathscr D_\circ^{\mu,[k]}\}$ and $\{\chi_\delta^{[\ell]} g : g \in \mathscr D_\circ^{\mu,[\ell]}\}$, respectively.
On each sector $G_{R,p}^{[k]}$, \eqref{eq:local-fiber-average} averages over ordered choices of $\ell-k$ particle occurrences,
keeping the first $k$ tagged coordinates fixed;
cf.\ \cite[(3.6)--(3.9)]{osada2010non-explosion}.
The factorial measure $\eta^{[\ell-k]}$ counts occurrences with multiplicity, so the calculation also applies to multiple points.

Applying the same symmetrization to the coordinate gradient integrals yields
\begin{align}
\mathscr E^{[\ell]}(UF,h)
&=\mathscr E_{G,w}^{[k]}(F,Ah),
\label{eq:local-mixed-form-identity}\\
\mathscr E^{[\ell]}(UF,UF)
&=\mathscr E_{G,w}^{[k]}(F,F),\qquad
\mathscr E_{G,w}^{[k]}(Ah,Ah)
\le\mathscr E^{[\ell]}(h,h).\notag
\end{align}
The last inequality follows from Jensen's inequality.
Together with the $L^2$-isometry of $U$ and the contractivity of $A$, 
these estimates give 
\begin{equation}\label{eq:local-form-norm-estimates}
\begin{aligned}
\mathscr E_1^{[\ell]}(U F, U F)
= \mathscr E_{G, w, 1}^{[k]}(F, F)
,\qquad 
\mathscr E_{G, w, 1}^{[k]}(A h, A h)
\le \mathscr E_1^{[\ell]}(h, h)
.
\end{aligned}
\end{equation}

\medskip
\noindent\emph{Domain membership and extension.}
Let $H = U F$ at level $j = \ell$, or $H = A h$ at level $j = k$.
The cutoffs from \eqref{eq:sector-cutoff} in $F$ and $h$ ensure that
the zero extension of $H$ is jointly smooth, local in the configuration variable,
and compactly supported in the tagged variables inside $B_R^j$.
For $A h$, a particle in a sufficiently small $A_\delta$
makes each summand vanish, 
whether it is labeled or retained in the configuration.
We now approximate $H$ in $L^2$ and coordinate-gradient energy by finite tensor sums in $\mathscr D_{\circ,G}^{\mu,[j]}$.

Choose $L$ such that the tagged-coordinate support of $H$ lies in $B_L^j$ and $H$ depends on $\xi$ only through $\xi|_{B_L}$. 
Take $\psi \in C_0^\infty(\Rd )$ and $\vartheta \in C^\infty(\mathbb R)$ with $0 \le \psi, \vartheta \le 1$ such that
\[
\begin{gathered}
\psi = 1\text{ on }B_L,\qquad
|\nabla \psi|^2 \le C \psi,\\
\vartheta = 1\text{ on }[0, 1],\qquad
\vartheta = 0\text{ on }[2, \infty).
\end{gathered}
\]
Set
\[
\vartheta_M(\xi)
=
\vartheta(\langle\psi, \xi\rangle / M),
\qquad
H_M = \vartheta_M H.
\]
Since $\bbD[\vartheta_M,\vartheta_M]\le C/M$,
the product rule, \eqref{eq:local-form-norm-estimates},
and dominated convergence give
\[
\int_{\mathfrak S^{[j]}}
\left(
|H_M - H|^2 +
\bbD ^{[j]}[H_M - H, H_M - H]
\right)\,d \mathcal C_\mu^{[j]}
\xrightarrow[M \to \infty]{} 0.
\]

For fixed $M$ and $j \ge 1$, we first mollify $H_M$ in the tagged variables.
Let $\rho_\varepsilon$ be a standard mollifier on $(\Rd )^j$ and set
\[
H_{M, \varepsilon}(\bm x_j, \xi)
=
\int_{(\Rd )^j}
\rho_\varepsilon(\bm x_j - \bm y_j)
H_M(\bm y_j, \xi)\,d \bm y_j .
\]
On $\{\vartheta_M\ne0\}$, we have $\xi(B_L)\le2M$.
By locality and joint smoothness of $H$, 
mollification of $H$ in the tagged variables converges to $H$ uniformly, 
together with the first tagged and configuration derivatives, 
on
\begin{equation}\label{eq:local-approximation-compacts}
\overline{B_L}^{\,j}\times\overline{B_L}^{\,r},
\qquad r=0,\ldots,\lfloor2M\rfloor.
\end{equation}
Moreover,
\begin{equation}\label{eq:local-campbell-mass-bound}
\mathcal C_\mu^{[j]}
\left(
B_L^j\times\{\xi:\xi(B_L)\le2M\}
\right)
\le(2M+j)^{[j]}.
\end{equation}
The product rule, $\bbD[\vartheta_M,\vartheta_M]\le C/M$,
and \eqref{eq:local-campbell-mass-bound} give 
\[
\int_{\mathfrak S^{[j]}}
\left(
|H_{M, \varepsilon} - H_M|^2
+
\bbD ^{[j]}
[H_{M, \varepsilon} - H_M, H_{M, \varepsilon} - H_M]
\right)
\,d \mathcal C_\mu^{[j]}
\xrightarrow[\varepsilon \downarrow 0]{} 0.
\]

Next fix a sufficiently small $\varepsilon>0$.
Approximate the convolution integral by finite sums:
there exist $c_{s,a}\in C_0^\infty(B_R^j)$
and $\bm z_{s,a}\in(\Rd)^j$ such that
\begin{equation}\label{eq:local-riemann-sum}
H_{M,\varepsilon,s}(\bm x_j,\xi)
=
\vartheta_M(\xi)
\sum_{a=1}^{n_s}
c_{s,a}(\bm x_j)H(\bm z_{s,a},\xi).
\end{equation}
The $C^1$ Riemann-sum approximation on
\eqref{eq:local-approximation-compacts},
the product rule, \eqref{eq:local-campbell-mass-bound},
and $\bbD[\vartheta_M,\vartheta_M]\le C/M$
give
\begin{equation}\label{eq:local-tensor-convergence}
\int_{\mathfrak S^{[j]}}
\left(
|H_{M,\varepsilon,s}-H_{M,\varepsilon}|^2
+
\bbD^{[j]}
[H_{M,\varepsilon,s}-H_{M,\varepsilon},
 H_{M,\varepsilon,s}-H_{M,\varepsilon}]
\right)
\,d\mathcal C_\mu^{[j]}
\xrightarrow[s\to\infty]{}0.
\end{equation}
The particle-number and boundary cutoffs used to construct $H$, 
together with $\operatorname{supp}c_{s,a}\subset B_R^j$,
imply $H_{M,\varepsilon,s}=0$ on $(G^{[j]})^c$.
The preceding $L^2$ and energy bounds then give
$H_{M,\varepsilon,s}\in\mathscr D_{\circ,G}^{\mu,[j]}$.

For $j=0$, $H$ is local and smooth, and
\eqref{eq:local-form-norm-estimates} gives
$H\in\mathscr D_{\circ,G}^{\mu,[0]}$. 
For $j\ge1$, letting $s\to\infty$, $\varepsilon\downarrow0$,
and $M\to\infty$ in this order and using closedness,
we obtain, in either case,
\[
UF\in\mathscr D_{\mathrm{upr},G}^{[\ell]},
\qquad
Ah\in\mathscr D_{\mathrm{upr},G}^{[k]},
\]
with their closed-form energies given by the corresponding coordinate-gradient integrals.

By the density of the linear spans of $\chi_\delta^{[j]}g$
established before \eqref{eq:density:part}, 
\eqref{eq:local-form-norm-estimates},
closedness, and $AU=I$, we obtain
\[
U\mathscr D_{\mathrm{upr},G}^{[k]}
\subset\mathscr D_{\mathrm{upr},G}^{[\ell]},
\qquad
A\mathscr D_{\mathrm{upr},G}^{[\ell]}
=\mathscr D_{\mathrm{upr},G}^{[k]}.
\]
The identity \eqref{eq:local-mixed-form-identity}
extends to these domains by continuity.

\medskip
\noindent\emph{Resolvent intertwining.}
For $\alpha > 0$, let $R_{\alpha, G}^{[j]}$ and $R_{\alpha, G, w}^{[k]}$ denote the resolvents of the unweighted and weighted part forms, respectively.
For $f\in L^2(G^{[k]},w\mathcal C_\mu^{[k]})$, put $g=R_{\alpha,G,w}^{[k]}f$.
Then, for every $h \in \mathscr D_{\mathrm{upr}, G}^{[\ell]}$,
\[
\begin{aligned}
\mathscr E_\alpha^{[\ell]}(U g, h)
& =
\mathscr E_{G, w, \alpha}^{[k]}(g, A h)\\
& =
\langle f, A h\rangle_{L^2(w \mathcal C_\mu^{[k]})}\\
& =
\langle U f, h\rangle_{L^2(\mathcal C_\mu^{[\ell]})}.
\end{aligned}
\]
Hence
\[
R_{\alpha, G}^{[\ell]} U
=
U R_{\alpha, G, w}^{[k]}.
\]

Since $w=(p-k)^{[\ell-k]}$ on $G_{R,p}^{[k]}$
and the part form decomposes over these sectors,
the weighted and unweighted resolvents agree:
\[
R_{\alpha,G,w}^{[k]}=R_{\alpha,G}^{[k]}.
\]
By uniqueness of Laplace transforms and strong continuity,
\eqref{eq:local-semigroup-intertwining} holds for every
$F\in L^2(\mathcal C_\mu^{[k]})$, since both sides depend
only on $F|_{G^{[k]}}$. 
\end{proof}

Recall the capacities $\operatorname{Cap}^{[m]}$, $m \in \mathbb N_0$, from Section~\ref{ss:main:isde}.
We next establish capacity transfer under delabeling, used below to control exceptional sets in the path-law and fully labeled constructions.

\begin{lem}[Capacity transfer]\label{lem:capacity-transfer}
Assume \ref{cond:QR}.
Let $m \in \mathbb N$.
\begin{enumerate}
\item
  For every Borel set $A \subset \mathfrak S$,
\[
\operatorname{Cap}^{[0]}(A) = 0
\quad\Longrightarrow\quad
\operatorname{Cap}^{[m]}
\bigl((\mathfrak u^{[0, m]})^{-1}(A)\bigr) = 0.
\]

\item
  For every Borel set $B \subset \mathfrak S^{[m]}$,
\[
\operatorname{Cap}^{[m]}(B) = 0
\quad\Longrightarrow\quad
\operatorname{Cap}^{[0]}
\bigl(\mathfrak u^{[0, m]}(B)\bigr) = 0.
\]
\end{enumerate}
\end{lem}
\begin{proof}
For (1), cf.\ \cite[Lemma~4.1]{osada2010non-explosion}
and \cite[Lemma~9.1]{osada2025}.

Fix $R\in\mathbb Q_+$ and $p\ge m$.
Write $G_j=G_{R,p}^{[j]}$ for $j=0,m$,
and set $q=p^{[m]}$ and
$u=\mathfrak u^{[0,m]}|_{G_m}$. 
We use $U$ and $A$ restricted to these sectors, where $w = q$.
Let $\operatorname{Cap}_{G_j}^{[j]}$ denote the $1$-capacity of the unweighted part form on $G_j$, $j=0,m$.

The map $u : G_m \to G_0$ is continuous and open.
Indeed, after separating the exterior configuration, it is the quotient map
\[
B_R^p / \mathfrak S_{p - m}
\longrightarrow B_R^p / \mathfrak S_p,
\]
where $\mathfrak S_p$ is the symmetric group acting by permutations
of the $p$ coordinates, and $\mathfrak S_{p-m}$ is its subgroup
fixing the first $m$ coordinates.

For a Borel set $D \subset G_m$, let $n_D = q A \mathbf1_D$, evaluated by the factorial integral in \eqref{eq:local-fiber-average}.
Then $n_D$ takes values in $\{0,\ldots,q\}$ and $u(D)=\{n_D>0\} \subset G_0$.
Consequently, $\mathbf1_{u(D)}(\eta)\le n_D(\eta)$, which gives
\[
\mu(u(D))
\le \int_{G_0}n_D\,d\mu
=\mathcal C_\mu^{[m]}(D).
\]

Let $O \subset G_0$ be open and let $f \in \mathscr D_{\mathrm{upr}, G_0}^{[0]}$ satisfy $f \ge 1$ $\mu$-a.e.\ on $O$.
By \eqref{eq:local-campbell-pushforward}, $U f \ge 1$ $\mathcal C_\mu^{[m]}$-a.e.\ on $u^{-1}(O)$.
Since $u^{-1}(O)$ is open, \eqref{eq:local-form-norm-estimates} gives
\begin{equation}\label{eq:sector-capacity-pullback}
\operatorname{Cap}_{G_m}^{[m]}(u^{-1}(O))
\le
\mathscr E_{G_m,1}^{[m]}(Uf,Uf)=
q\,\mathscr E_{G_0,1}^{[0]}(f,f).
\end{equation}

Conversely, let $O\subset G_m$ be open, 
and let $h\in\mathscr D_{\mathrm{upr},G_m}^{[m]}$ be admissible for $\operatorname{Cap}_{G_m}^{[m]}(O)$.
By normal contraction, we may assume that 
$0\le h\le1$ and $h=1$ $\mathcal C_\mu^{[m]}$-a.e.\ on $O$.
Choose a Borel representative of $h$ taking values in $[0,1]$,
and set
\[
N=O\cap\{h<1\}.
\]
Then $\mu(u(N))\le\mathcal C_\mu^{[m]}(N)=0$.
Since $qAh\ge n_{O\setminus N}
\ge\mathbf1_{u(O)\setminus u(N)}$,
$qAh$ is admissible for
$\operatorname{Cap}_{G_0}^{[0]}(u(O))$, and
\begin{equation}\label{eq:sector-capacity-image}
\begin{aligned}
\operatorname{Cap}_{G_0}^{[0]}(u(O))
&\le
\mathscr E_{G_0,1}^{[0]}(qAh,qAh)\\
&=
q^2\mathscr E_{G_0,1}^{[0]}(Ah,Ah)\\
&\le
q\,\mathscr E_{G_m,1}^{[m]}(h,h).
\end{aligned}
\end{equation}
Taking the infimum over admissible $f$ and $h$
in \eqref{eq:sector-capacity-pullback}
and \eqref{eq:sector-capacity-image}, respectively,
and then using outer regularity of the part capacities,
we obtain
\[
\begin{aligned}
\operatorname{Cap}_{G_m}^{[m]}(u^{-1}(C))
& \le q\,\operatorname{Cap}_{G_0}^{[0]}(C),
&&C \subset G_0,\\
\operatorname{Cap}_{G_0}^{[0]}(u(D))
& \le q\,\operatorname{Cap}_{G_m}^{[m]}(D),
&&D \subset G_m.
\end{aligned}
\]

Open exhaustions by sets of finite $1$-capacity follow from
\eqref{eq:sector-cutoff} on $G_j$ for the part forms and from
the constant $1$ at level $0$ and \eqref{eq:finite-tag-domain-cutoff} at level $m$
for the global forms. 
Hence, by
\cite[Theorem~1.2.14(ii) and Theorem~3.3.8(iii)]
{ChenFukushima},
\[
\operatorname{Cap}^{[j]}(D) = 0
\quad\Longleftrightarrow\quad
\operatorname{Cap}_{G_j}^{[j]}(D) = 0,
\qquad D \subset G_j,\quad j = 0, m.
\]
Finally, the sectors $G_{R, p}^{[m]}$, with $R \in \mathbb Q_+$ and $p \ge m$, cover $\mathfrak S^{[m]}$: for each configuration, local finiteness allows a rational radius containing all tags and avoiding all particles on its boundary.
Both assertions now follow from the local capacity inequalities and countable subadditivity.
\end{proof}

\subsection{Delabeling consistency of the killed diffusions}
Assume \ref{cond:QR} and use the notation of
Proposition~\ref{prop:local-delabeling-form}. 
For $j = k, \ell$, let $\mathfrak X^{[j], G}$ be the process associated with 
$(\mathscr E_G^{[j]},\mathscr D_{\mathrm{upr},G}^{[j]})$.
It is obtained by killing $\mathfrak X^{[j]}$ at
\[
\tau_G^{[j]}
=
\inf\{t \ge 0 : \mathfrak X_t^{[j]} \notin G^{[j]}\}.
\]
Thus
\[
\mathfrak X_t^{[j], G}
=
\begin{cases}
\mathfrak X_t^{[j]},& t < \tau_G^{[j]},\\
\Delta,& t \ge \tau_G^{[j]}.
\end{cases}
\]
Denote its law under $P_z^{[j]}$ by $P_z^{[j], G}$.
Extend $\mathfrak u$ by $\mathfrak u(\Delta)=\Delta$ and define
$(\mathfrak u_{\mathrm{path}}\omega)(t)=\mathfrak u(\omega(t))$.
\begin{prop}\label{prop:local-delabeling-process}
Assume \ref{cond:QR}. 
For $\mathscr E^{[\ell]}$-q.e.\ $z \in G^{[\ell]}$, 
\begin{equation}\label{eq:local-delabeling-law}
P_z^{[\ell], G} \circ \mathfrak u_{\mathrm{path}}^{-1}
=
P_{\mathfrak u(z)}^{[k], G}.
\end{equation}
The equality is understood as an identity of killed path laws, 
including their killing times.
\end{prop}
\begin{proof}
Write $\operatorname{Cap}_{G}^{[j]}$ for the $1$-capacity of the part form on $G^{[j]}$, $j = k, \ell$.
The pullback argument used to derive \eqref{eq:sector-capacity-pullback}, together with \eqref{eq:local-form-norm-estimates}, gives
\begin{equation}\label{eq:local-capacity-pullback}
\operatorname{Cap}_{G}^{[\ell]}
\bigl(\mathfrak u^{-1}(B)\cap G^{[\ell]}\bigr)
\le
(n-k)^{[\ell-k]}
\operatorname{Cap}_{G}^{[k]}(B),
\qquad B\subset G^{[k]}.
\end{equation}
By \eqref{eq:local-capacity-pullback} and continuity of $\mathfrak u$,
quasi-continuity is preserved under pullback.

Let $P_{t, G}^{[j]}$ denote the transition kernel of $\mathfrak X^{[j], G}$ on $G^{[j]} \cup \{\Delta\}$, with $\Delta$ absorbing.
Choose a countable measure-determining class of bounded Borel functions on $G^{[k]}$ containing $1$, and extend its elements by zero at $\Delta$.
These functions belong to $L^2(G^{[k]}, \mathcal C_\mu^{[k]})$ since $\mathcal C_\mu^{[k]}(G^{[k]}) \le n^{[k]} < \infty$.
By proper association, the preceding pullback property, and \eqref{eq:local-semigroup-intertwining},
\begin{equation}\label{eq:local-kernel-intertwining}
P_{t,G}^{[\ell]}(f\circ\mathfrak u)(z)
=
P_{t,G}^{[k]}f(\mathfrak u(z))
\end{equation}
holds $\operatorname{Cap}_{G}^{[\ell]}$-q.e.\ in $z$
for each such $f$ and $t \in \mathbb Q_{> 0}$.

By \eqref{eq:local-capacity-pullback} and countability,
choose a properly exceptional set $N$ for
$\mathfrak X^{[\ell],G}$ 
containing the exceptional sets 
for \eqref{eq:local-kernel-intertwining} and $\mathfrak u^{-1}(N_k)\cap G^{[\ell]}$, 
where $N_k$ is properly exceptional for $\mathfrak X^{[k],G}$. 
The identity \eqref{eq:local-kernel-intertwining}
for $\mathbf1_{G^{[k]}}$ also gives equality of the masses at $\Delta$.
Hence \eqref{eq:local-kernel-intertwining} holds outside $N$ for every bounded Borel function on $G^{[k]}\cup\{\Delta\}$ and every $t\in\mathbb Q_{>0}$.

Since $N$ is properly exceptional,
the Markov property gives equality of the rational-time finite-dimensional distributions.
Right-continuity then gives equality of the killed path laws. 
Since $\Delta$ is absorbing, the killing time is
\[
\inf\{r \in \mathbb Q_+ : \omega(r) = \Delta\},
\qquad \inf \varnothing = \infty,
\]
which is preserved by $\mathfrak u_{\mathrm{path}}$.
Since $N$ is $\mathscr E^{[\ell]}$-polar by \cite[Theorem~3.3.8(iii)]{ChenFukushima},
\eqref{eq:local-delabeling-law} follows;
cf.\ \cite[proof of Lemma~4.2, (4.18)--(4.21)]{osada2010non-explosion}.
\end{proof}

\subsection{Delabeling consistency up to the lifetime}
Assume \ref{cond:QR}. 
Fix $0 \le k < \ell$ and write $\mathfrak u = \mathfrak u^{[k, \ell]}$.

We now remove the localization in Proposition~\ref{prop:local-delabeling-process}; cf.\ \cite[Lemmas~4.3--4.4 and proof of Theorem~2.4]{osada2010non-explosion}.
\begin{prop}\label{prop:delabeling-lifetime}
Assume \ref{cond:QR}.
For $\mathscr E^{[\ell]}$-q.e.\ $z \in \mathfrak S^{[\ell]}$, there exists a coupling $Q_z$ of $P_z^{[\ell]}$ and $P_{\mathfrak u(z)}^{[k]}$ such that
\begin{equation}\label{eq:delabeling-lifetime}
\begin{aligned}
\zeta^{[\ell]}& \le \zeta^{[k]},\\
\mathfrak X_t^{[k]}
& = \mathfrak u(\mathfrak X_t^{[\ell]}),
\qquad 0 \le t < \zeta^{[\ell]},
\end{aligned}
\qquad Q_z\text{-a.s.},
\end{equation}
where the coordinate processes on the product path space are denoted by the same symbols.

In particular, if $\mathfrak X^{[\ell]}$ is conservative, then, for $ \mathscr E^{[\ell]}\text{-q.e. }z \in \mathfrak S^{[\ell]}$,
\begin{equation}\label{eq:global-delabeling-law}
P_z^{[\ell]} \circ \mathfrak u_{\mathrm{path}}^{-1}
=
P_{\mathfrak u(z)}^{[k]}
.\end{equation}
\end{prop}
\begin{proof}
\smallskip
\noindent\emph{Local lifetime inequality.} 
For $R>0$ and an integer $n>\ell$, 
put $G^{[j]}=G_{R,\ell,n}^{[j]}$, $j\in\{0,k,\ell\}$,
and let $\zeta_G^{[j]}$ denote the corresponding part lifetime.
Fix $j \in \{k, \ell\} \cap \mathbb N$.
For each $L \in \mathbb N$, choose a nonnegative $\varphi_L \in C_0^\infty(\Rd )$ with $\varphi_L \ge 1$ on $B_L$.

Since $1\in\Domu$ and $\Emu(1,1)=0$,
$\mathfrak X^{[0]}$ is conservative, so continuity gives
\[
\sup_{0 \le t < \zeta_G^{[0]}}
\langle\varphi_L, \mathfrak X_t^{[0]}\rangle < \infty
\quad\text{on }\{\zeta_G^{[0]} < \infty\}.
\]
This is a measurable property of the killed path, since the supremum can be taken over rational times before killing.
Thus \eqref{eq:local-delabeling-law}, applied from level $j$ to level $0$, together with Lemma~\ref{lem:capacity-transfer}(1), gives
\[
\sup_{0 \le t < \zeta_G^{[j]}}
\left\langle
\varphi_L, \mathfrak u^{[0, j]}(\mathfrak X_t^{[j]})
\right\rangle < \infty
\quad\text{on }\{\zeta_G^{[j]} < \infty\},
\qquad L \in \mathbb N,
\]
simultaneously for all $L$, almost surely for quasi-every starting point in $G^{[j]}$.

If $\zeta_G^{[j]}=\zeta^{[j]}<\infty$, then
$\bm X_t^{[j]}\in B_R^j$ for all $t<\zeta^{[j]}$ and
\[
\sup_{0\le t<\zeta^{[j]}}
\mathfrak X_t^{[j],*}(B_L)
\le
\sup_{0\le t<\zeta_G^{[j]}}
\left\langle
\varphi_L,\mathfrak u^{[0,j]}(\mathfrak X_t^{[j]})
\right\rangle
<\infty,
\qquad L\in\mathbb N.
\]
By \eqref{eq:tag-exit-times} and \eqref{eq:finite-tag-explosion-times},
$\zeta_{\mathrm{tag}}^{[j]}=\zeta_{\mathrm{conf}}^{[j]}=\infty$,
contradicting \eqref{eq:lifetime-decomposition}.
For $j = 0$, conservativeness gives the conclusion directly.
Since $\zeta_G^{[j]} \le \zeta^{[j]}$, we obtain
\begin{equation}\label{eq:local-lifetime-inequality}
\zeta_G^{[j]} < \infty
\quad\Longrightarrow\quad
\zeta_G^{[j]} < \zeta^{[j]},
\qquad j = k, \ell,
\end{equation}
almost surely for quasi-every starting point in $G^{[j]}$.
Consequently, whenever $\zeta_G^{[j]} < \infty$, $\mathfrak X_{\zeta_G^{[j]}}^{[j]}$ is the exit point from $G^{[j]}$.

\smallskip
\noindent\emph{Localization and nonaccumulation.}
Choose a countable open cover $(V_a)$ of $\mathfrak S^{[\ell]}$ such that
\[
\overline V_a \subset G_a^{[\ell]}
:= G_{R_a, \ell, n_a}^{[\ell]},
\qquad
R_a \in \mathbb Q_+,\quad n_a > \ell,
\]
and put $G_a^{[k]} = G_{R_a, \ell, n_a}^{[k]}$.
We write $\operatorname{Cap}_{G_a}^{[\ell]}$ for the capacity of the part form on $G_a^{[\ell]}$.

For $j = k, \ell$, choose a properly exceptional set $N_{\mathrm{life}}^{[j]}$ such that, for every $a$, \eqref{eq:local-lifetime-inequality} holds $P_z^{[j]}$-a.s.\ for every $z \in G_a^{[j]} \setminus N_{\mathrm{life}}^{[j]}$.
By the equivalence of part and global polarity and 
\eqref{eq:local-capacity-pullback}, we have
\[
\operatorname{Cap}_{G_a}^{[\ell]}
\bigl(
\mathfrak u^{-1}(N_{\mathrm{life}}^{[k]})
\cap G_a^{[\ell]}
\bigr) = 0.
\]
For each $a$, both the exceptional set for
\eqref{eq:local-delabeling-law} and
$\mathfrak u^{-1}(N_{\mathrm{life}}^{[k]})\cap G_a^{[\ell]}$
are polar.
Their countable union over $a$, together with
$N_{\mathrm{life}}^{[\ell]}$, is polar.
Choose a properly exceptional set $N^{[\ell]}$
containing this union, and fix $z\notin N^{[\ell]}$.

Decompose $\mathfrak X^{[\ell]}$ under $P_z^{[\ell]}$ as follows.
Set $\widehat T_0=0$ and, on $\{\widehat T_r<\infty\}$,
recursively define
\[
\widehat a_r
=\min\{a:\mathfrak X_{\widehat T_r}^{[\ell]}\in V_a\},
\qquad
\widehat T_{r+1}
=\inf\{t>\widehat T_r:
\mathfrak X_t^{[\ell]}\notin G_{\widehat a_r}^{[\ell]}\}.
\]
After the first infinite $\widehat T_r$,
all subsequent times are set to $\infty$.
By the strong Markov property at $\widehat T_r$
and \eqref{eq:local-lifetime-inequality},
$\widehat T_{r+1}<\infty$ implies
$\widehat T_{r+1}<\zeta^{[\ell]}$.

Suppose $\widehat T_r\uparrow T<\zeta^{[\ell]}$.
Choose $b$ with $\mathfrak X_T^{[\ell]}\in V_b$.
By continuity, $\widehat a_r\le b$ eventually,
so $\widehat a_r=a$ along a subsequence for some $a$.
Since $\widehat T_r,\widehat T_{r+1}\to T$,
continuity gives
\[
\mathfrak X_T^{[\ell]}
\in\overline V_a\cap(G_a^{[\ell]})^c
=\varnothing,
\]
a contradiction.
Consequently,
\begin{equation}\label{eq:segment-exit-limit}
\widehat T_r\uparrow\zeta^{[\ell]}
\quad\text{if $\widehat T_r<\infty$ for every $r$.}
\end{equation}

\smallskip
\noindent\emph{Disintegration of the local laws.}
By continuity and \eqref{eq:local-lifetime-inequality},
for each $a$ the killed paths may be regarded as elements
of the standard Borel spaces
$D([0,\infty),\mathfrak S^{[j]}\sqcup\{\Delta\})$, $j=k,\ell$. 
For $j=k,\ell$, write $P_x^{[j],a}$ for the law of $\mathfrak X^{[j]}$ killed on leaving $G_a^{[j]}$.
By \eqref{eq:local-delabeling-law} and the kernel
disintegration theorem \cite[Corollary~3.6]{Kallenberg2021},
there exists a probability kernel
$K_a(x,\omega^k,d\omega^\ell)$,
jointly measurable in $(x,\omega^k)$, such that,
for $x\in G_a^{[\ell]}\setminus N^{[\ell]}$,
\begin{equation}\label{eq:segment-disintegration}
P_x^{[\ell],a}(d\omega^\ell)\,
\delta_{\mathfrak u_{\mathrm{path}}(\omega^\ell)}(d\omega^k)
=
P_{\mathfrak u(x)}^{[k],a}(d\omega^k)\,
K_a(x,\omega^k,d\omega^\ell).
\end{equation}

Let $Y$ have law $P_{\mathfrak u(z)}^{[k]}$, and let
$(U_r)_{r\ge0}$ be i.i.d.\ uniform on $[0,1]$,
independent of $Y$.
Let $\mathrm{Leb}_{[0,1]}$ denote Lebesgue measure on $[0,1]$.
Their joint law is
\[
\mathbf P_z
=
P_{\mathfrak u(z)}^{[k]}
\otimes \mathrm{Leb}_{[0,1]}^{\otimes\mathbb N_0}.
\]
By \cite[Lemma~4.22]{Kallenberg2021},
choose measurable maps $\Phi_a$ such that,
for every Borel set $A$ in the killed path space,
\[
K_a(x,\omega^k,A)
=
\int_0^1
\mathbf1_A(\Phi_a(x,\omega^k,u))\,du.
\]

\smallskip
\noindent\emph{Recursive construction.}
We recursively construct
$(T_r,x_r,a_r,\omega_r^k,\omega_r^\ell)_{r\ge0}$
from $Y$ and $(U_r)$, starting from
$T_0=0$ and $x_0=z$.
At each step $r$, we continue the recursion only if
$T_r<\infty$.
If $T_r=\infty$, set $T_{r+1}=\infty$,
take $\omega_r^k$ and $\omega_r^\ell$
to be the constant cemetery path, and give $x_r,a_r$ fixed values.

At step $r$, let
\[
\mathcal G_t^{(r)}
=
\mathcal F_t^Y \vee \sigma(U_0, \ldots, U_{r - 1}),
\qquad
\mathcal H_r = \mathcal G_{T_r}^{(r)},
\]
with the usual augmentation.
Inductively, $T_r$ is a $\mathcal G^{(r)}$-stopping time,
$x_r$ and $(\omega_i^k,\omega_i^\ell)_{0\le i<r}$
are $\mathcal H_r$-measurable, and on $\{T_r<\infty\}$,
$x_r\notin N^{[\ell]}$ and $\mathfrak u(x_r)=Y_{T_r}$. 
If $T_r<\infty$, set
\[
a_r = \min\{a : x_r \in V_a\},
\qquad
T_{r + 1}
=
\inf\{t > T_r : Y_t \notin G_{a_r}^{[k]}\}.
\]
Then $T_{r + 1}$ is a $\mathcal G^{(r)}$-stopping time.
Let $\omega_r^k$ be the corresponding killed segment of $Y$ starting at $T_r$.

Since $a_r$ is $\mathcal H_r$-measurable and $U_0, \ldots, U_{r - 1}$ are independent of $Y$, 
the strong Markov property of $Y$ at $T_r$ gives,
on $\{T_r<\infty\}$,
\[
\mathbf P_z(\omega_r^k\in\cdot\mid\mathcal H_r)
=
P_{\mathfrak u(x_r)}^{[k], a_r}.
\]
Define
\[
\omega_r^\ell
=
\Phi_{a_r}(x_r, \omega_r^k, U_r).
\]
Since $U_r$ is independent of $\mathcal H_r\vee\sigma(\omega_r^k)$, 
the representation of $K_{a_r}$ by $\Phi_{a_r}$
and \eqref{eq:segment-disintegration} give
\begin{equation}\label{eq:segment-conditional-law}
\begin{aligned}
\mathbf P_z(\omega_r^\ell\in\cdot\mid\mathcal H_r)
& =
\int_{D([0,\infty),\,\mathfrak S^{[k]}\sqcup\{\Delta\})}
K_{a_r}(x_r,\omega,\cdot)\,
P_{\mathfrak u(x_r)}^{[k],a_r}(d\omega)\\
& =
P_{x_r}^{[\ell],a_r}.
\end{aligned}
\end{equation}
By \eqref{eq:segment-disintegration},
$\mathfrak u_{\mathrm{path}}(\omega_r^\ell)=\omega_r^k$
almost surely, including equality of their lifetimes. 

Put $s_r=T_{r+1}-T_r$ on $\{T_r<\infty\}$.
On $\{s_r<\infty\}$, \eqref{eq:local-lifetime-inequality},
\eqref{eq:segment-conditional-law}, continuity, and
proper exceptionality of $N^{[\ell]}$ give
\[
x_{r+1}:=\omega_r^\ell(s_r-)
\in\mathfrak S^{[\ell]}\setminus N^{[\ell]},
\qquad
\mathfrak u(x_{r+1})=Y_{T_{r+1}}.
\] 
Here $\omega_r^\ell(s_r-)$ denotes the left limit
of $\omega_r^\ell$ at $s_r$.
Since $\omega_r^\ell$ depends only on
$Y_{\cdot\wedge T_{r+1}}$ and $U_0,\ldots,U_r$,
$x_{r+1}$ is $\mathcal G_{T_{r+1}}^{(r+1)}$-measurable.

\smallskip
\noindent\emph{Identification and concatenation.}
Under $P_z^{[\ell]}$, let $\widehat\omega_r^\ell$
be the segment of $\mathfrak X^{[\ell]}$
started at $\widehat T_r$ and killed at
$\widehat T_{r+1}$ when $\widehat T_r<\infty$,
and the constant cemetery path otherwise.
By \eqref{eq:segment-conditional-law},
the strong Markov property of $\mathfrak X^{[\ell]}$,
and $x_{r+1}=\omega_r^\ell(s_r-)$,
induction yields
\begin{equation}\label{eq:segment-sequence-law}
\mathbf P_z\circ
((\omega_r^\ell)_{r\ge0})^{-1}
=
P_z^{[\ell]}\circ
((\widehat\omega_r^\ell)_{r\ge0})^{-1}.
\end{equation}

Put $T_\infty = \lim_r T_r$ and concatenate by
\[
Z_t =
\begin{cases}
\omega_r^\ell(t - T_r),&T_r \le t < T_{r + 1},\\
\Delta,&t \ge T_\infty.
\end{cases}
\]
With $T_r$ recovered as
\[
T_r=\sum_{i<r}\inf\{q\in\mathbb Q_+:\omega_i^\ell(q)=\Delta\},
\qquad \inf\varnothing=\infty,
\]
the concatenation defining \(Z\) gives a measurable map
$(\omega_r^\ell)_{r\ge0}\mapsto Z$
into $(\mathfrak S^{[\ell]}\sqcup\{\Delta\})^{[0,\infty)}$
with the product $\sigma$-field. 
By \eqref{eq:segment-sequence-law} and \eqref{eq:segment-exit-limit},
$Z$ has law $P_z^{[\ell]}$ and lifetime $T_\infty$.
 
Let $Q_z=\mathbf P_z\circ(Z,Y)^{-1}$.
Since $\mathfrak u_{\mathrm{path}}(\omega_r^\ell)=\omega_r^k$
for every $r$ with $T_r<\infty$,
\[
Y_t=\mathfrak u(Z_t),\qquad 0\le t<T_\infty.
\]
By \eqref{eq:local-lifetime-inequality},
$Y$ is alive on $[0,T_\infty)$.
Since $Z$ has lifetime $T_\infty$,
\eqref{eq:delabeling-lifetime} follows.
If $\mathfrak X^{[\ell]}$ is conservative,
\eqref{eq:global-delabeling-law} follows.
\end{proof}

\begin{lem}[Configuration-side non-explosion]
\label{lem:configuration-non-explosion}
Under \ref{cond:QR}, for each $j \in \mathbb N$
and $\mathscr E^{[j]}$-q.e.\ $z$,
\[
\zeta_{\mathrm{conf}}^{[j]} = \infty,
\qquad
\zeta^{[j]} = \zeta_{\mathrm{tag}}^{[j]},
\qquad
P_z^{[j]}\text{-a.s.}
\]
\end{lem}

\begin{proof}
A related configuration-side lifetime argument appears in
the work of H. Osada and the author
\cite[proof of Theorem~9.1(i), (9.12)--(9.14)
and the paragraph following (9.14)]{osada2025}.

Fix $j \in \mathbb N$.
Let $N_0$ be a properly exceptional set outside which $\mathfrak X^{[0]}$ is conservative and continuous.
By Lemma~\ref{lem:capacity-transfer}(1), $(\mathfrak u^{[0, j]})^{-1}(N_0)$ is $\mathscr E^{[j]}$-polar.
We include this set in the exceptional set of Proposition~\ref{prop:delabeling-lifetime}.

Fix a starting point outside this exceptional set and let $Q_z$ be the coupling in Proposition~\ref{prop:delabeling-lifetime}, applied with $k = 0$ and $\ell = j$.
For each $R \in \mathbb N$, choose a nonnegative $\phi_R \in C_0^\infty(\Rd )$ such that $\phi_R \ge 1$ on $B_R$.
For $0 \le t < \zeta^{[j]}$,
\begin{equation}\label{eq:configuration-particle-bound}
\mathfrak X_t^{[j],*}(B_R)
\le
\left\langle
\phi_R,\mathfrak u^{[0,j]}(\mathfrak X_t^{[j]})
\right\rangle
=
\langle\phi_R,\mathfrak X_t^{[0]}\rangle.
\end{equation}

Since $\mathfrak X^{[0]}$ is conservative and continuous,
\[
\sup_{0\le t\le T}
\langle\phi_R,\mathfrak X_t^{[0]}\rangle<\infty,
\qquad R,T\in\mathbb N,\quad Q_z\text{-a.s.}
\]
By \eqref{eq:configuration-particle-bound}
and \eqref{eq:finite-tag-exit-times},
for every $R,T\in\mathbb N$,
$\tau_{R,N}^{[j]}\ge T$ for all sufficiently large $N$,
$Q_z$-a.s. 
Hence
\[
\zeta_{\mathrm{conf}}^{[j]}
=
\inf_{R \in \mathbb N}
\lim_{N \to \infty} \tau_{R, N}^{[j]}
=
\infty,
\qquad Q_z\text{-a.s.}
\]
Since the level-$j$ marginal of $Q_z$ is $P_z^{[j]}$,
we have $\zeta_{\mathrm{conf}}^{[j]}=\infty$ and, by
\eqref{eq:lifetime-decomposition},
$\zeta^{[j]}=\zeta_{\mathrm{tag}}^{[j]}$, $P_z^{[j]}$-a.s.
\end{proof}

\subsection{Construction of the fully labeled process}

\begin{lem}[Reduction to conservativeness of $\mathfrak X^{[1]}$]
\label{lem:one-tag-conservativeness}
Under \ref{cond:QR}, $\mathfrak X^{[1]}$ is conservative
if and only if $\mathfrak X^{[m]}$ is conservative
for every $m\in\mathbb N$.
\end{lem}

\begin{proof}
It suffices to prove the forward implication.
Fix $m\ge2$ and assume that $\mathfrak X^{[1]}$
is conservative.

By permutation invariance of the upper $m$-labeled form,
Proposition~\ref{prop:delabeling-lifetime}
applies to each tagged coordinate with $k=1$ and $\ell=m$. 
By \eqref{eq:local-capacity-pullback} and the
localization argument in the proof of
Proposition~\ref{prop:delabeling-lifetime},
the pullbacks of the exceptional set at level $1$ 
are $\mathscr E^{[m]}$-polar.

Thus, for $\mathscr E^{[m]}$-q.e.\ $z$,
each $X^{[m],i}$ agrees up to $\zeta^{[m]}$
with the tagged coordinate of a conservative
one-labeled diffusion. 
Hence, $P_z^{[m]}$-a.s.,
\[
\sup_{0\le t<T\wedge\zeta^{[m]}}
|X_t^{[m],i}|<\infty,
\qquad i\le m,\quad T\in\mathbb N.
\]
By \eqref{eq:tag-exit-times},
$\zeta_{\mathrm{tag}}^{[m]}=\infty$.
Lemma~\ref{lem:configuration-non-explosion}
then gives $\zeta^{[m]}=\infty$.
\end{proof}

In the remainder of this subsection, we assume
Assumptions~\ref{assumption:logderi}
and~\ref{assumption:non-explosion}.

By Theorem~\ref{Gibbs:l:5}, $\mathfrak X^{[0]}$ is conservative.
By Assumption~\ref{assumption:non-explosion}
and Lemmas~\ref{lem:configuration-non-explosion}
and~\ref{lem:one-tag-conservativeness},
\begin{equation}\label{eq:finite-level-conservativeness}
P_z^{[m]}(\zeta^{[m]}=\infty)=1
\quad\text{for $\operatorname{Cap}^{[m]}$-q.e.\
$z\in\mathfrak S^{[m]}$},
\qquad m\in\mathbb N.
\end{equation}
Hence Proposition~\ref{prop:delabeling-lifetime}
yields \eqref{eq:global-delabeling-law}
for every $0\le k<\ell$.

For $m\in\mathbb N_0$, we also use
$\mathfrak u^{[m,\infty]}$ from \eqref{eq:full-delabeling-map}
for its pointwise action on paths.

\begin{prop}\label{prop:fully-labeled-process}
Assume Assumptions~\ref{assumption:logderi}
and~\ref{assumption:non-explosion}.
There exists a Borel set $\fSo \subset \mathfrak S$ such that $\mathfrak S \setminus \fSo $ is properly exceptional for $\mathfrak X^{[0]}$. 
There exists a measurable family $(\mathbb P_{\bm x})$,
indexed by $\bm x\in\Slab\cap\ulab^{-1}(\fSo)$,
such that $\bm X=(X^i)_{i\in\mathbb N}$ is a continuous strong Markov process 
starting from $\bm x$ under $\mathbb P_{\bm x}$.
For every such $\bm x$,
\begin{equation}\label{eq:fully-labeled-marginals}
\mathbb P_{\bm x} \circ
 \bigl(\mathfrak u^{[m, \infty]}\bigr)^{-1}
= P_{\mathfrak u^{[m, \infty]}(\bm x)}^{[m]},
\qquad m \in \mathbb N_0.
\end{equation}
Moreover, the family $(\mathbb P_{\bm x})$ is permutation covariant: 
for every permutation $\pi$ of $\mathbb N$ and every such $\bm x$,
\[
\mathbb P_{\pi \bm x}
=
\mathbb P_{\bm x} \circ \pi^{-1}.
\]
Every projection $\mathfrak u^{[m, \infty]}(\bm X)$ is continuous and has the strong Markov property with respect to the usual augmentation of the natural filtration of $\bm X$.
Moreover,
\begin{equation}\label{eq:fully-labeled-invariance}
\mathbb P_{\bm x}
\bigl(\mathfrak u(\bm X_t) \in \fSo
\text{ for all }t \ge 0\bigr) = 1.
\end{equation}
\end{prop}

\begin{proof}
We first obtain finite-level permutation covariance, construct a projective-limit path law, and establish the strong Markov property of the projective process.
We then show that the labeled particles exhaust
$\mathfrak X_t^{[0]}$ for all $t\ge0$,
first for $\mu$-almost every initial configuration
and then for quasi-every initial configuration
using a capacity argument.

\smallskip
\noindent\emph{Projective construction.} 
For a permutation $\sigma$ of $\{1, \ldots, m\}$, let $\sigma$ act on $\mathfrak S^{[m]}$ by permuting the tagged coordinates, and use the same notation for the induced action on paths.
The Campbell measure $\mathcal C_\mu^{[m]}$ and the upper form $(\mathscr E^{[m]}, \mathscr D_{\mathrm{upr}}^{[m]})$ are invariant under this action.
Hence the associated semigroup commutes with $\sigma$. 
As in the proof of Proposition~\ref{prop:local-delabeling-process},
proper association yields, outside a properly exceptional set,
\begin{equation}\label{eq:finite-level-permutation-covariance}
P_z^{[m]} \circ \sigma^{-1} = P_{\sigma z}^{[m]}.
\end{equation}

For each $m\in\mathbb N_0$, choose a properly exceptional set
$N_m$ such that the restriction of $\mathfrak X^{[m]}$ to
$\mathfrak S^{[m]}\setminus N_m$ is a conservative Borel right process.
For $m\ge1$, enlarge $N_m$, if necessary, so that
\eqref{eq:global-delabeling-law} holds outside $N_m$ for all
$0\le k<m$, and \eqref{eq:finite-level-permutation-covariance}
holds there for every permutation of the $m$ tagged coordinates.
By Lemma~\ref{lem:capacity-transfer}(2),
\[
\operatorname{Cap}^{[0]}
\bigl(\mathfrak u^{[0,m]}(N_m)\bigr)=0.
\]

Enlarge
\[
N_0\cup
\bigcup_{m\ge1}\mathfrak u^{[0,m]}(N_m)
\]
to a Borel properly exceptional set $N$ for $\mathfrak X^{[0]}$, and set
\[
E=\mathfrak S\setminus N,\qquad
E_0=E,\qquad
E_m=(\mathfrak u^{[0,m]})^{-1}(E),\quad m\ge1.
\]
Since $E_m\subset\mathfrak S^{[m]}\setminus N_m$,
\eqref{eq:global-delabeling-law} and
\eqref{eq:finite-level-permutation-covariance}
hold on $E_m$ for all $0\le k<m$ and every permutation, respectively.
Moreover, \eqref{eq:global-delabeling-law} with $k=0$
and the invariance of $E$ under $\mathfrak X^{[0]}$
imply that $E_m$ is invariant under $\mathfrak X^{[m]}$.

Consider the projective state space
\[
\widehat{\mathfrak S}
=
\left\{
(z^{[m]})_{m \ge 0} \in \prod_{m \ge 0} E_m :
\mathfrak u^{[k, m]}(z^{[m]}) = z^{[k]}
\text{ for }0 \le k < m
\right\}.
\]
The space $\widehat{\mathfrak S}$ is a Borel subset of $\prod_{m \ge 0} \mathfrak S^{[m]}$.
We take the projective path space to be the subset of $\prod_{m \ge 0} C([0, \infty), \mathfrak S^{[m]})$ on which the delabeling identities hold at every time.
These identities need only be imposed at rational times, so this path space is standard Borel.
For each $\widehat z=(z^{[m]})_{m\ge0}\in\widehat{\mathfrak S}$,
the projective-limit theorem \cite[Corollary~8.22]{Kallenberg2021} applied to $(P_{z^{[m]}}^{[m]})_{m\ge0}$ gives a probability measure $\mathbb Q_{\widehat z}$ on the projective path space. 
It is unique because the Borel $\sigma$-field is generated by the finite-level coordinate projections.
Moreover, $(\mathbb Q_{\widehat z})_{\widehat z \in \widehat{\mathfrak S}}$ is a measurable kernel by a monotone class argument on finite-level cylinder sets.

On the projective path space, write $\mathfrak X^{[m]}$ for the coordinate process at level $m$. 
Since $\mathfrak u^{[i,m]}(\mathfrak X^{[m]})
=\mathfrak X^{[i]}$ for $m>i$,
we have $X^{[m],i}=X^{[i],i}$ for all $m\ge i$.
Set $X^i=X^{[i],i}$ and
$\bm X=(X^i)_{i\in\mathbb N}$. 
Then, simultaneously for all $m\ge1$ and $t\ge0$,
\begin{equation}\label{eq:projective-residual-configurations}
\mathfrak X_t^{[0]}
=
\sum_{i = 1}^{m} \delta_{X_t^i} + \mathfrak X_t^{[m],*},
\qquad
\sum_i \delta_{X_t^i} \le \mathfrak X_t^{[0]}.
\end{equation}

Set
\[
\widehat{\mathfrak X}_t
=
(\mathfrak X_t^{[m]})_{m \ge 0}.
\]
We first show that each finite-level projection $\mathfrak X^{[m]}$ has the strong Markov property with respect to the natural filtration of $\widehat{\mathfrak X}$.
For $m \in \mathbb N_0$, let $T_t^{[m]}$ and $R_\alpha^{[m]}$ denote the transition semigroup of $\mathfrak X^{[m]}$ and its resolvent,
\[
R_\alpha^{[m]} f
=
\int_0^\infty e^{-\alpha t} T_t^{[m]} f\,d t,
\qquad \alpha > 0.
\]
Fix $\widehat z \in \widehat{\mathfrak S}$ and let
\[
\mathcal G_t^0
=
\sigma \bigl(\widehat{\mathfrak X}_s : 0 \le s \le t\bigr)
=
\sigma \bigl(
\mathfrak X_s^{[m]} : 0 \le s \le t,\ m \in \mathbb N_0
\bigr)
\]
be the natural filtration of $\widehat{\mathfrak X}$, and let $(\mathcal G_t)$ be its $\mathbb Q_{\widehat z}\,$-completion and right-continuous augmentation.

For $n \ge m$, let
\[
\mathcal G_t^{[n]}
=
\sigma \bigl(\mathfrak X_s^{[n]} : 0 \le s \le t\bigr).
\]
By projective consistency, $(\mathcal G_t^{[n]})_{n \ge m}$ is increasing and generates $\mathcal G_t^0$.
For every bounded Borel function $f$ on $\mathfrak S^{[m]}$, 
the Markov property of $\mathfrak X^{[n]}$ and \eqref{eq:global-delabeling-law} give
\[
\mathbb E_{\mathbb Q_{\widehat z}}
\bigl[
f(\mathfrak X_{t + s}^{[m]})
\mid \mathcal G_t^{[n]}
\bigr]
=
(T_s^{[m]} f)(\mathfrak X_t^{[m]}),
\qquad n \ge m.
\]
Hence, by L\'evy's upward theorem,
\[
\mathbb E_{\mathbb Q_{\widehat z}}
\bigl[
f(\mathfrak X_{t + s}^{[m]}) \mid \mathcal G_t^0
\bigr]
=
(T_s^{[m]} f)(\mathfrak X_t^{[m]}).
\] 
Consequently, for bounded continuous $f$ on $\mathfrak S^{[m]}$,
\[
M_t
:= e^{-\alpha t}
(R_\alpha^{[m]} f)(\mathfrak X_t^{[m]})
+
\int_0^t e^{-\alpha r} f(\mathfrak X_r^{[m]})\,d r
\]
is a bounded $(\mathcal G_t^0)$-martingale.
Since $\mathfrak X^{[m]}$ is a right process,
$M$ is right-continuous and remains a martingale with respect to $(\mathcal G_t)$.
For every finite $(\mathcal G_t)$-stopping time $\tau$,
optional sampling at $\tau$ and $\tau+s$, followed by $s\to\infty$, gives
\begin{equation}\label{eq:projective-stopped-resolvent}
\mathbb E_{\mathbb Q_{\widehat z}}
\left[
\left.
\int_0^\infty e^{-\alpha t}
f(\mathfrak X_{\tau+t}^{[m]})\,d t
\right|
\mathcal G_\tau
\right]
=
(R_\alpha^{[m]} f)(\mathfrak X_\tau^{[m]}),
\qquad \alpha>0.
\end{equation}
We claim that
\begin{equation}\label{eq:projective-strong-markov}
\mathbb E_{\mathbb Q_{\widehat z}}
\bigl[
f(\mathfrak X_{\tau+t}^{[m]}) \mid \mathcal G_\tau
\bigr]
=
(T_t^{[m]} f)(\mathfrak X_\tau^{[m]}),
\qquad t\ge0.
\end{equation}
For each $A\in\mathcal G_\tau$, \eqref{eq:projective-stopped-resolvent}
shows that the two sides of \eqref{eq:projective-strong-markov},
integrated over $A$, have the same Laplace transform in $t$.
The left-hand integral is continuous by path continuity, and the
right-hand integral by the resulting stochastic continuity of $T_t^{[m]}$.
Since $A$ is arbitrary, uniqueness of Laplace transforms proves the claim.
A monotone class argument extends \eqref{eq:projective-strong-markov} to bounded Borel $f$.
Fix $r\in\mathbb N$ and $m_1,\ldots,m_r\in\mathbb N_0$, and put $m=\max_{1\le i\le r}m_i$.
For $\widehat z=(z^{[j]})_{j\ge0}\in\widehat{\mathfrak S}$,
$z^{[m_i]}=\mathfrak u^{[m_i,m]}(z^{[m]})$, $ i=1,\ldots,r.$
Hence, for every bounded Borel function $g$ on
$\prod_{i=1}^r\mathfrak S^{[m_i]}$,
$g(z^{[m_1]},\ldots,z^{[m_r]})=f(z^{[m]})$
for some bounded Borel $f$ on $\mathfrak S^{[m]}$.
Since the level-$m$ marginal of
$\mathbb Q_{\widehat{\mathfrak X}_\tau}$ is
$P_{\mathfrak X_\tau^{[m]}}^{[m]}$,
and the cylinder functions generate the Borel $\sigma$-field
of $\widehat{\mathfrak S}$, another monotone class argument
applied to \eqref{eq:projective-strong-markov}
gives the strong Markov property of $\widehat{\mathfrak X}$.

\smallskip
\noindent\emph{Exhaustion of the unlabeled configuration.} 
For $\bm x \in \Slab \cap \ulab ^{-1}(E)$, set
\[
\xi = \ulab (\bm x),\qquad
\widehat z(\bm x)
=
\bigl(\mathfrak u^{[m, \infty]}(\bm x)\bigr)_{m \ge 0},\qquad 
\mathbb Q_{\bm x} = \mathbb Q_{\widehat z(\bm x)}.
\] 
The map $\bm x \mapsto \widehat z(\bm x)$ is Borel.
For the capacity argument below, also set
$\mathbb Q_{\bm x}=P_{(\bm x,0)}^{[n]}$
for $n\in\mathbb N$ and
$\bm x=(x^1,\ldots,x^n)\in(\mathbb R^d)^n$
with $\xi=\sum_{i=1}^n\delta_{x^i}\in E$.
When $0\in E$, set $\mathbb Q_{\varnothing}=P_0^{[0]}$.
For $n\ge1$, write $\bm X=\bm X^{[n]}$ and
$\mathfrak X^{[0]}
=\mathfrak u^{[0,n]}(\mathfrak X^{[n]})$.
For finite configurations, sums over labels run from
$1$ to $n$ and are empty for $n=0$.
We also use $T_t^{[m]}$ for its extension to nonnegative
Borel functions.

For $R\in\mathbb N$, we regard $\mathbf1_{B_R}$
as a function on $\mathfrak S^{[1]}$ depending only
on the tagged coordinate.
By \eqref{eq:finite-level-permutation-covariance}
and \eqref{eq:global-delabeling-law}, for each $i$,
\begin{equation}\label{eq:one-tag-count-identity}
(T_t^{[1]}\mathbf1_{B_R})(x^i,\xi-\delta_{x^i})
=
\mathbb E_{\mathbb Q_{\bm x}}
\bigl[\mathbf1_{B_R}(X_t^i)\bigr].
\end{equation}
By \eqref{Campbell:formula}, symmetry and
conservativeness of $T_t^{[0]}$ and $T_t^{[1]}$,
and \ref{condi:LM1},
\begin{equation}\label{eq:campbell-tagged-integral-identity}
\begin{aligned}
&\int_{\mathfrak S}\int_{\mathbb R^d}
(T_t^{[1]}\mathbf1_{B_R})(y,\xi-\delta_y)\,
\xi(dy)\,\mu(d\xi)\\
&\quad=
\int_{\mathfrak S}
\mathbb E_{P_\xi^{[0]}}
\left[\mathfrak X_t^{[0]}(B_R)\right]\mu(d\xi)
=
\int_{\mathfrak S}\xi(B_R)\,\mu(d\xi)
<\infty.
\end{aligned}
\end{equation}
By \eqref{eq:projective-residual-configurations},
\begin{equation}\label{eq:campbell-tagged-count}
0\le
\mathbb E_{\mathbb Q_{\bm x}}
\left[
\mathfrak X_t^{[0]}(B_R)
-\sum_{i}\mathbf1_{B_R}(X_t^i)
\right].
\end{equation}
By \eqref{eq:global-delabeling-law} with $k=0$ and
\eqref{eq:one-tag-count-identity} summed over $i$, the expectations 
$
\mathbb E_{\mathbb Q_{\bm x}}
\left[\mathfrak X_t^{[0]}(B_R)\right]
$ 
and 
$
\mathbb E_{\mathbb Q_{\bm x}}
\left[\sum_i \mathbf 1_{B_R}(X_t^i)\right]
$
depend only on $\xi$.
By \eqref{eq:campbell-tagged-integral-identity}, these two expectations
have the same finite integral with respect to $\mu(d\xi)$.
Hence, for $\mu$-a.e.\ $\xi$ and every enumeration $\bm x$ of $\xi$,
the nonnegative expectation in \eqref{eq:campbell-tagged-count}
vanishes for all $t\in\mathbb Q_+$ and $R\in\mathbb N$.
Consequently,
$\mathfrak X_t^{[0]}=\sum_i\delta_{X_t^i}$
for all $t\in\mathbb Q_+$, $\mathbb Q_{\bm x}$-a.s.,
for every such enumeration.

To extend $\mathfrak X_t^{[0]}=\sum_i\delta_{X_t^i}$ 
from rational $t$ to all $t\ge0$, 
it suffices to prove vague continuity of the right-hand side.
Fix $t \ge 0$ and $\varphi \in C_c(\mathbb R^d)$, and choose $r > 0$ such that $\operatorname{supp} \varphi \subset B_r$ and $\mathfrak X_t^{[0]}(\partial B_r) = 0$.
By local finiteness, choose a nonnegative $h \in C_0^\infty(\mathbb R^d)$ equal to one on an annulus $A$ containing $\partial B_r$ and satisfying $\langle h, \mathfrak X_t^{[0]}\rangle = 0$.
By vague continuity, there exists a neighborhood $J$ of $t$ such that
\[
\mathfrak X_s^{[0]}(A)
\le \langle h, \mathfrak X_s^{[0]}\rangle < 1,
\qquad s \in J.
\]
Hence $\mathfrak X_s^{[0]}(A) = 0$ for all $s \in J$.
By \eqref{eq:projective-residual-configurations} and continuity of the paths $X^i$, the finite set $I := \{i : X_t^i \in B_r\}$ satisfies $\{i : X_s^i \in B_r\} = I $ for each $ s \in J.$
Hence
\[
s \longmapsto
\left\langle \varphi, \sum_{i\in I}\delta_{X_s^i}\right\rangle
\]
is continuous on $J$.
Consequently, for $\mu$-a.e.\ $\xi$ and every enumeration $\bm x$ of $\xi$,
\begin{equation}\label{eq:fully-labeled-exhaustion}
\mathfrak X_t^{[0]} = \sum_i \delta_{X_t^i},
\qquad t \ge 0,
\quad
\mathbb Q_{\bm x}\text{-a.s.}
\end{equation}

\smallskip
\noindent\emph{Capacity argument.} 
It remains to upgrade \eqref{eq:fully-labeled-exhaustion} from $\mu$-a.e.\ to $\operatorname{Cap}^{[0]}$-q.e.\ starting configuration $\xi \in \mathfrak S$.
Let
\[
F=\left\{\mathfrak X_t^{[0]}\ne
\sum_i\delta_{X_t^i}\text{ for some }t\ge0\right\},
\qquad
\widehat p(\bm x)=\mathbb Q_{\bm x}(F).
\]
Continuity of $\mathfrak X^{[0]}$ and $t \mapsto \sum_i \delta_{X_t^i}$ makes $F$ testable at rational times, hence Borel.
Since $\bm x\mapsto\widehat z(\bm x)$ is Borel and $(\mathbb Q_{\widehat z})$ is a measurable kernel,
$\widehat p$ is Borel for infinite sequences;
for finite tuples $\bm x$, 
the same follows from the kernel $\bm x\mapsto P_{(\bm x,0)}^{[n]}$.

For any permutation $\pi$ of the labels and any finite set $I$ of labels,
\eqref{eq:finite-level-permutation-covariance} and
\eqref{eq:global-delabeling-law} give
\[
\mathbb Q_{\pi\bm x}\circ
\bigl(\mathfrak X^{[0]},(X^i)_{i\in I}\bigr)^{-1}
=
\mathbb Q_{\bm x}\circ
\bigl(\mathfrak X^{[0]},(X^{\pi^{-1}(i)})_{i\in I}\bigr)^{-1}.
\]
Since $I$ is arbitrary and $F$ is invariant under relabeling,
$\widehat p(\pi\bm x)=\widehat p(\bm x)$, so $\widehat p(\bm x)$ depends only on $\xi$.
On the disjoint union of finite tuples and $\Slab$,
the map $\bm x\mapsto\sum_i\delta_{x^i}$,
restricted to the preimage of $E$,
is a Borel surjection onto $E$ between standard Borel spaces.
For every $c\in\mathbb Q$, the images of
$\{\widehat p>c\}$ and $\{\widehat p\le c\}$
under this map are complementary analytic subsets of $E$.
Souslin's theorem therefore yields a Borel function
$p:E\to[0,1]$ satisfying
\[
p(\xi)=\widehat p(\bm x),
\qquad \xi=\sum_i\delta_{x^i}\in E.
\]
Set
\[
B = \{\xi \in E : p(\xi) > 0\}.
\]
By \eqref{eq:fully-labeled-exhaustion}, $p = 0$ $\mu$-a.e., and hence $\mu(B) = 0$.

We use the compact-hitting argument in the proof of \cite[Lemma~6.3]{osada2010non-explosion}.
Fix a compact set $K \subset B$ and set
\[
\tau_K = \inf\{t \ge 0 : \mathfrak X_t^{[0]} \in K\}.
\]
For $\xi\in E\setminus B$, choose $\bm x$ such that
$\sum_i\delta_{x^i}=\xi$ and set $\mathbb Q=\mathbb Q_{\bm x}$.
Let $\theta_t$ denote the time shift on paths,
$(\theta_t\omega)(s)=\omega(t+s)$.
Since $\{\tau_K<\infty\}\cap\theta_{\tau_K}^{-1}(F)\subset F$,
\[
0\le
\mathbb Q(\theta_{\tau_K}^{-1}(F),\,\tau_K<\infty)
\le \mathbb Q(F)=p(\xi)=0.
\]

Since $\mathbb Q(F)=0$, the case $\xi=0$ gives $\tau_K=\infty$.
Otherwise, \eqref{eq:full-delabeling-map} and
\eqref{eq:projective-residual-configurations},
together with the finite-particle convention above,
give, on $\{\tau_K<\infty\}\cap F^c$,
\begin{equation}\label{eq:stopped-state-identification}
\begin{aligned}
\widehat{\mathfrak X}_{\tau_K}
&=\widehat z(\bm X_{\tau_K})
&&\text{if }\xi(\mathbb R^d)=\infty,\\
\mathfrak X_{\tau_K}^{[n]}
&=(\bm X_{\tau_K},0)
&&\text{if }\xi(\mathbb R^d)=n\ge1.
\end{aligned}
\end{equation}
By \eqref{eq:stopped-state-identification}
and the strong Markov property of $\widehat{\mathfrak X}$
(or $\mathfrak X^{[n]}$ in the finite-particle case),
\[
0
=\mathbb Q(\theta_{\tau_K}^{-1}(F),\,\tau_K<\infty)
=\mathbb E_{\mathbb Q}
\left[
\mathbf1_{\{\tau_K<\infty\}}
p(\mathfrak X_{\tau_K}^{[0]})
\right].
\]

Since $\mathfrak X_{\tau_K}^{[0]}\in K\subset\{p>0\}$
on $\{\tau_K<\infty\}$ and $\mathfrak X^{[0]}$
has law $P_\xi^{[0]}$ under $\mathbb Q$,
\[
P_\xi^{[0]}(\tau_K<\infty)
=\mathbb Q(\tau_K<\infty)=0,
\qquad \xi\in E\setminus B.
\]
Since $\mu(E\setminus B)=1$, the hitting characterization
of capacity gives $\operatorname{Cap}^{[0]}(K)=0$.
As $K\subset B$ was arbitrary, capacitability yields
$\operatorname{Cap}^{[0]}(B)=0$.
Thus, for every $\xi\in E\setminus B$, and hence for
$\operatorname{Cap}^{[0]}$-q.e.\ $\xi\in\mathfrak S$,
\eqref{eq:fully-labeled-exhaustion} holds for every enumeration
$\bm x$ of $\xi$.

\smallskip
\noindent\emph{Completion of the construction.} 
Choose a properly exceptional set $N' \supset N \cup B$ and put $\fSo = \mathfrak S \setminus N'$.
For every $\bm x \in \Slab \cap \ulab ^{-1}(\fSo )$, \eqref{eq:fully-labeled-exhaustion} and \eqref{eq:projective-residual-configurations} give
\[
\mathfrak X_t^{[m],*}
=
\sum_{i > m} \delta_{X_t^i},
\qquad m \in \mathbb N,\ t \ge 0,
\quad
\mathbb Q_{\widehat z(\bm x)}\text{-a.s.}
\]
Set $\mathbb P_{\bm x} =\mathbb Q_{\bm x}\circ\bm X^{-1}$.
Then $(\mathbb P_{\bm x})$ is a measurable kernel satisfying \eqref{eq:fully-labeled-marginals}.

For any permutation $\pi$ of $\mathbb N$ and $k\in\mathbb N$,
choose a finite permutation $\sigma$ such that
$\sigma^{-1}(i)=\pi^{-1}(i)$ for $1\le i\le k$.
Since $\mathfrak u^{[k,\infty]}(\pi\bm x)
=\mathfrak u^{[k,\infty]}(\sigma\bm x)$,
\eqref{eq:fully-labeled-marginals} and
\eqref{eq:finite-level-permutation-covariance}
for $\sigma$ at a sufficiently large level give agreement of
$\mathbb P_{\pi\bm x}$ and $\mathbb P_{\bm x}\circ\pi^{-1}$
on the first $k$ labeled paths, proving permutation covariance.

Since $\mathfrak X_t^{[m]}=\mathfrak u^{[m,\infty]}(\bm X_t)$
for all $m\in\mathbb N_0$ and $t\ge0$, $\mathbb Q_{\bm x}$-a.s.,
and $X^i=X^{[i],i}$ by definition,
the natural filtrations of $\bm X$ and
$\widehat{\mathfrak X}$ have the same usual augmentation.
In this filtration, $\bm X$ inherits the strong Markov property
of $\widehat{\mathfrak X}$, and \eqref{eq:projective-strong-markov}
gives the strong Markov property of each $\mathfrak X^{[m]}$.
Finally, since $N'$ is properly exceptional for
$\mathfrak X^{[0]}$, the case $m=0$ of
\eqref{eq:fully-labeled-marginals} gives
\eqref{eq:fully-labeled-invariance}.
\end{proof}

\begin{rem}\label{rem:fully-labeled-without-noncollision}
In Osada's construction \cite[Section~2, Theorem~2.4]{osada2010non-explosion}, labels are assigned initially and followed along non-colliding configuration paths.
Proposition~\ref{prop:fully-labeled-process} instead constructs the fully labeled process from the consistent finite-labeled diffusions, without assuming non-collision.
The identity \eqref{eq:fully-labeled-exhaustion} holds for all times, including collision times, with multiplicities retained. 
\end{rem}

\subsection{Proof of \tref{l:weak-sol}}
\begin{proof}[Proof of \tref{l:weak-sol}]
Let $\fSo $ and $(\mathbb P_{\bm x})_{\bm x \in \Slab \cap \ulab ^{-1}(\fSo )}$ be as in Proposition~\ref{prop:fully-labeled-process}, and let $N_m$ be as in Lemma~\ref{lem:finite-tag-fukushima}.
By Lemma~\ref{lem:capacity-transfer}(2),
\[
\operatorname{Cap}^{[0]}
\left(
\bigcup_{m \ge 1} \mathfrak u^{[0, m]}(N_m)
\right) = 0.
\]
Enlarging $\bigcup_{m\ge1}\mathfrak u^{[0,m]}(N_m)$ to a properly exceptional set for $\mathfrak X^{[0]}$ and shrinking $\fSo$ accordingly, 
we may assume that 
\[
(\mathfrak u^{[0, m]})^{-1}(\fSo ) \cap N_m = \varnothing,
\qquad m \in \mathbb N.
\]
The conclusions of Proposition~\ref{prop:fully-labeled-process}, including the invariance of $\fSo $, remain valid.

Fix $\bm x \in \Slab \cap \ulab ^{-1}(\fSo )$ and work under $\mathbb P_{\bm x}$.
By \eqref{eq:finite-tag-drift},
\eqref{eq:fully-labeled-exhaustion}, and
\eqref{eq:projective-residual-configurations},
\begin{equation}\label{eq:drift-under-full-delabeling}
b_i^{[m]}(\mathfrak X_t^{[m]})
= \frac12 \mathfrak d_\mu^{[1]}
       (X_t^i, \mathfrak X_t^{i \diamond}),
\qquad 1\le i\le m,\quad t\ge0.
\end{equation}
By \eqref{eq:finite-level-conservativeness},
\eqref{eq:fully-labeled-marginals},
\eqref{eq:drift-under-full-delabeling}, and
\eqref{eq:finite-tag-drift-integrability},
taking a countable intersection over $m\in\mathbb N$,
we obtain
\begin{equation}\label{eq:full-drift-integrability}
\int_0^T
\left|\mathfrak d_\mu^{[1]}
(X_s^i,\mathfrak X_s^{i\diamond})\right|\,ds<\infty,
\qquad i\in\mathbb N,\quad T<\infty,
\quad\mathbb P_{\bm x}\text{-a.s.}
\end{equation}
Define
\begin{equation}\label{eq:canonical-driving-brownian}
B_t^i
= X_t^i - x^i
- \frac12 \int_0^t
\mathfrak d_\mu^{[1]}
       (X_s^i, \mathfrak X_s^{i \diamond})\,d s.
\end{equation}
By \eqref{eq:finite-tag-fukushima} and 
\eqref{eq:drift-under-full-delabeling},
$B^i=M^{[n],i}\circ\mathfrak u^{[n,\infty]}$
for every $n\ge i$.

Let $(\mathcal G_t^{[n]})$ and $(\mathcal G_t)$ be the $\mathbb P_{\bm x}$-completed natural filtrations of $\mathfrak X^{[n]}$ and $\bm X$,
respectively, and let
$(\mathcal F_t)$ be the right-continuous augmentation of $(\mathcal G_t)$.
Fix $m \in \mathbb N$ and set
\[
\tau_q
=
\inf\{t \ge 0 : |(B_t^1, \ldots, B_t^m)| \ge q\} \wedge q.
\]
For every $n \ge m$, $\tau_q$ is a $(\mathcal G_t^{[n]})$-stopping time and $(B_{t \wedge \tau_q}^1, \ldots, B_{t \wedge \tau_q}^m)$ is a bounded $(\mathcal G_t^{[n]})$-martingale.
Hence, for $i \le m$ and $s \le t$,
\[
\mathbb E_{\bm x}
\left[B_{t \wedge \tau_q}^i \mid \mathcal G_s^{[n]}\right]
=
B_{s \wedge \tau_q}^i.
\]
By \eqref{eq:fully-labeled-exhaustion} and
\eqref{eq:projective-residual-configurations},
$\mathcal G_s^{[n]}\uparrow\mathcal G_s$.
L\'evy's upward theorem gives the martingale property of the stopped vector
in $(\mathcal G_t)$, and continuity extends it to $(\mathcal F_t)$.
Since $\tau_q\uparrow\infty$, 
$(B^1,\ldots,B^m)$ is a continuous
$(\mathcal F_t)$-local martingale.
In the filtration $(\mathcal F_t)$, we therefore have
\[
\langle B^{i,\alpha},B^{j,\beta}\rangle_t
=\delta_{ij}\delta_{\alpha\beta}t
\]
by \eqref{eq:finite-tag-martingale-brackets} with $n\ge i\vee j$.
By L\'evy's characterization \cite[Chapter~II, Theorem~6.1]{IW},
each finite vector $(B^1,\ldots,B^m)$ is a standard 
$dm$-dimensional $(\mathcal F_t)$-Brownian motion,
so $(B^i)_{i\in\mathbb N}$ are independent 
$d$-dimensional Brownian motions in this filtration.

By \eqref{eq:canonical-driving-brownian}, the integral form of
\eqref{eq:ISDE} holds simultaneously for all $i\in\mathbb N$
and $t\ge0$ on one event of probability one.
By \eqref{eq:drift-under-full-delabeling},
the coefficient processes in Definition~\ref{d:IFC} are 
\[
\Phi^i(t)=I_d,\qquad
\Psi^i(t)
=b_i^{[m]}(\mathfrak X_t^{[m]})
=\frac12\mathfrak d_\mu^{[1]}
(X_t^i,\mathfrak X_t^{i\diamond}),
\quad m\ge i.
\]
Since $b_i^{[m]}$ is Borel and $\mathfrak X^{[m]}$
is continuous and adapted, $\Psi^i$ is predictable.
The integrability conditions in Definition~\ref{d:IFC}(iii)
follow from $\Phi^i=I_d$ and
\eqref{eq:full-drift-integrability}.
By \eqref{eq:fully-labeled-exhaustion} and
\eqref{eq:fully-labeled-invariance},
$\bm X_t\in\Slab\cap\ulab^{-1}(\fSo)$ for all $t\ge0$,
$\mathbb P_{\bm x}$-a.s.
Thus $(\bm X,\bm B)$ is a weak solution starting from $\bm x$.
\end{proof}

\section{Non-explosion criterion}\label{s:non-explosion-criterion}

In this section, we prove Lemma~\ref{lem:non-explosion-criterion}
and Proposition~\ref{prop:sharpness-non-explosion}.

We adapt the proof of Takeda's Gaussian exit estimate
\cite[Lemma~2.1]{Takeda1989} to weaken the first-moment
condition for one-tag non-explosion in
Osada~\cite[Theorem~2.5, (2.20)]{osada2010non-explosion}.
We then establish sharpness of the Gaussian growth
scale for a family of Poisson point processes.

\begin{lem}[Non-explosion criterion]\label{lem:non-explosion-criterion}
Assume \ref{cond:QR}, and set
\[
 V_1(R) = \mathbb E^\mu[\xi(B_R)],\qquad
 \ell(s) = \frac1{\sqrt{2 \pi}} \int_s^\infty e^{-t^2 / 2}\,d t.
\]
If there exists $T > 0$ such that, for every $R > 0$,
\begin{equation}\label{eq:gaussian-non-explosion-criterion}
 \liminf_{r \to \infty} V_1(R + r) \ell(r / \sqrt T) = 0,
\end{equation}
then \eqref{condition:non-explosion} holds. 
\end{lem}

\begin{proof}
\eqref{eq:gaussian-non-explosion-criterion}
implies $V_1(b)<\infty$ for every $b>0$.
Write $\nu=\mathcal C_\mu^{[1]}$ and
$(\mathscr E,\mathscr F)
=(\mathscr E^{[1]},\mathscr D_{\mathrm{upr}}^{[1]})$.
Fix $b>0$ with $\nu(\{|x|=b\})=0$, and set
$K_b=\overline B_b\times\mathfrak S$,
$D_b=B_b\times\mathfrak S$, and $\nu_b=\nu|_{K_b}$.
We construct a conservative Dirichlet form on $L^2(\nu_b)$
whose part form on $D_b$ coincides with that of
$(\mathscr E,\mathscr F)$.

Set
\[
\begin{aligned}
\mathscr F_b^{\mathrm{pre}}
&=\{u|_{K_b}:u\in\mathscr D_\circ^{\mu,[1]}\},\\
\mathscr E_b^{\mathrm{pre}}(u|_{K_b},v|_{K_b})
&=\int_{K_b}\bbD^{[1]}[u,v]\,d\nu,
\qquad u,v\in\mathscr D_\circ^{\mu,[1]}.
\end{aligned}
\]
By locality and $\nu_b(K_b\setminus D_b)=0$,
the form
$(\mathscr E_b^{\mathrm{pre}},\mathscr F_b^{\mathrm{pre}})$
is well defined.
Its closability follows from that of
$(\mathscr E,\mathscr F)$ by tagged-coordinate cutoffs
and exhaustion of $B_b$, as in the cutoff argument
in the proof of \eqref{eq:density:part}. 
Let $(\mathscr E_b,\mathscr F_b)$ denote its closure.
It is a strongly local Dirichlet form by its gradient representation 
and is quasi-regular by restriction of a compact $\mathscr E$-nest and quasi-continuous separating functions.
For $\chi\in C_0^\infty(\mathbb R^d)$
equal to one near $\overline B_b$,
\[
1=\chi|_{K_b}\in\mathscr F_b,
\qquad \mathscr E_b(1,1)=0.
\]
Hence the associated diffusion is conservative.

As in the proof of \eqref{eq:density:part}, 
the products $\varphi u$ with
$\varphi\in C_0^\infty(B_b)$ and $u\in\mathscr D_\circ^{\mu,[1]}$
span a common core for the part forms of $(\mathscr E_b,\mathscr F_b)$
and $(\mathscr E,\mathscr F)$ on $D_b$.
Their energies agree by locality, so the part forms coincide.

Since $x\mapsto |x|$ is bounded on $\overline B_b$
and $1$-Lipschitz, smooth approximation in the
tagged coordinate gives
\[
\rho(x,\xi):=|x|\in\mathscr F_b,
\qquad
2\bbD^{[1]}[\rho,\rho]\le1
\quad \nu_b\text{-a.e.}
\]

We now estimate the exit time of the tagged coordinate.
Passing to a regular representation as in
\cite[Theorem~1.4.3 and proof of Theorem~1.5.2]{ChenFukushima},
we apply the argument of
\cite[Lemma~2.1]{Takeda1989}
to $(\mathscr E_b,\mathscr F_b)$.
Since $2\bbD^{[1]}[\rho,\rho]\le1$
and $\nu_b(K_b)=V_1(b)$, we obtain
\begin{equation}\label{eq:one-tag-gaussian-exit}
 \int_{B_R \times \mathfrak S}
 P_z^{[1]}(\tau_b \le t)\,\nu(d z)
 \le 6 V_1(b) \ell\!\left(\frac{2(b - R)}{3 \sqrt t}\right),
 \qquad 0 < R < b,
\end{equation}
where $\tau_b = \inf\{s < \zeta^{[1]} : |X_s^{[1], 1}| \ge b\}$.
For quasi-every $z\in D_b$, $\tau_b$ is the lifetime of the original
part process by Lemma~\ref{lem:configuration-non-explosion} and hence,
by equality of the part semigroups, has the same law as the exit time
from $D_b$ for the diffusion on $K_b$ started at $z$.

For fixed $R$, choose $r_n \to \infty$ along the liminf in \eqref{eq:gaussian-non-explosion-criterion} and $b_n \in (R + r_n / 2, R + r_n)$ with $\nu(\{|x| = b_n\}) = 0$; only countably many radii are excluded.
Taking $t = T / 9$ in \eqref{eq:one-tag-gaussian-exit} and using $\zeta^{[1]} = \zeta_{\mathrm{tag}}^{[1]}$ yields
\[
 \int_{B_R \times \mathfrak S}
 P_z^{[1]} \left(\zeta^{[1]} \le \frac T9\right)\,\nu(d z)
 \le 6 V_1(R + r_n) \ell \left(\frac{r_n}{\sqrt T}\right) \longrightarrow 0.
\]
By the semigroup property, the one-labeled form is conservative,
so proper association (Lemma~\ref{l:campbell-diffusion}) gives
$P_z^{[1]}(\zeta^{[1]}=\infty)=1$ for quasi-every $z$.
\end{proof}

\begin{rem}
The Gaussian growth scale is classical; see
\cite[Theorem~2.2 and Example~1]{Takeda1989}.

Osada~\cite[Theorem~2.5, (2.20)]{osada2010non-explosion}
assumes that, for some $T>0$ and every $R>0$,
\[
\liminf_{r\to\infty}
V_1(R+r)\,
\ell\left(\frac{r}{\sqrt{(R+r)T}}\right)=0.
\]
Condition~\eqref{eq:gaussian-non-explosion-criterion}
replaces this tail factor by $\ell(r/\sqrt T)$
and permits $V_1(R)=O(e^{cR^2})$ for some $c>0$.
\end{rem}

\begin{prop}[Sharpness of the Gaussian growth scale]
\label{prop:sharpness-non-explosion}
For $p>0$, let $\mu_p$ be the Poisson point process
on $\mathbb R$ with intensity
$\rho_p(x)\,dx=e^{|x|^p}\,dx$.
Then \eqref{eq:gaussian-non-explosion-criterion}
holds if and only if $p\le2$.
The associated one-labeled diffusion is conservative
if and only if $p\le2$.
\end{prop}

\begin{proof}
We have
\[
V_1(R)=2\int_0^R e^{x^p}\,dx
\sim\frac{2}{pR^{p-1}}e^{R^p}.
\]
Since $\ell(s)\sim e^{-s^2/2}/(\sqrt{2\pi}s)$
as $s\to\infty$,
\eqref{eq:gaussian-non-explosion-criterion} holds
for $p<2$ with any $T>0$ and for $p=2$ with
$0<T<1/2$, but fails for $p>2$.

By the Mecke formula,
\[
\mathcal C_{\mu_p}^{[1]}(dx,d\xi)
=\rho_p(x)\,dx\,\mu_p(d\xi).
\]
Since $\rho_p\in W_{\mathrm{loc}}^{1,1}(\mathbb R)$,
$\rho_p'/\rho_p
=p\,\operatorname{sgn}(x)|x|^{p-1}$
is a logarithmic derivative in
$L_{\mathrm{loc}}^1(\mathcal C_{\mu_p}^{[1]})$.
The Dirichlet form
$(\mathscr E^{[1]}, \mathscr D_{\mathrm{upr}}^{[1]})$
is the tensor sum of the upper unlabeled 
form and the closure
in $L^2(\mathbb R,\rho_p\,dx)$ of
\[
\mathcal E_p^{\mathrm{tag}}(u,v)
=\frac12\int_{\mathbb R}u'(x)v'(x)\rho_p(x)\,dx,
\qquad u,v\in C_0^\infty(\mathbb R).
\]
By Theorem~\ref{Gibbs:l:5}(2),
the one-labeled diffusion is conservative
if and only if the diffusion associated with
$\mathcal E_p^{\mathrm{tag}}$ is.
For $p\le2$, Lemma~\ref{lem:non-explosion-criterion}
applies, whereas for $p>2$ the diffusion associated
with $\mathcal E_p^{\mathrm{tag}}$ is explosive;
see \cite[Example~1]{Takeda1989}. 
\end{proof}

\section{Applications to Sine\texorpdfstring{$_\beta$}{-beta} and Airy\texorpdfstring{$_\beta$}{-beta} point processes}\label{s:sine-and-airy}
In this section, we prove Theorems~\ref{l:ld:sine}
and~\ref{l:ld:airy} and
Proposition~\ref{prop:sine-airy-sharp-integrability}.

We first prove a general stability result for logarithmic derivatives (Lemma~\ref{lem:ld-stability-lp}).
We use finite-ensemble approximations to obtain the logarithmic derivatives of Sine$_\beta$ and Airy$_\beta$,
and growth bounds on $V_1(R)$ to verify one-tag non-explosion.
Finally, we determine the sharp local $L^p$-integrability range of their logarithmic derivatives.

\subsection{Stability of logarithmic derivatives}
\label{ss:ld-stability}
\begin{lem}
\label{lem:ld-stability-lp}
Let $\mu^N$ and $\mu$ be point processes on $\mathbb R^d$.
Let $\mathcal C_N^{[1]}$ and $\mathcal C^{[1]}$ be the first Campbell measures of  ${\mu^N}$ and $\mu$, respectively. 
Assume that each $\mu^N$ admits a logarithmic derivative $\mathfrak d^N$ and that, for every $\chi \in C_0^\infty(\mathbb R^d)$ with $\chi \ge 0$, \begin{equation}\label{eq:ld-stability-campbell-convergence} \chi\,\mathcal C_N^{[1]} \Longrightarrow \chi\,\mathcal C^{[1]} \quad\text{weakly on }\mathbb R^d \times \mathfrak S . 
\end{equation}
Suppose that, for each $R \in \mathbb N$, there exists $p_R > 1$ such that \begin{equation}\label{eq:ld-stability-uniform-lp} \sup_N \int_{B_R \times \mathfrak S} |\mathfrak d^N|^{p_R}\,d \mathcal C_N^{[1]} < \infty. \end{equation}
Then $\mu$ admits a logarithmic derivative $\mathfrak d$ satisfying, for every $R \in \mathbb N$, \begin{equation}\label{eq:ld-stability-liminf} \int_{B_R \times \mathfrak S} |\mathfrak d|^{p_R}\,d \mathcal C^{[1]} \le \liminf_{N \to \infty} \int_{B_R \times \mathfrak S} |\mathfrak d^N|^{p_R}\,d \mathcal C_N^{[1]}. \end{equation}
In particular, if $p_R = p > 1$ for all $R$, then $\mathfrak d \in
L_{\mathrm{loc}}^p
\bigl(\mathcal C^{[1]}\bigr)^d.$
Moreover, for every bounded continuous
$F:\mathbb R^d\times\mathfrak S\to\mathbb R^d$
with compact support in $x$,
\begin{equation}\label{eq:ld-stability-score-convergence}
\lim_{N\to\infty}
\int_{\mathbb R^d\times\mathfrak S} F\cdot\mathfrak d^N\,d\mathcal C_N^{[1]}
=
\int_{\mathbb R^d\times\mathfrak S} F\cdot\mathfrak d\,d\mathcal C^{[1]}.
\end{equation}
Any two locally integrable functions satisfying
\eqref{eq:ld-stability-score-convergence} agree
$\mathcal C^{[1]}$-a.e. 
\end{lem}

\begin{proof}
Fix $R\in\mathbb N$, and set $p=p_R$ and $q=p/(p-1)$.
Let $\mathcal A$ be the linear span of
$\xi\mapsto e^{-\langle h,\xi\rangle}$,
where $0\le h\in C_0^\infty(\mathbb R^d)$.
For $F\in(C_0^\infty(B_R)\otimes\mathcal A)^d$,
both $\operatorname{div}_x F$ and $|F|^q$
are bounded continuous functions with compact support in $x$.
Hence \eqref{eq:ld-stability-campbell-convergence} yields
\begin{equation}\label{eq:ld-stability-test-convergence}
\begin{aligned}
\lim_{N \to \infty}
\int_{B_R\times\mathfrak S}
\operatorname{div}_x F\,d\mathcal C_N^{[1]}
&=
\int_{B_R\times\mathfrak S}
\operatorname{div}_x F\,d\mathcal C^{[1]},
\\
\lim_{N \to \infty}
\int_{B_R\times\mathfrak S}
|F|^q\,d\mathcal C_N^{[1]}
&=
\int_{B_R\times\mathfrak S}
|F|^q\,d\mathcal C^{[1]}.
\end{aligned}
\end{equation}
By \eqref{:dfn:2:2} and H\"older's inequality,
\begin{align}\label{eq:ld-stability-holder}
\left|
\int_{B_R\times\mathfrak S}
\operatorname{div}_x F\,d\mathcal C_N^{[1]}
\right|
& \le
\left(
\int_{B_R \times \mathfrak S}
|\mathfrak d^N|^p\,d \mathcal{C}^{[1]}_N
\right)^{1 / p}
\left(
\int_{B_R\times\mathfrak S}
|F|^q\,d\mathcal C_N^{[1]}
\right)^{1/q}.
\end{align}
Set
\[
M_R
=
\liminf_{N \to \infty}
\int_{B_R \times \mathfrak S}
|\mathfrak d^N|^p\,d \mathcal C_N^{[1]}.
\]
Taking the liminf in \eqref{eq:ld-stability-holder} and using \eqref{eq:ld-stability-test-convergence}, we obtain
\begin{equation}\label{eq:ld-stability-dual-bound}
\left|
\int_{B_R\times\mathfrak S}
\operatorname{div}_x F\,d\mathcal C^{[1]}
\right| \le
M_R^{1 / p}
\|F\|_{L^q(B_R \times \mathfrak S, \mathcal{C}^{[1]})^d}.
\end{equation}

Since $\mathcal A$ generates $\mathcal B(\mathfrak S)$,
as noted in Section~\ref{ss:local-functions},
$C_0^\infty(B_R)\otimes\mathcal A$ is dense in
$L^q(B_R\times\mathfrak S,\mathcal C^{[1]})$.
By $L^p$--$L^q$ duality and a monotone-class argument in $\xi$, 
there exists $\mathfrak d_R\in L^p(B_R\times\mathfrak S,\mathcal C^{[1]})^d$ 
such that
\begin{equation}\label{eq:ld-stability-local-ibp}
\int_{B_R\times\mathfrak S}
F\cdot\mathfrak d_R\,d\mathcal C^{[1]}
=
-\int_{B_R\times\mathfrak S}
\operatorname{div}_x F\,d\mathcal C^{[1]},
\qquad
F\in(C_0^\infty(B_R)\otimes\Dob)^d,
\end{equation}
and
\begin{equation}\label{eq:ld-stability-local-bound}
\int_{B_R \times \mathfrak S}
|\mathfrak d_R|^{p}\,d \mathcal{C}^{[1]}
\le M_R.
\end{equation}

If $R < S$, uniqueness in \eqref{eq:ld-stability-local-ibp} gives $\mathfrak d_R = \mathfrak d_S$ $\mathcal C^{[1]}$-a.e.\ on $B_R \times \mathfrak S$.
Hence the $\mathfrak d_R$ define $\mathfrak d$
$\mathcal C^{[1]}$-a.e.\ on $\mathbb R^d\times\mathfrak S$.

Let $F$ be as in \eqref{eq:ld-stability-score-convergence},
and choose $R$ so that its support in $x$ is contained in $B_R$.
Set $q=p_R/(p_R-1)$.
For $G\in(C_0^\infty(B_R)\otimes\mathcal A)^d$, integration by
parts and \eqref{eq:ld-stability-test-convergence} give
\eqref{eq:ld-stability-score-convergence} with $F=G$.
For each such $G$, \eqref{eq:ld-stability-campbell-convergence} gives
\[
\lim_{N\to\infty}
\int |F-G|^q\,d\mathcal C_N^{[1]}
=
\int |F-G|^q\,d\mathcal C^{[1]}.
\]
Approximating $F$ by such $G$ in
$L^q(B_R\times\mathfrak S,\mathcal C^{[1]})^d$ and using
H\"older's inequality with \eqref{eq:ld-stability-uniform-lp}
and \eqref{eq:ld-stability-local-bound} proves
\eqref{eq:ld-stability-score-convergence}.
Uniqueness follows by testing against bounded continuous functions
after localization in $x$.
Equation \eqref{eq:ld-stability-local-bound} gives \eqref{eq:ld-stability-liminf}, and, since $\mathcal C^{[1]}(B_R \times \mathfrak S) < \infty$, also $\mathfrak d \in L_{\mathrm{loc}}^1(\mathcal C^{[1]})^d$. 

For every $f\in C_0^\infty(\mathbb R^d)$ and $h\in\Dob$,
choosing $R$ with $\operatorname{supp}f\subset B_R$
in \eqref{eq:ld-stability-local-ibp} gives
\eqref{:dfn:2:2} with $m=1$.
\end{proof}

\subsection{ISDE solutions for Sine\texorpdfstring{$_\beta$}{-beta} point processes}
\label{ss:sine-beta}
Write $\mu_{\mathrm{sine},\beta}
=\mu_{\mathrm{sine},\beta,1}$.
We prove the unit-intensity case; the general case
follows by spatial rescaling. 

For $\beta>0$ and $N\ge2$, let
$\nu^N(d\boldsymbol\theta)$ be the circular
$\beta$-ensemble on $(-\pi,\pi)^N$,
with density proportional to
$\prod_{1\le i<j\le N}
|e^{\mathrm{i}\theta^i}-e^{\mathrm{i}\theta^j}|^\beta$,
where $\boldsymbol\theta=(\theta^1,\ldots,\theta^N)$ and $\mathrm{i}=\sqrt{-1}$.
Set
\[
a_N=\frac{\pi}{N},\qquad
v_N(x)=1+a_N^2x^2,\qquad
x^i=a_N^{-1}\tan\frac{\theta^i}{2}.
\]
Let $\mu^N$ be the law of
$\sum_{i=1}^N\delta_{x^i}$ under $\nu^N$.
Then the first correlation function of $\mu^N$ is
$\rho^{N,1}(x)=v_N(x)^{-1}$. 
\begin{lem}[Finite-particle approximation]
\label{lem:sine-beta-finite-approximation}
As $N\to\infty$, $\mu^N\Rightarrow\mu_{\mathrm{sine},\beta}$
weakly on $\mathfrak S$ and, for every $0\le\chi\in C_0^\infty(\mathbb R)$,
\begin{equation}\label{eq:sine-beta-campbell-convergence}
\chi\mathcal C_{\mu^N}^{[1]}
\Rightarrow\chi\mathcal C_{\mu_{\mathrm{sine},\beta}}^{[1]}
\quad\text{weakly on }\mathbb R\times\mathfrak S.
\end{equation}
\end{lem}

\begin{proof}
The rescaled angles $u^j=\theta^j/(2a_N)$ converge as a point process
to the unit-intensity Sine$_\beta$ process
(see \cite{KillipStoiciu2009} for the circular ensemble limit
and \cite[Proposition~2.9]{DHLM} for this formulation).
Since the increasing maps $u\mapsto a_N^{-1}\tan(a_Nu)$ converge
locally uniformly to the identity, $\mu^N\Rightarrow\mu_{\mathrm{sine},\beta}$.

Fix a bounded interval $I$ containing $\operatorname{supp}\chi$.
The law of $\xi(I)$ under $\mu^N$ converges weakly to its law under
$\mu_{\mathrm{sine},\beta}$, with convergence of the means
$\int_I v_N(x)^{-1}\,dx\to |I|$.
Hence $\xi(I)$ is uniformly integrable under $(\mu^N)_{N\ge2}$.
For bounded continuous $F$, the sum
$\sum_{x\in\xi}\chi(x)F(x,\xi-\delta_x)$ is continuous in $\xi$
and bounded in absolute value by $\|\chi\|_\infty\|F\|_\infty\,\xi(I)$.
Its expectations therefore converge, proving
\eqref{eq:sine-beta-campbell-convergence}.
\end{proof}

For $N\ge2$, set
\[
t^j=\cot\frac{\theta^{j+1}-\theta^1}{2},
\qquad j=1,\ldots,N-1.
\]
\begin{lem}[Hua--Pickrell moment bound]
\label{lem:sine-beta-hua-pickrell}
$(t^j)_{j=1}^{N-1}$ is independent of $\theta^1$.
Moreover, for every $1<p<1+\beta$,
\begin{equation}\label{eq:sine-beta-hua-pickrell-bound}
M_{\beta,p}
:=
\sup_{N\ge2}
\mathbb E^{\nu^N}
\left[
\left|\frac1{N-1}\sum_{j=1}^{N-1}t^j\right|^p
\right]
<\infty.
\end{equation}
\end{lem}

\begin{proof}
By rotational invariance and a change of variables,
$(t^j)_{j=1}^{N-1}$ has density
\[
\frac1{\widehat Z_{N-1,\beta}}
\prod_{1\le j<k\le N-1}|t^j-t^k|^\beta
\prod_{j=1}^{N-1}
(1+(t^j)^2)^{-1-\beta(N-1)/2},
\]
independently of $\theta^1$.
After ordering the $t^j$ decreasingly,
the resulting vector has law
$\mathfrak m_{N-1,\beta}^{(\beta/2)}$
on $\mathbb W_{N-1}
=\{\bm t\in\mathbb R^{N-1}:
t^1\ge\cdots\ge t^{N-1}\}$;
see \cite[Definition~2.1]{AGS2022}.
Since $p/2<\beta/2+1/2$,
\cite[Proposition~3.11]{AGS2022}, with
$\tau=\beta/2$ and $h=p/2$, gives
\eqref{eq:sine-beta-hua-pickrell-bound}.
\end{proof}

\begin{prop}\label{prop:sine-beta-logarithmic-derivative}
For every $\beta>0$, the Sine$_\beta$ point process
$\mu_{\mathrm{sine},\beta}$ admits a logarithmic derivative
$\mathfrak d_\beta$ satisfying
\[
\mathfrak d_\beta
\in L_{\mathrm{loc}}^p
(\mathcal C_{\mu_{\mathrm{sine},\beta}}^{[1]}),
\qquad 1<p<1+\beta.
\]
For $\mathcal C_{\mu_{\mathrm{sine},\beta}}^{[1]}$-a.e.\ $(x,\xi)$,
\begin{equation}\label{eq:sine-ld-formula}
\mathfrak d_\beta(x,\xi)
=\beta\lim_{r\to\infty}
\sum_{\substack{y\in\xi\\ |x-y|<r}}\frac{1}{x-y}.
\end{equation}
\end{prop}

\begin{proof}
\emph{Existence via a uniform local $L^p$ bound.} 
Fix $1<p<1+\beta$.
The joint density of $(x^i)_{i=1}^N$ under $\nu^N$ is
\[
q_N(\boldsymbol x)
=
\frac1{\widetilde Z_{N,\beta}}
\prod_{1\le i<j\le N}|x^i-x^j|^\beta
\prod_{i=1}^N
v_N(x^i)^{-1-\beta(N-1)/2}.
\]
For $\xi(\mathbb R)=N-1$, set
\begin{equation}\label{eq:sine-beta-finite-score}
\mathfrak d^N(x,\xi)
=
\beta\sum_{y\in\xi}\frac1{x-y}
-\bigl(\beta(N-1)+2\bigr)
\frac{a_N^2x}{v_N(x)}.
\end{equation}

For $1\le i\le N$, put $\xi_i=\sum_{j\ne i}\delta_{x^j}$.
Using $a_Nx^k=\tan(\theta^k/2)$ and
\[
\frac{1+\tan u\tan v}{\tan u-\tan v}=\cot(u-v),
\]
we obtain, for $j\ne i$,
\begin{equation}\label{eq:sine-pair-cotangent}
\frac{v_N(x^i)}{x^i-x^j}
=\frac{1+a_N^2x^ix^j}{x^i-x^j}+a_N^2x^i
=a_N\cot\frac{\theta^i-\theta^j}{2}+a_N^2x^i.
\end{equation}
Summing \eqref{eq:sine-pair-cotangent} over $j\ne i$ and using
\eqref{eq:sine-beta-finite-score} gives
\begin{equation}\label{eq:sine-beta-cotangent-score}
\mathfrak d^N(x^i,\xi_i)
=\frac{\beta a_N}{v_N(x^i)}
  \sum_{j\ne i}\cot\frac{\theta^i-\theta^j}{2}
 -\frac{2a_N^2x^i}{v_N(x^i)}.
\end{equation}
For $i=1$, the cotangent sum equals $-\sum_{j=1}^{N-1}t^j$.
By \eqref{eq:sine-beta-cotangent-score}
and Lemma~\ref{lem:sine-beta-hua-pickrell},
using $v_N\ge1$, $a_N(N-1)\le\pi$,
and $2a_N^2|x|/v_N(x)\le a_N$, we obtain
\[
\mathbb E^{\nu^N}\!\left[
|\mathfrak d^N(x^1,\xi_1)|^p
\,\middle|\,x^1=x
\right]
\le
2^{p-1}\bigl((\beta\pi)^pM_{\beta,p}+a_N^p\bigr)
\le C_{\beta,p}.
\]
Hence, by exchangeability and $\rho^{N,1}\le1$,
for every bounded interval $I$,
\begin{equation}\label{eq:sine-beta-uniform-score-bound}
\begin{aligned}
\int_{I\times\mathfrak S}
|\mathfrak d^N|^p\,d\mathcal C_{\mu^N}^{[1]}
&=
N\mathbb E^{\nu^N}\!\left[
\mathbf1_I(x^1)|\mathfrak d^N(x^1,\xi_1)|^p
\right]\\
&\le C_{\beta,p}\int_I\rho^{N,1}(x)\,dx
\le C_{\beta,p}\lvert I\rvert.
\end{aligned}
\end{equation}
By the local absolute continuity of $q_N$ in $x^1$ and
\eqref{eq:sine-beta-uniform-score-bound}, integration by parts in $x^1$
identifies $\mathfrak d^N$ as the logarithmic derivative of $\mu^N$.
By \eqref{eq:sine-beta-campbell-convergence} and
\eqref{eq:sine-beta-uniform-score-bound},
Lemma~\ref{lem:ld-stability-lp} gives a logarithmic derivative
$\mathfrak d_\beta$ with the stated local integrability.

\smallskip
\noindent\emph{Identification of the logarithmic derivative.}
For a holomorphic function $P$ with a simple zero $u$,
write $P(z)=(z-u)Q(z)$. 
Then $P''(u)/(2P'(u))=Q'(u)/Q(u)$.
We use this identity to compute the limit
\[
\lim_{N\to\infty}\int_{\mathbb R\times\mathfrak S} F\,\mathfrak d^N\,d\mathcal C_{\mu^N}^{[1]}
\]
for the test functions $F$ in \eqref{eq:ld-stability-score-convergence}
and thereby identify $\mathfrak d_\beta$.

Put $u^j=\theta^j/(2a_N)$ and $\eta_N=\sum_{j=1}^N\delta_{x^j}$.
Then
\[
P_N(z):=\prod_{j=1}^N\frac{\sin(a_N(z-u^j))}{\sin(-a_Nu^j)},
\qquad
\frac{P_N''(u^i)}{2P_N'(u^i)}
=a_N\sum_{j\ne i}\cot\frac{\theta^i-\theta^j}{2}.
\]
Hence \eqref{eq:sine-beta-cotangent-score} gives
\begin{equation}\label{eq:sine-score-at-zero}
\mathfrak d^N(x^i,\eta_N-\delta_{x^i})
=
\frac{\beta}{v_N(x^i)}\frac{P_N''(u^i)}{2P_N'(u^i)}
-\frac{2a_N^2x^i}{v_N(x^i)}.
\end{equation}

Let $\eta$ be a Sine$_\beta$ point process of unit intensity and set
\[
P(z)=\lim_{r\to\infty}
\prod_{\substack{y\in\eta\\ |y|<r}}(1-z/y).
\]
By \cite[Proposition~3.3]{NajnudelNikeghbali}, 
the partial products converge locally uniformly almost surely. The zeros of $P$ are precisely the points of $\eta$, each with multiplicity one. 
For $x\in\eta$ and $r>|x|$, remove the factor $1-z/x$ from the
partial product. 
Taking its logarithmic derivative at $x$ and
letting $r\to\infty$ gives
\begin{equation}\label{eq:sine-origin-cutoff}
\frac{P''(x)}{2P'(x)}
=
\lim_{r\to\infty}
\sum_{\substack{y\in\eta,\ y\ne x\\ |y|<r}}\frac{1}{x-y}.
\end{equation}

Our $P_N$ is $e^{-\mathrm i\pi z}$ times the normalized characteristic polynomial in that paper. 
Applying Skorokhod's representation theorem 
to the convergence in law established in Propositions~6.1 and~6.3,
we may assume that $P_N\to P$ locally uniformly almost surely.

The zeros of $P_N$ are $u^j+kN$ for $1\le j\le N$ and $k\in\mathbb Z$.
Those in $(-N/2,N/2)$ are $u^1,\ldots,u^N$, and
\[
\eta_N=\sum_{j=1}^N\delta_{x^j}
      =\sum_{j=1}^N\delta_{a_N^{-1}\tan(a_Nu^j)}.
\]
On each bounded interval whose endpoints are not zeros of $P$,
Rouch\'e's theorem implies that $P_N$ and $P$ have the same number
of zeros for all sufficiently large $N$.
Within that interval, the $j$th zero of $P_N$ from the left
converges to the $j$th zero of $P$.
Since the coordinate map and its inverse converge locally uniformly to the identity, 
$\eta_N\to\eta$ vaguely almost surely.

Write $s_N(x)=\mathfrak d^N(x,\eta_N-\delta_x)$ for $x\in\eta_N$
and $s(x)=\beta P''(x)/(2P'(x))$ for $x\in\eta$.
For zeros $u_N$ of $P_N$ converging to $x\in\eta$,
set $x_N=a_N^{-1}\tan(a_Nu_N)$. Then
\begin{equation}\label{eq:sine-convergence-at-zeros}
\eta_N-\delta_{x_N}\longrightarrow\eta-\delta_x
\quad\text{vaguely},\qquad
s_N(x_N)\longrightarrow s(x).
\end{equation}
The second convergence follows from \eqref{eq:sine-score-at-zero}
and local uniform convergence of the derivatives.

Let $F:\mathbb R\times\mathfrak S\to\mathbb R$ be bounded and
continuous with compact support in $x$.
Choose a bounded interval $I$ whose interior contains this support.
Since $\eta$ has unit intensity, $\eta(\partial I)=0$ almost surely.
For $M>0$, define the truncation $T_M:\mathbb R\to[-M,M]$ by
$T_M(t)=\max\{-M,\min\{t,M\}\}$.
By \eqref{eq:sine-convergence-at-zeros} and the continuity of $F$
and $T_M$, we have almost surely
\begin{equation}\label{eq:sine-truncated-score-convergence}
\sum_{x\in\eta_N\cap I} F(x,\eta_N-\delta_x)T_M(s_N(x))
\longrightarrow
\sum_{x\in\eta\cap I} F(x,\eta-\delta_x)T_M(s(x)).
\end{equation}
The left-hand side is bounded in absolute value by
$\eta_N(I)\|F\|_\infty M$. By the proof of
Lemma~\ref{lem:sine-beta-finite-approximation},
$\{\eta_N(I)\}_{N\ge2}$ is uniformly integrable, 
so \eqref{eq:sine-truncated-score-convergence} also holds in $L^1$.

By \eqref{eq:sine-convergence-at-zeros}, Fatou's lemma, and
\eqref{eq:sine-beta-uniform-score-bound},
\begin{equation}\label{eq:sine-limit-score-moment}
\mathbb E\sum_{x\in\eta\cap I}|s(x)|^p
\le \liminf_{N\to\infty}
\int_{I\times\mathfrak S}|\mathfrak d^N|^p\,
d\mathcal C_{\mu^N}^{[1]}<\infty.
\end{equation}
By $|t-T_M(t)|\le M^{1-p}|t|^p$, \eqref{Campbell:formula} with
$m=1$, and \eqref{eq:sine-beta-uniform-score-bound},
\begin{equation}\label{eq:sine-finite-truncation-error}
\begin{aligned}
&\mathbb E\sum_{x\in\eta_N\cap I}
 |F(x,\eta_N-\delta_x)|\,|s_N(x)-T_M(s_N(x))|\\
&\qquad\le \|F\|_\infty M^{1-p}
 \int_{I\times\mathfrak S}|\mathfrak d^N|^p\,
 d\mathcal C_{\mu^N}^{[1]}
 \le C_{\beta,p}|I|\|F\|_\infty M^{1-p}.
\end{aligned}
\end{equation}
By \eqref{eq:sine-limit-score-moment} and
\eqref{eq:sine-finite-truncation-error}, 
we may let $M\to\infty$ after taking expectations in \eqref{eq:sine-truncated-score-convergence}. 
Writing $P_\eta$ for the product associated with $\eta$ and applying \eqref{Campbell:formula} with $m=1$, 
we obtain
\begin{equation}\label{eq:sine-campbell-score-limit}
\lim_{N\to\infty}
\int_{\mathbb R\times\mathfrak S} F\,\mathfrak d^N\,d\mathcal C_{\mu^N}^{[1]}
=
\beta\int_{\mathbb R\times\mathfrak S} F(x,\xi)
\frac{P_{\xi+\delta_x}''(x)}{2P_{\xi+\delta_x}'(x)}
\,d\mathcal C_{\mu_{\mathrm{sine},\beta}}^{[1]}(x,\xi).
\end{equation}
Comparing \eqref{eq:sine-campbell-score-limit} with
\eqref{eq:ld-stability-score-convergence} for all such $F$ and applying
\eqref{eq:sine-origin-cutoff} to the configuration $\xi+\delta_x$,
we obtain
\[
\mathfrak d_\beta(x,\xi)
=
\beta\lim_{r\to\infty}
\sum_{\substack{y\in\xi\\ |y|<r}}\frac{1}{x-y}
\qquad
\text{for $\mathcal C_{\mu_{\mathrm{sine},\beta}}^{[1]}$-a.e.\ $(x,\xi)$.}
\]
By stationarity, almost surely the cutoffs $|y|<r$ and $|x-y|<r$
give the same limit for every $x\in\eta$.
This proves \eqref{eq:sine-ld-formula}. Spatial rescaling gives
\eqref{eq:sine-beta-logarithmic-derivative} for every $\rho>0$.
\end{proof}

\begin{rem}
For $\beta = 2$, joint moments of the characteristic polynomial and its derivative for the circular unitary ensemble have been studied since the work of Hughes; see, e.g., \cite{Hughes2001,ConreyRubinsteinSnaith2006,Dehaye2008,Winn2012}.
Forrester \cite{Forrester2022} studied the corresponding joint moments for the circular $\beta$-ensemble. 
The bound \eqref{eq:sine-beta-hua-pickrell-bound} for real exponents follows from \cite[Proposition~3.11]{AGS2022}.
\end{rem}

\begin{proof}[Proof of \tref{l:ld:sine}]
Proposition~\ref{prop:sine-beta-logarithmic-derivative} gives
\eqref{eq:sine-beta-logarithmic-derivative} and
Assumption~\ref{assumption:logderi}.
Hence Lemma~\ref{l:campbell-forms} yields 
\ref{cond:QR}. 
Since $V_1(R)=2\rho R$, Lemma~\ref{lem:non-explosion-criterion}
gives Assumption~\ref{assumption:non-explosion}.
The conclusions follow from Theorems~\ref{Gibbs:l:4}, \ref{Gibbs:l:5} and~\ref{l:weak-sol}. 
\end{proof}

\subsection{ISDE solutions for Airy\texorpdfstring{$_\beta$}{-beta} point processes}\label{ss:airy-beta}
For $N\ge2$, let $(\lambda^i)_{i=1}^N$ denote the particle
positions of the Gaussian $\beta$-ensemble.
Under the soft-edge scaling
$x^i=N^{1/6}(\lambda^i-2\sqrt N)$,
the law of $\bm x_N=(x^1,\ldots,x^N)$ is
\begin{align}\label{eq:airy-finite-joint-density}
\mu_{\mathrm{Airy}, \beta}^N(d \bm x_N)
=
\frac{1}{\mathcal Z_N}
\prod_{1 \le i < j \le N}|x^i - x^j|^\beta
\exp\left\{
- \frac{\beta}{4}
\sum_{i = 1}^N
\left|
2 \sqrt N + \frac{x^i}{N^{1 / 6}}
\right|^2
\right\}
d \bm x_N .
\end{align}
We also use $\mu_{\mathrm{Airy},\beta}^N$ for its image
under $\bm x_N\mapsto\sum_{i=1}^N\delta_{x^i}$.

For $N\ge2$ and $R\in\mathbb N$, set
\[
a_N=N^{1/3},\qquad
I=[-R-2,R+2],\qquad J=[-R-1,R+1].
\]
For $\xi\in\CX$ with $\xi(\mathbb R)=N-1$,
define, for $x\in J$,
\begin{equation}
\begin{aligned}
H_{N,\xi}(x)
&=-\beta\left(a_Nx+\frac{x^2}{4a_N}\right)
+\beta\sum_{y\in\xi\setminus I}\log|x-y|.
\end{aligned}
\end{equation}
For finite $\xi\in\CX$, set
\begin{equation}\label{eq:airy-resolvent-sum}
S_N(\xi)=a_N+\sum_{y\in\xi}\frac{1}{y-\mathrm i}.
\end{equation}
\begin{lem}\label{lem:airy-conditional-force-bound}
For every $N\ge2$ and $R\in\mathbb N$,
\begin{equation}\label{eq:airy-conditional-force-bound}
\|H'_{N,\xi}\|_{L^\infty(J)}+\xi(I)
\le C\bigl(1+|S_N(\xi)|\bigr)
\end{equation}
for all $\xi\in\CX$ with $\xi(\mathbb R)=N-1$,
where $C$ depends only on $\beta$ and $R$.
\end{lem}
\begin{proof}
For $x\in J$, differentiation gives
\[
\begin{aligned}
&|H_{N,\xi}'(x)|+\xi(I)
\\
&\le\beta|S_N(\xi)|
+\xi(I)+\beta\sum_{y\in\xi\cap I}\frac1{|y-\mathrm i|}+\beta\sum_{y\in\xi\setminus I}
\left|\frac1{x-y}+\frac1{y-\mathrm i}\right|
+\frac{\beta|x|}{2a_N}.
\end{aligned}
\]
Since $I$ is bounded and $|y-\mathrm i|^{-1}\le1$,
\[
\begin{aligned}
\xi(I)+\beta\sum_{y\in\xi\cap I}\frac1{|y-\mathrm i|}
\le C\sum_{y\in\xi\cap I}\frac1{1+y^2}.
\end{aligned}
\]
For $x\in J$ and $y\notin I$, we have
$|x-y|^{-1}\le1$ and
\[
\left|\frac1{x-y}+\frac1{y-\mathrm i}\right|
=\frac{|x-\mathrm i|}{|x-y||y-\mathrm i|}
\le\frac{C}{1+y^2}.
\]
Thus, using $a_N\ge1$,
\[
\begin{aligned}
\|H_{N,\xi}'\|_{L^\infty(J)}+\xi(I)
&\le
\beta|S_N(\xi)|
+C_1\sum_{y\in\xi\cap I}\frac1{1+y^2}
+C_2\sum_{y\in\xi\setminus I}
\frac{1}{1+y^2}
+C_3\\
&\le
C_4\left(
1+|S_N(\xi)|
+\sum_{y\in\xi}\frac1{1+y^2}
\right)\\
&\le
C_5\left(1+|S_N(\xi)|\right).
\end{aligned}
\]
The last inequality follows from
$\sum_{y\in\xi}(1+y^2)^{-1}=\operatorname{Im}S_N(\xi)$.
\end{proof}

\begin{prop}\label{prop:airy-logarithmic-derivative}
For every $\beta > 0$, the Airy$_\beta$ point process $\mu_{\mathrm{Airy}, \beta}$ admits a logarithmic derivative $\mathfrak d_{\mathrm{Airy}, \beta}$ satisfying
\[
\mathfrak d_{\mathrm{Airy}, \beta}
\in
L_{\mathrm{loc}}^p
\bigl(\mathcal C_{\mu_{\mathrm{Airy}, \beta}}^{[1]}\bigr),
\qquad 1 < p < 1 + \beta.
\]
For $\mathcal C_{\mu_{\mathrm{Airy},\beta}}^{[1]}$-a.e.\ $(x,\xi)$,
\begin{equation}\label{eq:airy-ld-formula}
\mathfrak d_{\mathrm{Airy},\beta}(x,\xi)
=\beta\lim_{r\to\infty}
\left\{
\sum_{\substack{y\in\xi\\ |y|<r}}\frac{1}{x-y}
-\frac{2\sqrt r}{\pi}
\right\}.
\end{equation}
Moreover,
\[
\mathbb E^{\mu_{\mathrm{Airy}, \beta}}[\xi(B_R)]
=
O(R^2)
\qquad (R \to \infty).
\]
\end{prop}
\begin{proof}
\emph{Resolvent estimates and convergence of the Campbell measures.}
Let $\eta_N=\sum_{i=1}^N\delta_{x^i}$ and set
\[
y^i=2+N^{-2/3}x^i,\qquad
z_N=2+\mathrm iN^{-2/3}.
\]
Then $(y^i)_{i=1}^N$ has the Gaussian
$\beta$-ensemble law with potential
$V(y)=y^2/2$ in \cite{BMP2022}.

By \eqref{eq:airy-resolvent-sum},
\[
\frac1N\sum_{i=1}^N\frac1{y^i-z_N}
=\frac{S_N(\eta_N)}{a_N}-1.
\]
Let $m_{\mathrm{sc}}$ be the Stieltjes transform
of the semicircle law with kernel $(y-z)^{-1}$.
Since $N\operatorname{Im}z_N=a_N$ and
$a_N(m_{\mathrm{sc}}(z_N)+1)=O(1)$,
\cite[Theorem~1.1 and Remark~1.3]{BMP2022} give
\begin{equation}\label{eq:airy-moment}
    \sup_N
\|S_N(\eta_N)\|_{L^q(\mu_{\mathrm{Airy},\beta}^N)}
\le C_\beta\sqrt q,
\qquad q\ge2.
\end{equation}
Consequently,
\begin{equation}\label{eq:airy-resolvent-exponential}
\sup_N\mathbb E^{\mu_{\mathrm{Airy},\beta}^N}
\left[e^{t|S_N(\eta_N)|}\right]<\infty
\qquad\text{for every }t>0.
\end{equation}
Since
$\operatorname{Im}S_N(\eta_N)
=\sum_{i=1}^N(1+(x^i)^2)^{-1}$,
\begin{equation}\label{eq:airy-count-resolvent}
\eta_N([-R,R])
\le (1+R^2)\operatorname{Im}S_N(\eta_N),
\qquad R>0.
\end{equation}

The convergence of the ordered soft-edge particles
in \cite[Theorem~1.1 and Proposition~3.5]{RRV2011}
yields
\begin{equation}\label{eq:airy-configuration-convergence}
\mu_{\mathrm{Airy},\beta}^N
\Rightarrow\mu_{\mathrm{Airy},\beta}.
\end{equation}
This weak convergence, together with
\eqref{eq:airy-count-resolvent} and
\eqref{eq:airy-moment} with $q=2$, yields
\[
\begin{aligned}
\mathbb E^{\mu_{\mathrm{Airy},\beta}}[\xi(B_R)]
\le \liminf_{N\to\infty}
\mathbb E^{\mu_{\mathrm{Airy},\beta}^N}
[\eta_N(B_R)]\le C(1+R^2).
\end{aligned}
\]
Let $\mathcal C_N^{[1]}$ be the first Campbell measure of $\mu_{\mathrm{Airy},\beta}^N$.
Local particle numbers are uniformly integrable by
\eqref{eq:airy-count-resolvent} and \eqref{eq:airy-moment} with $q=2$,
so \eqref{eq:airy-configuration-convergence} gives
\begin{equation}\label{eq:airy-campbell-convergence}
\chi\,\mathcal C_N^{[1]}
\Rightarrow
\chi\,\mathcal C_{\mu_{\mathrm{Airy},\beta}}^{[1]},
\qquad
0\le\chi\in C_0^\infty(\mathbb R).
\end{equation}

\smallskip
\noindent\emph{Existence via a uniform local $L^p$ bound.} 
Fix $1<p<1+\beta$ and $R\in\mathbb N$. 
Since the coordinate density of
$\mu_{\mathrm{Airy},\beta}^N$
belongs to $W^{1,1}(\mathbb R^N)$,
integration by parts gives the logarithmic derivative
\begin{equation}\label{eq:airy-finite-logarithmic-derivative}
\mathfrak d^N(x,\xi)
=
\beta\left\{
\sum_{y\in\xi}\frac1{x-y}
-a_N-\frac{x}{2a_N}
\right\}.
\end{equation}
For $x\in J$,
\begin{equation}\label{eq:airy-finite-score-decomposition}
\mathfrak d^N(x,\xi)
=H_{N,\xi}'(x)+\beta\sum_{y\in\xi\cap I}\frac1{x-y}.
\end{equation}

Set $K=[-R,R]$, $m=\xi(I)$, and
\[
w_\xi(x)=\prod_{y\in\xi\cap I}|x-y|^\beta,
\qquad x\in J.
\]
Disintegrate $\mathcal C_N^{[1]}$ as
\[
\mathcal C_N^{[1]}(dx,d\xi)
=q_N(x\mid\xi)\,dx\,\mathcal C_N^{[1]}(\mathbb R,d\xi).
\]
By \eqref{eq:airy-finite-joint-density}, 
$
q_N(x\mid\xi)
=c_{N,\xi}e^{H_{N,\xi}(x)}w_\xi(x)
$
for a.e. $x\in J$.
Since $K\subset J$, 
\begin{equation}\label{eq:airy-conditional-density-ratio}
\begin{aligned}
\int_K|\mathfrak d^N(x,\xi)|^p q_N(x\mid\xi)\,dx
=
\frac{
\int_K|\mathfrak d^N(x,\xi)|^p
e^{H_{N,\xi}(x)}w_\xi(x)\,dx
}{
\int_J e^{H_{N,\xi}(x)}w_\xi(x)\,dx
}
\int_J q_N(x\mid\xi)\,dx.
\end{aligned}
\end{equation}

For $x\in K$,
\begin{equation}\label{eq:airy-weight-bounds}
w_\xi(x)\le C^m,\qquad
|x-y|^{-p}w_\xi(x)
\le C^m|x-y|^{\beta-p}
\quad (y\in\xi\cap I).
\end{equation}
Since $p<1+\beta$,
\begin{equation}\label{eq:airy-integral-bounds}
\sup_{y\in I}\int_K|x-y|^{\beta-p}\,dx<\infty,
\qquad
\inf_{y\in I}\int_J\log|x-y|\,dx>-\infty.
\end{equation}
By \eqref{eq:airy-finite-score-decomposition},
\eqref{eq:airy-weight-bounds},
\eqref{eq:airy-integral-bounds},
and H\"older's inequality, we obtain
\begin{equation}\label{eq:airy-conditional-numerator}
\begin{aligned}
&\int_K|\mathfrak d^N(x,\xi)|^p
e^{H_{N,\xi}(x)}w_\xi(x)\,dx\\
&\le
C_1e^{\sup_J H_{N,\xi}}
\left(
\|H'_{N,\xi}\|_{L^\infty(J)}^p
\int_K w_\xi(x)\,dx
+
m^{p-1}\sum_{y\in\xi\cap I}
\int_K |x-y|^{-p}w_\xi(x)\,dx
\right)\\
&\le
C_2e^{\sup_J H_{N,\xi}+C_3m}
\left(\|H'_{N,\xi}\|_{L^\infty(J)}^p+m^p\right).
\end{aligned}
\end{equation}
By Jensen's inequality and \eqref{eq:airy-integral-bounds},
\begin{equation}\label{eq:airy-conditional-denominator}
\begin{aligned}
\int_J e^{H_{N,\xi}(x)}w_\xi(x)\,dx
&\ge |J|\exp\left\{
\inf_J H_{N,\xi}
+\frac{\beta}{|J|}
\sum_{y\in\xi\cap I}\int_J\log|x-y|\,dx
\right\}\\
&\ge |J|e^{\inf_J H_{N,\xi}-Cm}.
\end{aligned}
\end{equation}
Let $D_{N,\xi}=\sup_J H_{N,\xi}-\inf_J H_{N,\xi}.$
By \eqref{eq:airy-conditional-density-ratio},
\eqref{eq:airy-conditional-numerator}, and
\eqref{eq:airy-conditional-denominator},
\[
\int_K|\mathfrak d^N(x,\xi)|^p q_N(x\mid\xi)\,dx
\le
C_1e^{D_{N,\xi}+C_2m}
\left(\|H'_{N,\xi}\|_{L^\infty(J)}^p+m^p\right)
\int_J q_N(x\mid\xi)\,dx.
\]
Since
$D_{N,\xi}
\le |J|\|H'_{N,\xi}\|_{L^\infty(J)}$,
Lemma~\ref{lem:airy-conditional-force-bound} gives
\begin{equation}\label{eq:airy-conditional-lp-comparison}
\int_K|\mathfrak d^N(x,\xi)|^p q_N(x\mid\xi)\,dx
\le
C_1e^{C_2|S_N(\xi)|}
\int_J q_N(x\mid\xi)\,dx.
\end{equation}

Integrating \eqref{eq:airy-conditional-lp-comparison} against
$\mathcal C_N^{[1]}(\mathbb R,d\xi)$ and applying \eqref{Campbell:formula}, we obtain
\[
\int_{K\times\mathfrak S}|\mathfrak d^N|^p\,d\mathcal C_N^{[1]}
\le C_1\mathbb E^{\mu_{\mathrm{Airy},\beta}^N}
\left[\sum_{x\in\eta_N\cap J}e^{C_2|S_N(\eta_N-\delta_x)|}\right].
\]
Using $|S_N(\eta_N-\delta_x)|\le 1+|S_N(\eta_N)|$ in each summand
gives the first inequality in \eqref{eq:airy-uniform-local-lp}.
The second follows from H\"older's inequality,
\eqref{eq:airy-resolvent-exponential},
and \eqref{eq:airy-count-resolvent}:
\begin{equation}\label{eq:airy-uniform-local-lp}
\int_{K\times\mathfrak S}
|\mathfrak d^N|^p\,d\mathcal C_N^{[1]}
\le
C_1\mathbb E^{\mu_{\mathrm{Airy},\beta}^N}
\left[
\eta_N(J)e^{C_2|S_N(\eta_N)|}
\right]\le C_3.
\end{equation}
Lemma~\ref{lem:ld-stability-lp}, applied with $p_R=p$
to \eqref{eq:airy-campbell-convergence}
and \eqref{eq:airy-uniform-local-lp}, gives a logarithmic
derivative $\mathfrak d_{\mathrm{Airy},\beta}$ with the stated
local integrability.

\smallskip
\noindent\emph{Identification of the logarithmic derivative.}
For the test functions $F$ in \eqref{eq:ld-stability-score-convergence},
we compute
\[
\lim_{N\to\infty}
\int_{\mathbb R\times\mathfrak S}
F\,\mathfrak d^N\,d\mathcal C_N^{[1]}.
\]
Fix $x\in\eta_N$. Then
\[
P_N(z):=e^{-a_Nz}\prod_{y\in\eta_N}(1-z/y),
\qquad
\frac{P_N''(x)}{2P_N'(x)}
=\sum_{\substack{y\in\eta_N\\ y\ne x}}\frac{1}{x-y}-a_N.
\]
Hence \eqref{eq:airy-finite-logarithmic-derivative} gives
\begin{equation}\label{eq:airy-score-at-zero}
\mathfrak d^N(x,\eta_N-\delta_x)
=\beta\left\{\frac{P_N''(x)}{2P_N'(x)}-\frac{x}{2a_N}\right\}.
\end{equation}

In \cite[Section~6.4]{NajnudelNikeghbali}, the soft-edge points
are $x^i/(2\pi)$. Taking $s=z/(2\pi)$ and $A=r/(2\pi)$ in the
last display before Remark~6.7, we obtain from Theorem~1.3
of that paper that $P_N$ converges in law, in the topology of
locally uniform convergence, to
\[
P(z)=\lim_{r\to\infty}
e^{-2\sqrt r\,z/\pi}
\prod_{\substack{y\in\eta\\ |y|<r}}(1-z/y),
\qquad \eta\sim\mu_{\mathrm{Airy},\beta}.
\]
Since $\eta$ is almost surely bounded above, for all sufficiently
large $r$ the cutoff $y\ge-r$ in that reference can differ from
$|y|<r$ only at $y=-r$. The corresponding factor $1+z/r$ tends
locally uniformly to $1$. 
By \cite[Proposition~3.3]{NajnudelNikeghbali}, the compensated
products converge locally uniformly almost surely. Since $\eta$
is simple, the zeros of $P$ are precisely the points of $\eta$,
each with multiplicity one.
For $x\in\eta$ and $r>|x|$, take the logarithmic derivative at $x$
of the compensated partial product with the factor $1-z/x$ removed.
Letting $r\to\infty$ gives
\begin{equation}\label{eq:airy-origin-cutoff}
\frac{P''(x)}{2P'(x)}
=
\lim_{r\to\infty}
\left\{
\sum_{\substack{y\in\eta,\ y\ne x\\ |y|<r}}\frac{1}{x-y}
-\frac{2\sqrt r}{\pi}
\right\}.
\end{equation}

By Skorokhod's representation theorem, we may assume that
$P_N\to P$ locally uniformly almost surely.
By Rouch\'e's theorem, $\eta_N\to\eta$ vaguely almost surely.
Write $s_N(x)=\mathfrak d^N(x,\eta_N-\delta_x)$ for $x\in\eta_N$
and $s(x)=\beta P''(x)/(2P'(x))$ for $x\in\eta$.
At corresponding zeros $x_N\to x$, we have
\begin{equation}\label{eq:airy-convergence-at-zeros}
\eta_N-\delta_{x_N}\longrightarrow\eta-\delta_x
\quad\text{vaguely},\qquad
s_N(x_N)\longrightarrow s(x).
\end{equation}
The second convergence follows from \eqref{eq:airy-score-at-zero}
and local uniform convergence of the derivatives.

Let $F$ and $T_M$ be as in \eqref{eq:sine-truncated-score-convergence}.
Choose $R$ so that the $x$-support of $F$ lies in the interior
of $K=[-R,R]$.
By \eqref{eq:airy-convergence-at-zeros} and the continuity of $F$
and $T_M$, we have almost surely
\begin{equation}\label{eq:airy-truncated-score-convergence}
\sum_{x\in\eta_N\cap K} F(x,\eta_N-\delta_x)T_M(s_N(x))
\longrightarrow
\sum_{x\in\eta\cap K} F(x,\eta-\delta_x)T_M(s(x)).
\end{equation}
The left-hand side is bounded in absolute value by
$\eta_N(K)\|F\|_\infty M$.
By \eqref{eq:airy-moment} with $q=2$ and \eqref{eq:airy-count-resolvent},
$\{\eta_N(K)\}_{N\ge2}$ is uniformly integrable, so
\eqref{eq:airy-truncated-score-convergence} also holds in $L^1$.

By \eqref{eq:airy-uniform-local-lp} and Fatou's lemma, the $L^1$
truncation errors are $O(M^{1-p})$ for the limit sum and uniformly
in $N$ for the finite sums. We may therefore let $M\to\infty$ after
taking expectations in \eqref{eq:airy-truncated-score-convergence}.
Writing $P_\eta$ for the compensated product associated with $\eta$
and applying \eqref{Campbell:formula} with $m=1$, we obtain
\begin{equation}\label{eq:airy-campbell-score-limit}
\lim_{N\to\infty}
\int_{\mathbb R\times\mathfrak S}
F\,\mathfrak d^N\,d\mathcal C_N^{[1]}
=
\beta\int_{\mathbb R\times\mathfrak S}
F(x,\xi)\frac{P_{\xi+\delta_x}''(x)}{2P_{\xi+\delta_x}'(x)}
\,d\mathcal C_{\mu_{\mathrm{Airy},\beta}}^{[1]}(x,\xi).
\end{equation}
Comparing \eqref{eq:airy-campbell-score-limit} with
\eqref{eq:ld-stability-score-convergence} for all such $F$ and applying
\eqref{eq:airy-origin-cutoff} to $\xi+\delta_x$, we obtain
\eqref{eq:airy-ld-formula}.
\end{proof}

\begin{proof}[Proof of \tref{l:ld:airy}]
Proposition~\ref{prop:airy-logarithmic-derivative} gives
\eqref{eq:airy-logarithmic-derivative},
Assumption~\ref{assumption:logderi}, and the bound $V_1(R)=O(R^2)$.
Hence Lemmas~\ref{l:campbell-forms}
and~\ref{lem:non-explosion-criterion}
yield \ref{cond:QR} and
Assumption~\ref{assumption:non-explosion},
respectively.
The conclusions follow from
Theorems~\ref{Gibbs:l:4}, \ref{Gibbs:l:5}
and~\ref{l:weak-sol}.
\end{proof}

\subsection{Sharp integrability of the logarithmic derivative}\label{ss:sharp-integrability}
We prove the necessity of $p<1+\beta$ by a one-dimensional
Sobolev argument near a collision diagonal, using two-sided
Vandermonde bounds for conditional Sine$_\beta$ densities
and normalized Airy$_\beta$ Janossy densities.

\begin{lem}[Non-integrability at the critical exponent]
\label{lem:log-derivative-critical-exponent}
Assume $d=1$ and Assumption~\ref{assumption:logderi}.
Let $\beta>0$, $R\in\mathbb N$, $0<r<R$, and
$m\ge2$ be an integer such that $\mu(\mathfrak S_R^m)>0$.
Set
\[
\Delta_m(\bm x_m)
=
\prod_{1\le i<j\le m}(x^i-x^j).
\]
Suppose that, for some $0<c\le C<\infty$,
\begin{equation}\label{eq:janossy-vandermonde-comparison}
c|\Delta_m(\bm x_m)|^\beta
\le \mathfrak m_R^{[m]}(\bm x_m)
\le C|\Delta_m(\bm x_m)|^\beta
\quad\text{for a.e. }\bm x_m\in B_r^m.
\end{equation}
Then
\begin{equation}\label{eq:sharp-integrability}
\mathfrak d_\mu^{[1]}
\notin L_{\mathrm{loc}}^p(\mathcal C_\mu^{[1]})
\qquad\text{for every }p\ge1+\beta.
\end{equation}
The conclusion also holds if
\eqref{eq:janossy-vandermonde-comparison}
holds with $\mathfrak m_{R,\xi}^{[m]}$ in place of
$\mathfrak m_R^{[m]}$ for a set of positive
$\mu_R^{m,c}$-measure, allowing $c$ and $C$
to depend on $\xi$.
\end{lem}
\begin{proof}
Set $q=1+\beta$ and suppose that
$\mathfrak d_\mu^{[1]}
\in L_{\mathrm{loc}}^q(\mathcal C_\mu^{[1]})$.
In the first case, set $\mathfrak m=\mathfrak m_R^{[m]}$.
In the second, choose $\xi$ such that
the conditional version of
\eqref{eq:janossy-vandermonde-comparison} holds
and \eqref{eq:density-sobolev-p} applies,
and set $\mathfrak m=\mathfrak m_{R,\xi}^{[m]}$.

By the Sobolev regularity of $\mathfrak m^{1/q}$
and Fubini's theorem, choose pairwise distinct
$x^2,\ldots,x^m\in B_r$ and set, for $t$ near $0$,
\[
u(t)=\mathfrak m(x^2+t,x^2,\ldots,x^m)^{1/q}.
\]
Then, for sufficiently small $\varepsilon>0$,
$u\in W^{1,q}(-\varepsilon,\varepsilon)$.
Since $|\Delta_m(x^2+t,x^2,\ldots,x^m)|\asymp |t|$ as $t\to0$,
the upper bound in \eqref{eq:janossy-vandermonde-comparison}
gives $u(0)=0$.
Since $q-1=\beta$, the lower bound in
\eqref{eq:janossy-vandermonde-comparison}
and H\"older's inequality give, 
for some $c_0>0$ and all sufficiently small $t>0$,
\[
0<c_0
\le\frac{|u(t)|^q}{t^\beta}
\le\int_0^t|u'(s)|^q\,ds
\longrightarrow0
\qquad(t\downarrow0),
\]
a contradiction.
Hence \eqref{eq:sharp-integrability} holds for $p=q=1+\beta$,
and also for $p>q$ by the local finiteness of $\mathcal C_\mu^{[1]}$.
\end{proof}

\begin{proof}[Proof of Proposition~\ref{prop:sine-airy-sharp-integrability}]
For Sine$_\beta$, it suffices to consider unit intensity
by spatial rescaling.
Sufficiency follows from
Propositions~\ref{prop:sine-beta-logarithmic-derivative}
and~\ref{prop:airy-logarithmic-derivative}.
For necessity, choose $R \in \mathbb N$, $0 < r < R$, and $m \ge 2$ such that $\mu(\xi(B_R) = m) > 0$ and $\mu(\xi(\partial B_R) = 0) = 1$.
By Lemma~\ref{lem:log-derivative-critical-exponent},
it suffices to verify \eqref{eq:janossy-vandermonde-comparison}
or its conditional-density version.

\smallskip
\noindent \emph{Sine.} By \cite[Theorem~1.1]{DHLM},
for $\mu_R^{m,c}$-a.e.\ $\xi$,
\[
\mathfrak m_{R,\xi}^{[m]}(\bm x_m)
\propto |\Delta_m(\bm x_m)|^\beta
\prod_{i=1}^m\omega(x^i\mid\xi),
\]
where $\omega(\cdot\mid\xi)$ is the positive
exterior-interaction factor in \cite{DHLM}.
By the uniform convergence in \cite[Lemma~2.3]{DHLM},
$\omega(\cdot\mid\xi)$ is continuous on
$\overline{B_r}\subset B_R$.
Hence \eqref{eq:janossy-vandermonde-comparison}
holds with $\mathfrak m_{R,\xi}^{[m]}$
in place of $\mathfrak m_R^{[m]}$,
with constants depending on $\xi$.

\smallskip
\noindent \emph{Airy.} 
Throughout this argument, generic constants $C$ and $C_i$
depend only on $R,r,m,\beta$.
We use $S_N$ from \eqref{eq:airy-resolvent-sum} with $a_N=N^{1/3}$
and write $\eta_N=\sum_{i=1}^N\delta_{x^i}$.

Let $\theta_N =\mu_{\mathrm{Airy},\beta}^N(\xi(B_R)=m)$.
By \eqref{eq:airy-configuration-convergence} and $\mu(\xi(\partial B_R)=0)=1$, 
\begin{equation}\label{eq:airy-sector-probability}
\theta_N\longrightarrow\mu(\xi(B_R)=m)>0.
\end{equation}
By \eqref{eq:airy-sector-probability}, choose $N_0$
such that $\theta_N\ge\mu(\xi(B_R)=m)/2>0$
for all $N\ge N_0$. 

For $N\ge N_0$, let $\nu_R^{N,m}$ be the
conditional law of $\pi_R^c(\eta_N)$ given
$\eta_N(B_R)=m$.
Let $\mathfrak m_{R,\xi}^{N,[m]}$ denote the
conditional coordinate density on $B_R^m$
given the exterior configuration $\xi$.
By \eqref{eq:airy-finite-joint-density}, for $\nu_R^{N,m}$-a.e.\ $\xi$, 
\begin{equation}\label{eq:airy-conditional-density-representation}
\mathfrak m_{R,\xi}^{N,[m]}(\bm x_m)
=
\frac1{\mathcal Z_{N,\xi}}
|\Delta_m(\bm x_m)|^\beta
\exp\left\{\sum_{i=1}^m\widetilde H_{N,\xi}(x^i)\right\},
\end{equation}
where
\[
\begin{aligned}
\frac{\widetilde H_{N,\xi}(x)}{\beta}
&=-a_Nx-\frac{x^2}{4a_N}
+\sum_{y\in\xi}\log\left|1-\frac{x}{y}\right|\\
&=-x\operatorname{Re}S_N(\xi)
-\frac{x^2}{4a_N}
+\sum_{y\in\xi}
\left(\log\left|1-\frac{x}{y}\right|
+\frac{xy}{1+y^2}\right).
\end{aligned}
\]
Here $\operatorname{Re}S_N(\xi)=a_N+\sum_{y\in\xi}y/(1+y^2)$.

For $y\in\xi$, we have $|y|\ge R>r$, and hence
\[
-\frac{C}{1+y^2}
\le \inf_{x\in B_r}
\left(\log\left|1-\frac{x}{y}\right|+\frac{xy}{1+y^2}\right)
\le \sup_{x\in B_R}
\left(\log\left|1-\frac{x}{y}\right|+\frac{xy}{1+y^2}\right)
\le \frac{C}{1+y^2}.
\]
Set $\Lambda_N(\xi)=1+|S_N(\xi)|$.
Since $a_N\ge1$ and
$\operatorname{Im}S_N(\xi)
=\sum_{y\in\xi}(1+y^2)^{-1}$,
these bounds give
\begin{equation}\label{eq:airy-potential-bounds}
\sup_{B_r}|\widetilde H_{N,\xi}|
\le C\Lambda_N(\xi),\qquad
\sup_{B_R}\widetilde H_{N,\xi}
\le C\Lambda_N(\xi).
\end{equation}
In the normalizing integral $\mathcal Z_{N,\xi}$ for \eqref{eq:airy-conditional-density-representation},
use \eqref{eq:airy-potential-bounds} on $B_R^m$ for the upper bound
and restrict to $B_r^m$ for the lower bound to obtain
\begin{equation}\label{eq:airy-normalizing-bounds}
C_1 e^{-C_2\Lambda_N(\xi)}
\le \mathcal Z_{N,\xi}
\le C_3 e^{C_2\Lambda_N(\xi)}.
\end{equation}
Combining \eqref{eq:airy-conditional-density-representation},
\eqref{eq:airy-potential-bounds}, and
\eqref{eq:airy-normalizing-bounds} gives
\begin{equation}\label{eq:airy-conditional-density-bounds}
C_1 e^{-C_2 \Lambda_N(\xi)}|\Delta_m|^\beta
\le \mathfrak m_{R, \xi}^{N,[m]}
\le C_3 e^{C_2 \Lambda_N(\xi)}|\Delta_m|^\beta
\quad\text{on }B_r^m.
\end{equation}

On $\{\eta_N(B_R)=m\}$,
$\Lambda_N(\pi_R^c\eta_N)\le\Lambda_N(\eta_N)+m$.
Fix $T>0$ such that the bounds in
\eqref{eq:airy-conditional-density-bounds}
hold with $C_2=T$.
Then \eqref{eq:airy-resolvent-exponential} gives,
for $N\ge N_0$,
\[
\begin{aligned}
\int_{\mathfrak S}
e^{T\Lambda_N(\xi)}\,\nu_R^{N,m}(d\xi)
&=\frac1{\theta_N}
\mathbb E^{\mu_{\mathrm{Airy},\beta}^N}
\left[
\mathbf1_{\{\eta_N(B_R)=m\}}
e^{T\Lambda_N(\pi_R^c\eta_N)}
\right]\\
&\le\frac{e^{T(m+1)}}{\theta_N}
\mathbb E^{\mu_{\mathrm{Airy},\beta}^N}
\left[e^{T|S_N(\eta_N)|}\right]\\
&\le C.
\end{aligned}
\]
By Cauchy--Schwarz, 
\begin{equation}\label{eq:airy-conditional-exponential-bounds}
C^{-1}
\le\int_{\mathfrak S}e^{-T\Lambda_N}\,d\nu_R^{N,m}
\le1\le
\int_{\mathfrak S}e^{T\Lambda_N}\,d\nu_R^{N,m}
\le C.
\end{equation}
Averaging \eqref{eq:airy-conditional-density-bounds}
and using \eqref{eq:airy-conditional-exponential-bounds},
we obtain
\begin{equation}\label{eq:airy-averaged-density-bounds}
C_1|\Delta_m|^\beta
\le \mathfrak m_R^{N,[m]}
\le C_2|\Delta_m|^\beta
\quad\text{on }B_r^m,
\end{equation}
where
$\mathfrak m_R^{N,[m]}
=\int_{\mathfrak S}\mathfrak m_{R,\xi}^{N,[m]}\,
\nu_R^{N,m}(d\xi)$.
By \eqref{eq:airy-configuration-convergence},
$\mu(\xi(\partial B_R)=0)=1$, and
\eqref{eq:airy-sector-probability},
\begin{equation}\label{eq:airy-conditional-coordinate-convergence}
\mathfrak m_R^{N,[m]}\,d\bm x_m
\Rightarrow
\mathfrak m_R^{[m]}\,d\bm x_m.
\end{equation}
Testing \eqref{eq:airy-averaged-density-bounds}
against nonnegative functions in $C_c(B_r^m)$
and using \eqref{eq:airy-conditional-coordinate-convergence}
yields \eqref{eq:janossy-vandermonde-comparison}.
\end{proof}

\section*{Statements and Declarations}
\paragraph{Data availability.}
No datasets were generated or analysed during this study.
\paragraph{Competing interests.}
The author declares no competing interests.
\paragraph{Funding.}
This work was supported by Japan Society for the Promotion of Science (JSPS) KAKENHI Grant Numbers 
JP18J20465, JP22K13931, JP26K17001, and JP21H04432.
\paragraph{Declaration of AI Use.}
The mathematical ideas, statements of the results, proof strategies, and structure of the proofs 
were developed by the author.
ChatGPT (OpenAI) was used to prepare initial drafts of the proofs in Sections \ref{s:pf:weak-sol} -- \ref{s:sine-and-airy}, based on detailed instructions from the author and the existing literature. 
It was also used throughout the manuscript for literature searches, mathematical verification, and language editing.
The author substantially revised the AI-generated drafts.
The author independently verified every mathematical argument in the manuscript and takes full responsibility for its contents.

\bibliographystyle{amsplain-doi-arxiv}
\bibliography{references}

\end{document}